\documentclass[12pt]{article}
\usepackage{amsmath}
\usepackage{tikz}

\usetikzlibrary{decorations.pathreplacing,calligraphy}
\usetikzlibrary{decorations.markings}
\usetikzlibrary{decorations.pathmorphing}
\usepackage{graphicx, amsfonts, amsmath, mathrsfs, amsthm, dsfont, mathtools, amssymb, tikz, tikz-cd, geometry, comment, titlesec, xcolor, pdfpages, adjustbox, hyperref, xparse, enumerate, bbm, datetime, datetime2}

\usepackage[normalem]{ulem}
\hypersetup{
    colorlinks=true,
    linkcolor=blue,
    filecolor=magenta,      
    urlcolor=cyan,
}
\usetikzlibrary{calc, decorations.pathmorphing, decorations.markings}

\definecolor{red}{rgb}{1,0,0}

\newtheorem{theorem}{Theorem}[section]
\newtheorem{definition}[theorem]{Definition}

\newtheorem{claim}[theorem]{Claim}

\newtheorem{note}[theorem]{Note}

\newtheorem{lemma}[theorem]{Lemma}

\newtheorem*{remark}{Remark}
\newtheorem*{theorem*}{Theorem}

\NewDocumentCommand\transnormdual{ggg}
{%
    \ensuremath{\IfNoValueTF{#1}%
        {\|J\|_{(AQ)^\circ \to AQ}}%
        {\IfNoValueTF{#3}%
            {\|J\|_{(#1)^\circ \to #2}}%
            {\|#1\|_{(#2)^\circ \to #3}}}%
    }%
}
\NewDocumentCommand\faces{ggg}
{%
    \ensuremath{\IfNoValueTF{#1}%
        {\mathcal{F}}%
        {\mathcal{F}_{#1}}%
    }%
}

\renewenvironment{proof}{
\noindent\textit{Proof.}
}{

\flushright{\qed}
}

\hypersetup{ %make table of contents black
colorlinks,linkcolor=black}

\begin{document}

\title{Building Generics over Ultrapowers by Extenders}
\author{Moti Gitik and Omer Keshet\footnote{Both authors were partially supported by ISF grant No 882/22. The paper extends the results of the second author Master Thesis \cite{K}  }}

\date{\today}

\maketitle

\begin{abstract}
    Let $GCH$ hold and let $j:V\rightarrow M$ be a definable elementary embedding such that $crit(j) = \kappa, ^\kappa M\subseteq M$ and $\kappa^{++}_M=\kappa^{++}$.
    H. Woodin (see \cite{cummings2009iterated}) proved that there is a cofinality preserving generic extension in which $\kappa$ is measurable and $GCH$ fails on it.
    This is done by using an Easton support iteration of Cohen forcings for blowing the power of every inaccessible $\alpha\leq \kappa$ to $\alpha^{++}$, and then adding another Cohen for  forcing $\kappa^+$ on top of that.
    The question was whether such additional forcing is really needed.
  Y. Ben Shalom in his master thesis (see  \cite{shalom2017woodin}) showed that it is enough to use the iterated forcing, i,e, that the latter forcing is not needed, and extended the result to get $2^\kappa=\kappa^{+\gamma}$ assuming $\kappa^{+\gamma}_M=\kappa^{+\gamma}$ for any successor $\gamma<\kappa$.
   The purpose of the present paper is to extend this result to higher gaps between $\kappa$ and its power.
       We will show a slightly different way to get Y. Ben Shalom's result with the stronger assumption that for all $\eta\leq\gamma$ we have $\kappa^{+\eta}_M=\kappa^{+\eta}$ (which occurs for $\kappa^{+\gamma}$-strong cardinals), and using this construction along with a fitting square sequence, we will extend the result to all $\gamma$ that are either successors or limits with $cof(\gamma)>\kappa$.
    Achieving the gap $2^\kappa=\kappa^{+\kappa+1}$, requires new ideas involving a square sequence and $PCF$ theoretical arguments.

\end{abstract}

\newpage

\tableofcontents

\newpage

\section{Introduction}
J. Silver proved  the following theorem:

\begin{theorem}
    If $\kappa$ is supercompact, then there is a model of $ZFC$ in which $\kappa$ is measurable and $2^\kappa>\kappa^+$.
\end{theorem}

 H. Woodin (see \cite{cummings2009iterated}) weakened the assumptions of this result in the following theorem:

\begin{theorem}
    Assume $GCH$, and assume there is some $j:V\rightarrow M$ elementary embedding with $crit(j)=\kappa,^\kappa M\subseteq M$, and $\kappa^{++}_M=\kappa^{++}$. Then there is a cofinality preserving generic extension $\mathbb{P}_{\kappa+1}*\mathbb{S}$ such that $\mathbb{P}_{\kappa+1}$ is an Easton support iteration of length $\kappa+1$ of $Cohen(\alpha,\alpha^{++})$, in which $\kappa$ is measurable and $2^\kappa=\kappa^{++}$.
\end{theorem}

W. Mitchell proved in \cite{mitchell1984core} that $o(\kappa)=\kappa^{++}$ is necessary to get such a model, and later in \cite{gitik1989negation} M. Gitik showed this assumption is sufficient.

The main issue is to construct a generic over the ultrapower $M$ by an extender $E$.
The problem is that in contrast with a supercompact ultrapower, $M$ is not closed under sequences longer than $\kappa$.
H. Woodin found a way to overcome this by using an additional Cohen forcing over $\kappa^+$.
In Y. Ben Shalom's thesis (\cite{shalom2017woodin}), a direct construction in $V$ of a generic set over $M$ was suggested.
He also generalized the result to get the same in the case of $2^\kappa=\kappa^{+\gamma}$ for any successor $\gamma<\kappa$, as summarized in the following theorem:

\begin{theorem}
    Assume $GCH$, and assume there is some $j:V\rightarrow M$ elementary embedding with $crit(j)=\kappa,^\kappa M\subseteq M$, and $\kappa^{+\gamma}_M=\kappa^{+\gamma}$ for some successor $\gamma<\kappa$. Then the forcing extension by an Easton support iteration of length $\kappa+1$ of $Cohen(\alpha,\alpha^{+\gamma})$, denoted $\mathbb{P}^{\gamma}$, is cofinality preserving, and in the extension $\kappa$ is measurable and $2^\kappa\geq\kappa^{+\gamma}$.
\end{theorem}

The gap reached (but not achieved) in \cite{shalom2017woodin} was $\gamma=\kappa$, and it turned out to be important in some applications that no forcing over $\kappa^+$ is involved, see, for example \cite{Gsigmacomplete}, \cite{G-H}.

Here we will extend this gap to any $\gamma>\kappa$, for which new ideas will be needed.
We will reprove the result from \cite{shalom2017woodin} for $\gamma=2$, but then for general $\gamma<\kappa$ we will show a different more simple argument that will allow us to extend to $\gamma>\kappa$, by induction on $\gamma$.
Thus, the main result of this paper will be the following theorem:

\begin{theorem}
    Assume $GCH$, and assume there is some $j:V\rightarrow M$ ultrapower embedding by a $(\kappa,\kappa^{+\gamma})-$extender, for $\gamma$ successor or limit with $cof(\gamma)>\kappa$.
    Assume also that for all $\eta\leq\gamma$ limit with $cof(\eta)=\kappa$ there is a $\square_\eta$-sequence.
    Then, taking $f$ to be a function representing $\gamma$ in the ultrapower, the forcing extension by an Easton support iteration of length $\kappa+1$ of $Cohen(\alpha,\alpha^{+f(\alpha)})$, denoted $\mathbb{P}^{\gamma}$, is cofinality preserving, and in the extension $\kappa$ is measurable and $2^\kappa\geq\kappa^{+\gamma}$.
\end{theorem}

In Chapter \ref{preliminaries} we describe the setting established by Woodin, and later Ben Shalom.
In Chapter \ref{base case} we present Ben Shalom's construction for $\gamma=2$, with a few minor adjustments to make it compatible with the induction.
In Chapter \ref{settings} we establish some constructions that will be needed for the rest of the induction to work.
In Chapter \ref{succ} we show the successor stage, and do the construction for $\gamma+1$, given $\gamma$.
Chapters \ref{lim} and \ref{cof<k} show how to make the construction for the successors of limits $\gamma$, with $cof(\kappa)<\kappa$, where the former describes the special case of $\gamma<\kappa$ for simplicity, and the latter uses the same ideas in the general case (reading only Chapter \ref{lim} is enough to understand the core ideas, whereas Chapter \ref{cof<k} is left in for completeness).
Chapters \ref{k} and \ref{cof=k} work similarly for the case of $\gamma=\kappa$ and $cof(\gamma)=\kappa$ respectively.
Here it is especially recommended to at least begin with the special case, as the ideas are much more clear there than in the general case.
Finally, in Chapter \ref{cof>k} we show how to get the result for $\gamma$ with $cof(\gamma)>\kappa$ in two parts - the first showing for $\gamma$ itself without satisfying the induction hypothesis, and the then adapting this construct to one that does.

\newpage
\section{Preliminaries}\label{preliminaries}
\subsection{Initial Forcing}
We begin with the construction in H. Woodin's proof, and reach the point where the additional forcing is seemingly needed.
We follow the exposition given by J. Cummings in \cite{cummings2009iterated}.

Define $U=\{X\subseteq \kappa\mid \kappa\in j(X)\}$, and denote the ultrapower map $i:V\rightarrow N\cong Ult(V,U)$. This model is more easily controlled than $M$, and we will use it to transfer generics from $V$ to $M$.
Let $k:N\rightarrow M$ be the elementary embedding for which $j=k\circ i$ given by $k([f]_U)=j(f)(\kappa)$. We get the following commutative diagram:

% https://q.uiver.app/#q=WzAsMyxbMiwwLCJNIl0sWzAsMCwiViJdLFsxLDEsIk4iXSxbMSwwLCJqIl0sWzEsMiwiaSIsMl0sWzIsMCwiayIsMl1d
\[\begin{tikzcd}[ampersand replacement=\&]
	V \&\& M \\
	\& N
	\arrow["j", from=1-1, to=1-3]
	\arrow["i"', from=1-1, to=2-2]
	\arrow["k"', from=2-2, to=1-3]
\end{tikzcd}\]

Denote $\lambda =\kappa^{+\gamma}_N$, and let $f$ represent $\gamma$ in $N$, i.e., $\gamma = [f]_U$ in $N$, and $\gamma=j(f)(\kappa)$ in $M$.

Now, let $\mathbb{P}=\left<\mathbb{P}_\alpha,\mathbb{Q}_\beta\mid\alpha \leq\kappa+1,\beta\leq \kappa\right>$ be an Easton support iteration of forcing where $\mathbb{Q}_\alpha$ is a name for $Cohen(\alpha,\alpha^{+f(\alpha)})$ for inaccessible $\alpha$, and trivial otherwise.
Denote for each $\alpha\leq \kappa+1$ by $G_\alpha$ a generic for $\mathbb{P}_\alpha$.
The object now is to prove that $\kappa$ is measurable in the extension of $V$, by showing that there is a $V[G_{\kappa+1}]-$definable elementary embedding $j^*:V[G_{\kappa+1}]\rightarrow M^*$ for some fitting $M^*$ such that $crit(j)=\kappa$, by extending $j$.
By elementarity, $M^*$ would have to be a forcing extension of $M$ by $j(\mathbb{P})$. Moreover, the generic for $j(\mathbb{P})$ must fit well with $G_{\kappa+1}$, namely if $M^*=M[H]$ then in order for j to be extendable it must hold that $j''G_{\kappa+1}\subseteq H$.

Let us understand better the forcings $\mathbb{P},j(\mathbb{P}),i(\mathbb{P})$.
$j(\mathbb{P})$ and $i(\mathbb{P})$ are iterations of length $j(\kappa)+1$ and $i(\kappa)+1$ respectively.
\begin{lemma}
    $j(\mathbb{P})_{\kappa+1}=\mathbb{P}_{\kappa+1}$ and $i(\mathbb{P})_{\kappa+1}=\mathbb{P}_\kappa*\widetilde{\mathbb{Q}}_\kappa$ where $\widetilde{\mathbb{Q}}_\kappa=Cohen(\kappa,\lambda)^{V[G_\kappa]}$.
\end{lemma}

\begin{proof}
    Since $^\kappa M\subseteq M,^\kappa N\subseteq N$, the iterations $\mathbb{P},j(\mathbb{P}),i(\mathbb{P})$ agree up to stage $\kappa$.
    We thus have left to confirm what appears at stage $\kappa+1$.
    For $j$, from elementarity $\mathbb{Q}_\kappa^{M[G_\kappa]}=Cohen(\kappa,(\kappa^{+\gamma})^{M[G_\kappa]})^{M[G_\kappa]}$, but since $(\kappa^{+\gamma})^{M^*}=\kappa^{+\gamma}$, we get that $\mathbb{Q}_\kappa^{M[G_\kappa]}=Cohen(\kappa,\kappa^{+\gamma})^{M[G_\kappa]}$.
    Now, Proposition $(8.4)$ in \cite{cummings2009iterated} we have that $V[G_\kappa]\models^\kappa M[G_\kappa]\subseteq M[G_\kappa]$, and so since all elements of $\mathbb{Q}_\kappa^{M[G_\kappa]}$ are of size $<\kappa$ we get that $\mathbb{Q}_\kappa^{M[G_\kappa]}=Cohen(\kappa,\kappa^{+\gamma})^{V[G_\kappa]}=\mathbb{Q}_\kappa$, as required.

    For $i$, from elementarity we get $\mathbb{Q}_\kappa^{N[G_\kappa]}=Cohen(\kappa,\lambda)^{N[G_\kappa]}$.
    Again, by the same lemma, and since all the elements of $\mathbb{Q}_\kappa^{M[G_\kappa]}$ are of size $<\kappa$, we get that $\mathbb{Q}_\kappa^{N[G_\kappa]}=Cohen(\kappa,\lambda)^{V[G_\kappa]}$, as required.
\end{proof}

Thus, denoting $G=G_\kappa$ generic for $\mathbb{P}_\kappa$ over $V$, and $g$ generic for $\mathbb{Q}_\kappa$ over $V[G]$, we can choose $G*g$ to be the generic for $j(\mathbb{P})_{\kappa+1}$ and $G$ to be the generic for $i(\mathbb{P})_\kappa$.

\begin{lemma}
    $crit(k)\geq \kappa^+$.
\end{lemma}

\begin{proof}
    For any $\alpha<\kappa$ indeed $k(\alpha)=k(i(\alpha))=j(\alpha)=\alpha$.
    For $\kappa$, we have $\kappa\leq k(\kappa)\leq k([Id_\kappa]_U)=j(id_\kappa)(\kappa)=\kappa$.
\end{proof}

It is easily shown that $k''G=G$, so we can lift $k$ to get $k:N[G]\rightarrow M[G]$.
Use $(15.6)$ from \cite{cummings2009iterated} to get $g_0=g\cap \widetilde{\mathbb{Q}}_\kappa$ a generic filter for $\widetilde{\mathbb{Q}}_\kappa$ over $N[G]$ such that $k''g_0\subseteq g$.
Thus we can lift $k$ again to get $k:N[G*g_0]\rightarrow M[G*g]$.
Now, observe the rest of $j(\mathbb{P})$ and $i(\mathbb{P})$ - denote $i(\mathbb{P})_{i(\kappa)}=\mathbb{P}_\kappa*\widetilde{\mathbb{Q}}_\kappa*\mathbb{R}_0$, where $\mathbb{R}_0=i(\mathbb{P})_{\kappa+1,i(\kappa)}$ in $N[G*g_0]$; and $j(\mathbb{P})_{j(\kappa)}=\mathbb{P}_{\kappa+1}*\mathbb{R}$ where $\mathbb{R}=j(\mathbb{P})_{\kappa+1,j(\kappa)}$ in $M[G*g]$.
By $8.1$ in \cite{cummings2009iterated} we can build $H_0\in V[G*g_o]$ which is a generic filter for $\mathbb{R}_0$ over $N[G*g_0]$.

\begin{definition}
    The elementary embedding $k:N\rightarrow M$ is said to be "of width $\leq\mu$" iff every element of $M$ is of the form $k(f)(a)$ for some function $f\in N$ and $a\in M$, with $N\models |dom(f)|\leq \mu$.
\end{definition}

\begin{lemma}
    $k$ is of width $\leq\lambda$
\end{lemma}

\begin{proof}
    Let $a\in M$, then since $j$ is an ultrapower embedding, there is some function $f$ and $b\in[\kappa^{+\gamma}]^{<\omega}$ for which $a=j(f)(\beta)$.
    Since $k([\lambda]^{<\omega})=k([(\kappa^{+\gamma})^N]^{<\omega})=([\kappa^{+\gamma}]^{<\omega})^M=[\kappa^{+\gamma}]^{<\omega}\ni b$ we have that $b\in dom(k(i(f)\upharpoonright[\lambda]^{<\omega}))$, and so\\ $k(i(f)\upharpoonright[\lambda]^{<\omega})(b)=j(f)(b)=a$.
    Thus indeed $k$ is of width $\leq\lambda$.
    Notice that this stays true for lifts of $k$ to forcing extensions of $M$, as instead of $f,b$ as above, we can take $j(f)(b)$ to be an $M$-name of $a$.
\end{proof}

Since the width of $k$ is bounded by $\lambda$, and $N[G*g_0]\models "\mathbb{R}_0$ is $\lambda^+$-closed", we get from Proposition $(15.1)$ in \cite{cummings2009iterated} that we can transfer $H_0$ via $k$ to $H\in V[G]$. Namely, $H:=<k''H_0>$ the filter generated by $k''H_0$, is generic for $\mathbb{R}$ over $M[G*g]$.

We obtain the following diagram:

% https://q.uiver.app/#q=WzAsMyxbMSwwLCJNW0cqZypIXSJdLFswLDAsIlZbR10iXSxbMSwxLCJOW0cqZ18wKkhfMF0iXSxbMSwwLCJqIl0sWzIsMCwiayIsMl0sWzEsMiwiaSIsMl1d
\[\begin{tikzcd}[ampersand replacement=\&]
	{V[G]} \& {M[G*g*H]} \\
	\& {N[G*g_0*H_0]}
	\arrow["j^*", from=1-1, to=1-2]
	\arrow["i^*"', from=1-1, to=2-2]
	\arrow["k^*"', from=2-2, to=1-2]
\end{tikzcd}\]

Note the following:

\begin{lemma}
    $V[G*g]\models^\kappa M[G*g*H]\subseteq M[G*g*H]$.
\end{lemma}

\begin{proof}
    Since $V\models ^\kappa M\subseteq M$, we can use $8.4$ in \cite{cummings2009iterated} to get that $V[G*g]\models^\kappa M[G*g]\subseteq M[G*g]$.
    Now, if $\left<x_\alpha\mid\alpha<\kappa\right>\in M[G*g*H]$, take a name $\tilde{x}_\alpha\in M[G*g]$ for $x_\alpha$ for each $\alpha<\kappa$, and so $\left<\tilde{x}_\alpha\mid\alpha<\kappa\right>\in ^\kappa M[G*g]$, which gives us $\left<x_\alpha\mid\alpha<\kappa\right>\in M[G*g*H]$.
\end{proof}

In order to extend to $V[G*g]$, we need a generic for the last part of $j(\mathbb{P})$, namely the forcing notion $Cohen(j(\kappa),j(\kappa^{+\gamma}))^{M[G*g*H]}$.
One way to obtain this in a definable way, is to simply force over $V[G*g]$ to obtain this generic, which is the approach H. Woodin took.
Y. Ben Shalom proved in \cite{shalom2017woodin} that for successor $\gamma<\kappa$, it is possible to find an $M[G*g*H]$-generic for $Cohen(j(\kappa), j(\kappa^{+\gamma})^{M[G*g*H]}$ already in $V[G*g]$, and there is no need to force it.
To do this, Ben Shalom reduced the question of finding a generic, to one of finding a different object that encodes it.
In the following chapter we present this reduction, and the new object of interest.

\subsection{Reducing the Desired Generic}
Denote $V^*:=V[G*g],M^*:=[G*g*H]$. In the following we will reduce the question of finding an $M^*$-generic $f$ for $Cohen(j(\kappa),j(\kappa^{+\gamma}))^{M^*}$ inside $V^*$ such that $j''g\subseteq f$, by a different object.
All the work will be in $V^*$, unless otherwise stated.

\begin{lemma}
    There is a generic filter for $Cohen(j(\kappa),j(\kappa))^{M^*}$ over $M^*$.
\end{lemma}

\begin{proof}
    By Proposition $(8.1)$ in \cite{cummings2009iterated}, there is a generic filter for $Cohen(i(\kappa),i(\kappa))^{N[G*g_0*H_0]}$ over $N[G*g_0*H_0]$. Again, since $k$ has bounded width we can transfer this set to an $M^*$-generic subset of $Cohen(j(\kappa),j(\kappa))^{M^*}$.
\end{proof}

\begin{definition}
    Denote by $g^*$ the generic function given by the $M^*$-generic object in the lemma.
\end{definition}

Note that $g^*:j(\kappa)\times j(\kappa)\rightarrow 2$, and the generic we are looking for is a function from $j(\kappa^{+\gamma})\times j(\kappa)$ to $2$.
The idea will be to find a function $f:j(\kappa)\rightarrow j(\kappa^{+\gamma})$ that is "genericity preserving" in some sense, and then translate $g^*$ into a generic of the desired form via $f$.
To formalize this idea, we make the following general definition and claim.

\begin{definition}
    If $f:A\rightarrow B,h:A\times C\rightarrow D$ are partial functions, denote the following set $h\diamond f=\{((f(\alpha),\beta),\delta)\mid h(\alpha,\beta)=\delta\wedge\alpha\in dom(f)\}$.
\end{definition}

Note that if $f$ is $1-1$ then $h\diamond f:B\times C\rightarrow D$ is the partial function obtained from $h$ by changing the first coordinate in each input from $A$ to $B$ via $f$.
Denote also in general the functions $\pi_i:A\times B\rightarrow C$ for $i<2$, defined by $\pi_i(x_0,x_1)=x_i$.

\begin{lemma}
    If $f\in M^*$ is a $1-1$ partial function $j(\kappa)\rightarrow j(\kappa^{+\gamma})$, and $D\in M^*$ is a maximal antichain in $Cohen(j(\kappa),j(\kappa^{+\gamma}))^{M^*}$ with $\bigcup_{d\in D}\pi_0''dom(d)\subseteq rang(f)$, then there is some $d\in D$ such that $d\subseteq g^*\diamond f$ (for the generic $g^*$ above).
\end{lemma}

\begin{proof}
    Set $D':=\{d\diamond f^{-1}\mid d\in D\}$, and show that it is a maximal antichain in $Cohen(j(\kappa),dom(f))$.
    First, it is an antichain, since if $d_1\diamond f^{-1}\neq d_1\diamond f^{-1}\in D'$ with $d_1\neq d_2\in D$, then since $D$  is an antichain, there is some $(x,y)\in dom(d_1)\cap dom(d_2)$ such that $d_1(x,y)\neq d_2(x,y)$.
    Now, since $\pi_0''dom(d_i)\subseteq rang(f)$ (by the assumption), $f^{-1}(x)$ exists, and so $d_i\diamond f^{-1}(f^{-1}(x),y)=d_i(x,y)$, whence $d_1\diamond f^{-1},d_2\diamond f^{-1}$ are also incompatible.

    $D'$ is maximal, since if $h\notin D'$ is a partial function from $dom(f)\times j(\kappa)$, then $h=(h\diamond f)\diamond f^{-1}$, so $h\diamond f\notin D$ (otherwise $h\in D'$).
    By maximality of $D$ there is some $t\in D$ such that $s:=(h\diamond f)\cup t$ is a common extension, so $s\diamond f^{-1}$ is a common extension of $h$ and $t\diamond f^{-1}\in D'$.

    Since $dom(f)\in M^*$,$g^*\upharpoonright (dom(f)\times j(\kappa))$ is generic for $Cohen(j(\kappa),dom(f))$ over $M^*$, there is some $d\diamond f^{-1}\in D'$ for which $d\diamond f^{-1}\subseteq g^*\upharpoonright(dom(f)\times j(\kappa))\subseteq g^*$, whence $d\subseteq g^*\diamond f$.
\end{proof}

The following lemma reduces completely the discussion from generic filters to bijections that are somewhat definable in $M^*$.

\begin{lemma}\label{0.generic function}
    Suppose that $f:j(\kappa)\rightarrow j(\kappa^{+\gamma})$ is a bijection in $V^*$, such that for every $Y\in \mathcal{P}^{M^*}_{j(\kappa)^+}(j(\kappa^{+\gamma}))$ there is some $Z\subseteq j(\kappa)$ for which:
    \begin{enumerate}
        \item $Y\subseteq f''Z$.
        \item $f\upharpoonright Z\in M^*$.
    \end{enumerate}
    Then the function $g^*\diamond f\in V^*$ is 
    derived from an $M^*$-generic filter for $Cohen(j(\kappa),j(\kappa^{+\gamma}))^{M^*}$.
\end{lemma}

\begin{proof}
   By the definition, $g^*\diamond f:j(\kappa^{+\gamma})\times j(\kappa)\rightarrow 2$. Let $D\in M^*$ be a maximal antichain in $Cohen(j(\kappa),j(\kappa^{+\gamma}))^{M^*}$, the by $j(\kappa)^+-c.c$ we have that $|D|\leq j(\kappa)$. Denoting $Y:=\bigcup_{d\in D}\pi_0''dom(d)\in M^*$ we have that $Y\in \mathcal{P}_{j(\kappa)^+}(j(\kappa^{+\gamma}))^{M^*}$, so by the property of $f$ there is some $Z\subseteq j(\kappa)$ such that $Y\subseteq f''Z$ and $f\upharpoonright Z\in M^*$.
   But now $f\upharpoonright Z$ and $D$ fulfill all the requirements of the previous lemma, and so there is some $d\in D$ for which $d\subseteq g^*\diamond f\upharpoonright Z\subseteq g^*\diamond f$, as required.
\end{proof}

Lastly, we will show how to build such functions from certain sequences which we will call $\gamma$-range sequences, and thus finally reduce the discussion to the search of these $\gamma$-ranges.

\begin{lemma}\label{goal}
    Suppose there is in $V^*$ a sequence $\vec{S}^\gamma=\left<X_\alpha\mid\alpha< \kappa^{+\gamma}\right>\subseteq M^*$ such that:
    \begin{enumerate}
        \item $\forall\alpha<\kappa^{+\gamma}, M^*\models|X_\alpha|=j(\kappa)$
        
        \item $\vec{S}^\gamma$ is unbounded in $\mathcal{P}^{M^*}_{j(\kappa)^+}(j(\kappa^{+\gamma}))$, i.e., for all $Y\in \mathcal{P}^{M^*}_{j(\kappa)^+}(j(\kappa^{+\gamma}))$ there is some $\alpha<\kappa^{+\gamma}$ for which $Y\subseteq X_\alpha$.
        
        \item For each $\alpha<\kappa^{+\gamma}$ there are some $\leq\kappa$ many indices $\delta_i<\alpha$ for $i<\kappa$, for which

        $$X_\alpha\cap \bigcup_{\beta<\alpha}X_\beta\cap j(\kappa^{+\gamma})\subseteq \bigcup_{i<\kappa}X_{\delta_i}.$$
    \end{enumerate}
    Then there is a bijection $f:j(\kappa)\rightarrow j(\kappa^{+\gamma})$ as in Lemma \ref{0.generic function}, and thus also a generic filter for $Cohen(j(\kappa),j(\kappa^{+\gamma}))$ over $M^*$.
\end{lemma}

\begin{proof}
    We will build by induction a sequence of compatible partial functions $\left<f_\alpha\mid\alpha<\kappa^{+\kappa}\right>$.
    The induction will guarantee the following for each $\alpha<\kappa^{+\gamma}$:
    
    \begin{enumerate}
        \item $rang(f_\alpha)=X_\alpha\cap j(\kappa^{+\gamma})$.
        \item $f_\alpha\in M^*$
        \item $\bigcup_{\beta<\alpha}f_\beta$ is a 1-1 partial function from $j(\kappa)$ to $j(\kappa^{+\gamma})$.
    \end{enumerate}
    First, for each $\alpha<\kappa^{+\gamma}$ split the set $X_\alpha\cap j(\kappa^{+\gamma})$ into two set: $X_\alpha^-:=X_\alpha\cap \bigcup_{\beta<\alpha}X_\beta\cap j(\kappa^{+\gamma})$, and $X_\alpha^+:=(X_\alpha\setminus X_\alpha^-)\cap j(\kappa^{+\gamma})$.
    By the second property of $\vec{S}^\gamma$, there are indices $\delta_i^\alpha<\alpha$ for $i<\kappa$ such that $X_\alpha^-\subseteq \bigcup_{i<\kappa}X_{\delta_i^\alpha}$. But then in fact

    $$X_\alpha^-\subseteq X_\alpha\cap \bigcup_{i<\kappa}X_{\delta_i^\alpha}\cap j(\kappa^{+\gamma})\subseteq X_\alpha^-,$$

    So equality holds. Since $M^*$ is closed under sequences of length $\kappa$, we have that $X_\alpha^-\in M^*$ and so $X_\alpha^+\in M^*$ as well.
    Next, we arrange the domain of $f_\alpha$. Note that $M^*\models |X_\alpha^+|\leq |X_\alpha|=j(\kappa)$, but in $V^*$ we have $|j(\kappa)|=\kappa^{+\gamma}$, so in fact $\sum_{\alpha<\kappa^{+\gamma}}|X_\alpha^+|^{M^*}=\kappa^{+\gamma}$.
    Let $t:\kappa^{+\gamma}\rightarrow \mathcal{P}^{M^*}(j(\kappa))$ be such that $t''\kappa^{+\gamma}$ is a partition of $j(\kappa)$, and $M^*\models|t(\alpha)|=|X_\alpha^+|$, and for each $\alpha$ take some bijection $h_\alpha:t(\alpha)\rightarrow X_\alpha^+$ in $M^*$.
    
    Now, assume that $f_\beta$ was defined for each $\beta<\alpha$ such that $dom(f_\beta)\subseteq\bigcup_{\gamma\leq\beta}t(\gamma)$, and define $f_\alpha$.
    First, define $d_\alpha:=\bigcup_{\beta<\alpha}f_\alpha$, which is 1-1 by property $3$ in the induction hypothesis.
    Set $Z(\alpha):=d_\alpha^{-1}[X_\alpha]$, and so $rang(d_\alpha\upharpoonright Z(\alpha))=\bigcup_{\beta<\alpha}rang(f_\beta)\cap X_\alpha=X_\alpha^-$.
    Thus, $d_\alpha\upharpoonright Z(\alpha)=\bigcup_{i<\kappa}f_{\delta_i^\alpha}\upharpoonright f^{-1}_{\delta_i^\alpha}[X_\alpha]\in M^*$, and we can set $f_\alpha:=\left(d_\alpha\upharpoonright Z(\alpha)\right)\cup h_\alpha\in M^*$.
    Note that $f_\alpha$ is well defined, as $dom(d_\alpha)\cap dom (h_\alpha)=\emptyset$, and it is 1-1, since $rang(d_\alpha)\cap rang(h_\alpha)=X_\alpha^-\cap X_\alpha^+=\emptyset$.
    We also have that $rang(f_\alpha)=X_\alpha^-\cup X_\alpha^+=X_\alpha\cap j(\kappa^{+\gamma})$.
    compatibility of $f_\beta,f_\alpha$ and 1-1-ness of their union follows immediately from the above.

    Finally, define $f=\bigcup_{\alpha<\kappa^{+\gamma}}f_\alpha$ - this is a 1-1 function from $j(\kappa)$ to $j(\kappa^{+\gamma})$. $f$ is onto by the first property of $\vec{S}^\gamma$. Furthermore, for each $Y\in \mathcal{P}^{M^*}_{j(\kappa)^+}(j(\kappa))$ the second property of $\vec{S}^{\gamma}$ gives us some $\alpha$ for which $Y\subseteq X_\alpha\cap j(\kappa^{+\gamma})=rang(f_\alpha)$. Thus, taking $dom(f_\alpha):=Z$, we get that $f\upharpoonright Z=f_\alpha\in M^*$ and $rang(f_\alpha)=X_\alpha\cap j(\kappa^{+\gamma})\supseteq Y$, as required in Lemma \ref{0.generic function}.
\end{proof}

The remainder of the paper is dedicated to construct such $\vec{S}^\gamma$ as above in $V^*$, for each eligible ordinal $\gamma$, by induction.

\newpage
\section{Construction for the Base Case}\label{base case}
We present now Ben Shalom's construction for the case $\gamma=2$, for the sake of completeness.
We also take this opportunity to introduce some concepts needed to continue the induction, that Ben Shalom does not use.

\subsection{Definitions and Notation}

Fix some large enough regular $\theta$, and make the following definitions:

\begin{definition}
    \begin{enumerate}
        \item Let $\vartriangleleft$ be the canonical well ordering of $H_\theta^{M^*}$.

        \item For each limit ordinal $\alpha\in H_\theta^{M^*}$ denote by $C_\alpha\in H_\theta^{M^*}$ the club in $\alpha$ with minimal order type, that is minimal under the order $\vartriangleleft$. If $\alpha=\beta+1$ for some $\beta$ then let $C_\alpha = \{\beta\}$.

        \item For each ordinal $\rho\in H_\theta^{M^*}$ let $t_\rho:|\rho|^{M^*}\rightarrow\rho$ be the minimal such bijection under the well-order $\vartriangleleft$.
    \end{enumerate}
\end{definition}

Note that for any $X\preceq\langle H_\theta^{M^*},\vartriangleleft\rangle$, we will have that $\alpha\in X\iff C_\alpha\in X\iff t_\alpha\in X$. We make now a few definitions regarding the models and families of models we wish to deal with.

\begin{definition}\label{1.suitable}
    A pair $(A,E)\in M^*$ will be said to be $2$-suitable if
    \begin{enumerate}
        \item $M^*\models E\preceq \langle H_\theta,\vartriangleleft\rangle,|E| = j(\kappa)^{++},j(\kappa)^{++}\subseteq E$

        \item $M^*\models A\preceq E,|A|=j(\kappa)$.

        \item $\sup (A\cap j(\kappa^{+3}))=E\cap j(\kappa^{+3})$.

        \item $j''\kappa^{+++}\cap A$ is unbounded in $\sup(A\cap j(\kappa^{+++}))$.

    \end{enumerate}
\end{definition}

\begin{definition}\label{1.good models}
    Let $A,E\in M^*$ be models with $A\preceq E$. Denote by $\mathcal{F}^2_{A,E}$ the family of all models $X\in M^*$ such that :
    \begin{enumerate}
        \item $M^*\models A\preceq X\preceq E$

        \item $M^*\models |X|=j(\kappa),j(\kappa)\subseteq X$

        \item $X\cap j''\kappa^{++}$ is unbounded in $\sup(X\cap j(\kappa)^{++})$.

        \item For any increasing sequence of ordinals $D\subseteq X$ with cofinality $>\omega$, we have that $\bigcup D\in X$

        \end{enumerate}
\end{definition}

Note that from Properties $1,2$, we have that for all $X\in \mathcal{F}^2_{A,E}$, the set $X\cap j(\kappa)^+\in j(\kappa)^+$ is an ordinal.

We will take $\mathcal{F}^2_{A,E}$ with $(A,E)$ a $2$-suitable pair.
Properties $3,4$ of suitable pairs and property $1$ of the family together are required in order to continue the induction to $\gamma=3$.
We now show that under the correct conditions, the families $\mathcal{F}^2_{A,E}$ are "rich enough", in the following sense.

\begin{lemma}\label{1.richness}
    For any $2$-suitable pair $(A,E)$, and $Y\in\mathcal{P}^{M^*}_{j(\kappa)^+}(E)$, there is some $X\in\mathcal{F}^2_{A,E}$ such that $Y\subseteq X$. Denote this model by $X_Y$. In particular, $\mathcal{F}^2_{A,E}\neq\emptyset$.
\end{lemma}

\begin{proof}
    Let $A,E,Y$ be as above. Using the Löwenheim-Skolem-Tarski theorem, we build $\omega$ many models increasingly capturing all sequences of ordinals
    and elements of $j''\kappa^{++}$
    in order to satisfy $3,4$ in Definition \ref{1.good models}, and then take union.

    Begin by using Löwenheim-Skolem-Tarski to build a model $X^0$ such that:

    \begin{enumerate}
        \item $M^*\models X^0\preceq E$
        \item $M^*\models|X^0|=j(\kappa)$
        \item $j(\kappa),A,Y\subseteq X^0$
    \end{enumerate}

    Now, define inductively $X^{k}$ for $k<\omega$ - assume $X^k$ is defined, and denote by $\langle x_{\alpha}^k:\alpha<\psi_k\rangle$  the increasing sequence of all of its ordinals, noting that $|\psi_k| = j(\kappa)$.
    In addition, since $X^k\cap j(\kappa)^{++}$ is bounded in $j(\kappa)^{++}$ ($|X^k|=j(\kappa)$) whereas $j''\kappa^{++}$ is unbounded there, we can take some $\xi^k\in j''\kappa^{++}$ above $\sup(X^k\cap j(\kappa)^{++})$.
    Build $X^{k+1}$ using Löwenheim-Skolem-Tarski such that:

    \begin{enumerate}
        \item $M^*\models X^{k+1}\preceq E$
        \item $M^*\models|X^{k+1}|=j(\kappa)$
        \item $X^k\subseteq X^{k+1}$
        \item $\forall\beta<\psi_k, \bigcup_{\alpha<\beta} x_\alpha^k\in X^{k+1}$

        \item $\xi^k\in X^{k+1}$
    \end{enumerate}

    Now, we can define $X=\bigcup _{k<\omega}X^k$. Note that $A,Y\subseteq X^{0}\subseteq X$ so the property stated in the lemma is satisfied. Next prove that the properties of Definition \ref{1.good models} are met:
    \begin{enumerate}
        \item Since the sequence $\langle X^k:k<\omega\rangle$  is an $\omega$-sequence of elements of $M^*$, and $M^*$ is closed under $\omega$-sequences then also $X\in M^*$. It is an elementary submodel of $E$ as an increasing union of such, and so also an elementary submodel of $\langle H_\theta^{M^*},\vartriangleleft\rangle$.

        \item From the construction, all of the models $X^k$ are of $M^*$-size $j(\kappa)$, and as the union of $\omega$-many such models, so is $X$. In addition, $j(\kappa)\subseteq X^0\subseteq X$.

        \item Let $\eta\in \sup(X\cap j(\kappa)^{++})$, so there is some $\beta\in X\cap j(\kappa)^{++}$ such that $\beta\geq \eta$. By the definition of $X$, there is some $k<\omega$ such that $\beta\in X^k\cap j(\kappa)^{++}$. By the choice of $\xi^k\in j''\kappa^{++}$, we have that $\xi^k>\sup(X^k\cap j(\kappa)^{++})\geq\beta$, and $\xi^k\in X^{k+1}\subseteq X$. Thus $j''\kappa^{++}\cap X$ is unbounded in $\sup(X\cap j(\kappa)^{++})$.

        \item Let $\langle d_{\alpha}:\alpha<\psi\rangle =D\subseteq X$ be an increasing sequence of ordinals with $cof(\psi)>\omega$, and assume that $\psi$ is regular. Thus $\psi$ is uncountable, and $X$ is the union of countably many sets, so by the pigeonhole principle there is some $k<\omega$ such that for unboundedly many $\alpha$'s we have $d_\alpha\in X^k$. Denote the set of these $\alpha$'s by $S$, and note that $\bigcup D=\cup_{\alpha\in S} d_\alpha$. From the last requirement on $X^{k+1}$ we have that $\bigcup D=\cup_{\alpha\in S} d_\alpha\in X^{k+1}\subseteq X$, as required.
    \end{enumerate}

    We have already shown above that $X\preceq E$, and so $X\in\mathcal{F}^2_{A,E}$ and $Y\subseteq X$, as required.
\end{proof}

\subsection{Constructing the Range Sequence}

We now would like to construct a sequence of models satisfying the properties from the previous section. Namely we prove the following:

\begin{lemma}
    For each $2$-suitable pair $(A,E)$, there is a corresponding sequence $S^2(A,E)$ in $V^*$ of length $j(\kappa)^{++}$ of models in $\mathcal{F}^2_{A,E}$ that satisfies the following properties:

    \begin{enumerate}
        \item $(*)_2$
            Let $X\in S^2(A,E)$ be with index $\mu<j(\kappa)^{++}$, then there is a family $\{B_\alpha:\alpha<\kappa\}\subseteq S^2(A,E)\upharpoonright\mu$ of predecessors of $X$, such that

            $$j(\kappa^{++})\cap X\cap \bigcup_{B\in S^2(A,E)\upharpoonright\mu} B\subseteq \bigcup_{\alpha<\kappa}B_\alpha$$

        \item $S^2(A,E)$ is unbounded in $\mathcal{P}^{M^*}_{j(\kappa)^+}(E)$, i.e. for each $Y\in\mathcal{P}^{M^*}_{j(\kappa)^+}(E)$ there is some $Z\in S^2(A,E)$ such that $Y\subseteq Z$.

    \end{enumerate}

\end{lemma}

Note the difference between the statement of this lemma and that of Lemma \ref{goal}, namely that we require the elements of the sequence to be unbounded in subsets of $E$, and containing $A$. This adjustment is made in order to allow us to use this sequence in the inductive step, to the case of $\kappa^{+3}$.

\begin{definition}
    A sequence satisfying $1,2$ above will be called a $2$-range sequence for $(A,E)$.
\end{definition}

\begin{proof}
From $|E|=|j(\kappa)^{++}|=\kappa^{++}$ along with $GCH$, we have that $|\mathcal{P}^{M^*}_{j(\kappa)^+}(E)|=|j(\kappa)^{++}|=\kappa^{++}$, so let there be some bijection $p:\kappa^{++}\rightarrow \mathcal{P}^{M^*}_{j(\kappa)^+}(E)$.
Construct $S^2(A,E)$ (for brevity, henceforth referred to simply as $S^2$) by induction, adding at each stage $\kappa^+$ many models.

We define $S_\alpha,T_\alpha$ for $\alpha<\kappa^{++}$ by induction, such that $|S_\alpha|\leq \kappa^+$, and $|T_\alpha|=\kappa^+$.  Assume that for some $\alpha<\kappa^{++}$ we have defined $S_\beta,T_\beta$ for all $\beta<\alpha$. If $\alpha$ is limit, set $S_\alpha := \bigcup_{\beta<\alpha}S_\beta$. Note that since $\alpha<\kappa^{++}$, we indeed have $|S_\alpha|\leq|\alpha|\cdot \kappa^+\leq \kappa^+$. If $\alpha$ is a successor, say $\alpha=\beta+1$, let $S_{\alpha}:=(S_\beta)^\frown(T_\beta)$, and indeed $|S_\alpha|\leq\kappa^++\kappa^+=\kappa^+$. We have left to define $T_\alpha$ in both cases.

For every $X\in S_\alpha$, $M^*\models |X|=j(\kappa)$, and so $M^*\models \sup(X\cap j(\kappa^{++}))<j(\kappa^{++})$. Since $|S_\alpha| \leq \kappa^+$, also $\{\sup (X\cap j(\kappa)^{++}):X\in S_\alpha\}$ is bounded in $j(\kappa^{++})$ (which is of cofinality $\kappa^{++}$ in $V^*$), whereas $j''\kappa^{++}$ is unbounded there.
In particular we can find an ordinal $\eta^\alpha_0<\kappa^{++}$ such that $j(\eta^\alpha_0)>\sup_{X\in S_\alpha} (\sup (X\cap j(\kappa^{++})))$.

Let $A^\alpha_0=X_{p(\alpha)\cup \{j(\eta^\alpha_0)\}}$ obtained by Lemma \ref{1.richness}. Assume now that for some $\mu<\kappa^+$ we have defined $A^\alpha_{\mu'}$ for all $\mu'<\mu$. As before, since $|\mu|\leq \kappa<\kappa^{++}$, it holds that $\sup_{\mu'<\mu}(\sup(A^\alpha_{\mu'}\cap j(\kappa^{++})))<j(\kappa^{++})$, and since $j''\kappa^{++}$ is unbounded in $j(\kappa^{++})$, there is some $\eta^\alpha_\mu<\kappa^{++}$ such that $j(\eta^\alpha_\mu)>\sup_{\mu'<\mu}(\sup(A^\alpha_{\mu'}\cap j(\kappa^{++})))$.

Again, by Lemma \ref{1.richness} there is a model $A^\alpha_\mu$ such that

$$\bigcup_{\mu'<\mu} A^\alpha_{\mu'}\cup\{j(\eta^\alpha_\mu),j(\mu)\}\subseteq A^\alpha_\mu$$

Finally, set $T_\alpha:=\langle A^\alpha_\mu:\mu<\kappa^+\rangle$. Note that since $j(\mu)\in A^\alpha_\mu$ for each $\mu<\kappa^+$, and since $j''\kappa^+$ is unbounded in $j(\kappa^+)$, we have that $\langle A^\alpha_\mu\cap j(\kappa^+):\mu<\kappa^+\rangle$  is unbounded in $j(\kappa^+)$.
Note as well that the sequence $\langle\eta^\alpha_\mu:\mu<\kappa^+\rangle$ is strictly increasing, and $\eta^\alpha_0>\eta^\beta_\mu$ for all $\alpha>\beta$ and all $\mu<\kappa^+$. So the sequence $\langle\eta^\alpha_\mu:(\alpha,\mu)\in\kappa^{++}\times\kappa^+\rangle$ with the lexicographical order, is strictly increasing.

This finishes the inductive definition of $S^2$, as described in the following figure.

\begin{center}
\begin{tikzpicture}

\draw [thick] (0,0) -- (10,0);
\draw [thick] (0,-0.2) -- (0,0.2);
\draw [thick] (10,-0.2) -- (10,0.2);

\draw [thick] (0,-2) -- (10,-2);
\draw [dashed] (0,-1) -- (10,-1);

\node at (0,0) [left] {$j(\kappa^{++})$};
\node at (0,-1) [left] {$j(\kappa^{+})$};

\draw [thick] (0,0) -- (0,-2);
\draw [thick] (1,0) -- (1,-2);
\draw [thick] (2,0) -- (2,-2);

\draw [thick] (5,0.1) -- (5,-2);
\node at (3.5,0.15) [above] {...};

\draw [decorate, decoration = {calligraphic brace},very thick] (0.05,0.55) --  (4.95,0.55);
\node at (2.5,0.7) [above] {$S_{\alpha}$};

\draw [decorate, decoration = {calligraphic brace},very thick] (5.05,0.55) --  (6.95,0.55);
\node at (6,0.7) [above] {$T_{\alpha}$};

\draw [thick] (7,0) -- (7,-2);

\node at (0,-0.9) [circle,fill,inner sep=1pt]{};
\draw  (0,-0.9) -- (10,0);
\fill [gray] (0,-2) -| (1,-1);
\fill [gray] (1,-2) -| (2,-1);

\fill [gray] (5,-2) -| (7,-1);

\draw [thick, dotted] (6,-0.36) -- (6,-1);
\draw [thick] (6,-2) -- (6,-1.5);
\node at (6,0) [above] {$A_{\mu}^{\alpha}$};
\draw [thick] (6,-0.1) -- (6,0.1);
\draw [thin,<-] (0.1,0.1) -- (6,0.1);

\end{tikzpicture}
\end{center}

%To prove $2$, recall that for any $X$ in $S^2$ there is some $\alpha<j(\kappa^{+3})$ for which $X\in T_\alpha\subseteq S^{+3}$ and some $\beta<j(\kappa)^{++}$ that is the index of $X$ in $T_\alpha$. Hence, we can write its set of predecessors as $(T_\alpha\upharpoonright\beta)\cup S_\alpha$. By property $4$ of the induction hypothesis for $T_\alpha$ applied to $m\geq n+1$, $X$ has an element $j(\xi_m)>\sup_{A\in T_\alpha\upharpoonright\beta}(\sup(A\cap j(\kappa^{+m})))$, and by the above construction $X$ has an element $j(\eta^m_\alpha)>\sup_{A\in S_\alpha}(\sup(A\cap j(\kappa^{+m})))$ (recalling that $A^\alpha\subseteq X$). Taking $\zeta_m=\max(\eta_m,\xi_m)$, we get that $j(\zeta_m)\in X$ is above $\sup_{A\in S_\alpha\cup T_\alpha\upharpoonright\beta}(\sup(A\cap j(\kappa^{+3}))$ as required.

To prove Property $2$, let $Y\in \mathcal{P}^{M^*}_{j(\kappa)^+}(E)$ and find some $\beta<\kappa^{++}$ such that $p(\beta)=Y$. Then $A^\beta_0\in T_\beta$ will satisfy $p(\beta)=Y\subseteq A^\beta_0$ as required.

To prove $(*)_2$, let $X^*\subseteq j(\kappa^{++})\cap A^\alpha_\mu\cap \bigcup_{B\in S^2\upharpoonright\alpha+\mu} B$ be an initial segment, for some $\alpha<\kappa^{++}$ and $\mu<\kappa^+$.
We will prove that $X^*$ is covered by $\leq \kappa$ many predecessors, and eventually get the desired covering of the full set.
Note that the set of predecessors of $A^\alpha_\mu$ can be split into two sets - those within $T_\alpha$ before $A^\alpha_\mu$, and all those in $S_\alpha$. thus we have that $X^*\subseteq \bigcup S_\alpha\cup\bigcup T_\alpha\upharpoonright\mu$.
Since $|T_\alpha\upharpoonright\mu|=|\mu|\leq \kappa$, we can assume that $X^*\subseteq S_\alpha$, and add all of $T_\alpha\upharpoonright\mu=\{A^\alpha_{\mu'}:\mu'<\mu\}$ to the family covering $X^*$ in the end.
We proceed by induction on $otp(X^*)$.

If $otp(X^*)$ is a successor, then we can omit $\max X^*$, use the induction hypothesis for $X^*\setminus\{\max X^*\}$,
and add one model containing $\max X^*$ itself.
For limit $otp(X^*)$, first assume $cof(otp(X^*))\leq \kappa$, and let $C\subseteq\sup X^*$ be cofinal with $otp(C)\leq \kappa$.
Since for each $\xi\in C$ it holds that $otp(X^*\cap\xi)<otp(X^*)$, we can use the induction hypothesis to get $\leq \kappa$ many predecessors of $A^\alpha_\mu$ covering $X^*\cap\xi$.
Then, since there are $\leq \kappa$ many such $\xi$'s, we get $\leq \kappa\cdot\kappa=\kappa$ many predecessors of $A^\alpha_\mu$ covering $\bigcup_{\xi\in C}X^*\cap\xi=X^*$.

Finally, we have left to deal with the case where $cof(otp (X^*))>\kappa$. Denote $\alpha^*=\sup X^*$.
Note that since $A^\alpha_\mu\cap \alpha^*\supseteq X^*\cap \alpha^*$ is unbounded in $\alpha^*$ and $M^*\models|A^\alpha_\mu\cap\alpha^*|\leq j(\kappa)$, we get that $M^*\models cof(\alpha^*)\leq j(\kappa)$.
Denote $\chi=cof^{V^*}(\alpha^*)>\kappa$, and let $\langle\nu_\xi:\xi<\chi\rangle\subseteq X^*$ be a cofinal sequence in $\alpha^*$.
By the assumption, for each $\xi<\chi$ there is some $X_\xi\in S_\alpha$ such that $\nu_\xi\in X_\xi$. Denote $X_\xi=A^{\alpha_\xi}_{\mu_\xi}$
By moving to a subsequence of the same length (thus staying cofinal in $\alpha^*$), we can assume that the sequence $\langle X_\xi:\xi<\chi\rangle$ is increasing in the order of $S_\alpha$.

Recall that $X_\xi\cap j''\kappa^{++}$ is unbounded in $\sup(X_\xi\cap j(\kappa^{++}))$ (as $X_\xi\in \mathcal{F}^2_{A,E}$), so since $\nu_\xi,j(\eta^{\alpha_\xi}_{\mu_\xi})\in X_\xi\cap j(\kappa^{++})$ (where $j(\eta^{\alpha_\xi}_{\mu_\xi})\in A^{\alpha_\xi}_{\mu_\xi} = X_{\xi}$ is as in the construction of $T_{\alpha_\xi}$) we can choose for each $\xi<\chi$ an ordinal $j(\eta_\xi)\in X_\xi\cap j''\kappa^{++}$ above $\max(\nu_\xi,j(\eta^{\alpha_\xi}_{\mu_\xi}))$.
We get a sequence $\langle \eta_\xi:\xi<\chi\rangle$ such that for each $\tau<\xi<\chi$ we have $j(\eta_\xi)\geq j(\eta^{\alpha_\xi}_{\mu_\xi})>j(\eta_\tau)$, as $j(\eta_\tau)\in X_\tau$ which is previous to $X_\xi$, using the definition of $\eta^{\alpha_\xi}_{\mu_\xi}$.
As $j$ is order preserving, the sequence $\langle \eta_\xi:\xi<\chi\rangle$ is increasing.

We would like to find a model $A\in S_\alpha$ that has an element in $j(\kappa^{++})$ that is $\geq\alpha^*$.
Assume that there are no such model and ordinal element, i.e. for all $A\in S_\alpha$ and all $\gamma\in A\cap j(\kappa)^{++}$, $\alpha^*>\gamma$.
In particular
$\alpha^*>j(\eta_\xi)$ for all $\xi<\chi$.
This implies that $\alpha^*\geq\bigcup_{\xi<\chi} j(\eta_\xi)$.
But by the choice of $\eta_\xi$ we have that $\alpha^*=\bigcup_{\xi<\chi} \nu_\xi\leq\bigcup_{\xi<\chi} j(\eta_\xi)$. We can now write:

$$\alpha^*=\bigcup_{\xi<\chi} j(\eta_\xi) = j\left(\bigcup_{\xi<\chi}\eta_\xi\right)$$

Where in the last equality we use the fact that $\chi>\kappa$ is a continuity point of $j$. But now, since the $\eta_\xi$'s are increasing we get:

$$M^{*}\models cof(\alpha^*)=j\left(cof\left(\bigcup_{\xi<\chi} \eta_\xi\right)\right)
= j(\chi)>j(\kappa)$$

Contradicting the fact that $M^*\models cof(\alpha^*)\leq j(\kappa)$, obtained above.

So there must be a model $A\in S_\alpha$ and $\gamma\in A\cap j(\kappa^{++})$,
such that $\gamma\geq\alpha^*$. Denote by $\gamma^*$
the minimal such ordinal, and its model by $A\in S^2$.
We would like to show that $\gamma^*=\alpha^*$.

Assume otherwise, that $\gamma^{*}>\alpha^{*}$. If $\gamma^{*}=\gamma+1$
then also $\gamma\in A$, contradicting minimality, so $\gamma^{*}$ must be a limit. Take $C_{\gamma^*}\subseteq\gamma^*$ be the $\vartriangleleft$-minimal club in $\gamma^*$ of minimal order type, so $C_{\gamma^*}\in A$. Since $\gamma^*<j(\kappa^{++})$, and by the choice of $C_{\gamma^*}$, we have that $otp(C_{\gamma^*})\leq j(\kappa^+)$, and so there is some $\delta^*<j(\kappa^+)$
such that $\alpha^*\leq C_{\gamma^*}(\delta^*)<\gamma^*$.
Recall that there is some $\rho<\alpha$ such that $A\in T_\rho$, so we can use the fact that $\langle B\cap j(\kappa^+):B\in T_\rho\rangle$ is unbounded in $j(\kappa^+)$ to get a model $B\in T_\rho$ such that $\delta^* < B\cap j(\kappa^+)$ and $\gamma^*\in A\subseteq B$ (as $T_\rho$ is $\subseteq$-increasing).
But now we have that $B\in S_\alpha$ and $C_{\gamma^*}(\delta^*)\in B$,
contradicting minimality of $\gamma^*$.
Hence, we get that $\gamma^{*}=\alpha^{*}$,
meaning $\alpha^{*}\in A$.

%Prove by induction that for all $\beta$ the sequence $S_{\beta}$ satisfies $(*)_2$. Since for all $X\in S^2$ there is some $\beta<j(\kappa)^{++}$ for which $X\in S_\beta$, this will prove $(*)_2$ for $S^2$. For $\beta=0$, the property holds vacuously.

%For limit $\beta$, the induction hypothesis states that for every $\alpha<\beta$, $S_{\alpha}$ satisfies $(*)_2$. In particular, for any $X\in S_{\beta}$ there is some $\alpha<\beta$ for which $X\in S_{\alpha}$, and so $(*)_2$ is satisfied for that $X$. Taking into account each such $X$ separately, we can deduce that $(*)_2$ holds for $S_\beta$.

%For successor $\beta=\alpha+1$, we have that $S_\beta=(S_\alpha)^\frown(T_\alpha)$ where $S_\alpha$ satisfies $(*)_2$, so it is enough to prove the result for $X$ added after $S_\alpha$.

Finally, let $B\in T_\rho$ be such that $A^\alpha_\mu\cap j(\kappa^+)<B\cap j(\kappa^+)$ and $A\subseteq B$, and show that $X^*\subseteq B$.
Let $t_{\alpha^*}:|\alpha^*|^{M^*}\rightarrow\alpha^*$ be the $\vartriangleleft$-minimal bijection, so since $\alpha^*\in B\cap A^\alpha_\mu$ we have that $t_{\alpha^*}\in B\cap A^\alpha_\mu$ as well.
Take some $\nu\in X^*\subseteq A^\alpha_\mu$, and since $\nu<\alpha^*<j(\kappa^{++})$ we have that $|\alpha^*|^{M^*}\leq j(\kappa^{+})$, and so $t_{\alpha^*}^{-1}(\nu)\in A^\alpha_\mu\cap j(\kappa^+)=B\cap j(\kappa^+)$.
Since $t_{\alpha^*}\in B$, we get that $\nu=t_{\alpha^*}(t_{\alpha^*}^{-1}(\nu))\in B$, as required.

%Define a walk from $\alpha^*$ to $\nu$ in $X$ using the $\vartriangleleft$-minimal clubs $C_*$, in the following way:
%\begin{align*}
%\alpha_0= & \alpha^*\\
%\alpha_{k+1}= & \min\left(C_{\alpha_{k}}\backslash \nu\right)
%\end{align*}
%This walk must end after finitely many steps, since it is a decreasing sequence of ordinals, say at stage $k_0$ with $\alpha_{k_0}=\nu$. Since $j(\kappa)^{++}>\alpha_0>\cdots>\alpha_{k_0}$, we have that for all $k\leq k_0, otp(C_k)\leq j(\kappa)^+$.
%Let $\delta_k< j(\kappa)^+$ for each $k\leq k_{0}$ be the ordinal such that $C_{\alpha_{k}}(\delta_{k})=\alpha_{k+1}$. Notice that $\forall k\leq k_{0},\delta_{k}\in X\cap j\left(\kappa^+\right)$
%by definability, and so $\forall k\leq k_{0},\delta_{k}\in B$ as well. Since $\alpha^*\in A\subseteq B$, we can define by recursion a sequence in $B$:
%\begin{align*}
%\beta_0= & \alpha^*\\
%\beta_{k+1}= & C_{\beta_k}(\delta_{k})
%\end{align*}
%But for all $k\leq k_{0}$ we have that $\alpha_{k}=\beta_{k}\in B$. In particular $\beta_{k_{0}}=\alpha_{k_{0}}=\nu\in B$, as required.

\end{proof}

\newpage
\section{Settings and Notations for the General Cases}\label{settings}

We now generalize the definitions made in the previous section, as well as make new constructions that lay the groundwork for the continuation of the induction.

\begin{definition}
    For each ordinal $\gamma$ and model $X$, denote $\delta_X^\gamma:=\sup(X\cap j(\kappa^{+\gamma}))$.
\end{definition}

\begin{definition}\label{suitable}
    For an ordinal $\gamma$, a pair $(A,E)\in M^*$ will be said to be $\gamma$-suitable if
    \begin{enumerate}
        \item $M^*\models E\preceq \langle H_\theta,\vartriangleleft\rangle,|E| = j(\kappa^{+\gamma}),j(\kappa^{+\gamma})\subseteq E$

        \item $M^*\models A\preceq E,|A|=j(\kappa)$.

        \item $\delta^{\gamma+1}_A=E\cap j(\kappa^{+\gamma+1})$

        \item $j''\kappa^{+\gamma+1}\cap A$ is unbounded in $\delta^{\gamma+1}_A$
    \end{enumerate}

    If $A,E$ satisfy only $1,2$ above, then $(A,E)$ will be said to be $\gamma$-pre-suitable.
\end{definition}

Note that Property $1$ implies that $E\cap j(\kappa^{+\gamma+1})$ is an ordinal.

\begin{definition}\label{4. approx}
     For an ordinal $\gamma$ and a $\gamma+1$-pre-suitable pair $(B,F)\in M^*$, a $j(\kappa^{+\gamma+1})$-approximating sequence is a sequence $\langle E_\alpha:\alpha<j(\kappa^{+\gamma+1})\rangle$ such that for every $\alpha<j(\kappa^{+\gamma+1})$:
    \begin{enumerate}
        \item $B\preceq E_\alpha\preceq F$

         \item If $\alpha<\beta$ then $E_\alpha\preceq E_\beta$.

        \item If $\alpha$ is limit then $E_\alpha=\bigcup_{\beta<\alpha} E_\beta$.

        \item $\bigcup_{\beta<j(\kappa^{+\gamma+1})} E_\beta = F$

        \item $j(\kappa^{+\gamma})\cup \alpha \subseteq E_\alpha$

        \item $|E_\alpha|^{M^*}=j(\kappa^{+\gamma})$

        \item $E_\alpha\cap j(\kappa^{+\gamma+1})\in j(\kappa^{+\gamma+1})$ is an ordinal (this is a consequence of Properties $5,6$ along with the fact that $E_\alpha\preceq H_\theta$. It is stated explicitly for the convenience of the reader).

    \end{enumerate}
\end{definition}

Fix for each $\gamma+1$-pre-suitable pair, an approximating sequence as above (as is easily obtained by inductive application of the Löwenheim-Skolem-Tarski Theorem), and define the set

$$C^{\gamma+1}_F=\{E_\alpha\cap j(\kappa^{+\gamma+1}):\alpha<j(\kappa^{+\gamma+1})\} \subseteq j(\kappa^{+\gamma+1})$$

Note that from Property $5$, $C^{\gamma+1}_F$ is unbounded in $j(\kappa^{+\gamma+1})$ and from Property $3$ it is closed, so it is a club.

The following lemma allows us to get $\gamma$-suitable pairs from $\gamma+1$-pre-suitable pairs (which are easily obtainable from the Löwenheim-Skolem-Tarski Theorem), giving us both that there are $\gamma$-suitable pairs, whence this is not a vacuous definition, and provides us a way to use the induction hypothesis for $\gamma$ in the case of $\gamma+1$.

\begin{lemma}\label{set.gamma+1 to gamma suitable}
    If $(B,F)$ is a $\gamma+1$-pre-suitable pair, and $Y\in \mathcal{P}^{M^*}_{j(\kappa)^+}(F)$, then there are $E,A\in M^*$ where $E$ is one of the elements in the $j(\kappa^{+\gamma+1})$-approximating sequence for $F$, $Y\cup B\subseteq A$, and $(A,E)$ is a $\gamma$-suitable pair.
\end{lemma}

\begin{proof}
    Build two sequences $\langle \mu_n:n<\omega\rangle\subseteq j''\kappa^{+\gamma+1}$ and $\langle c_n:n<\omega\rangle\subseteq C^{\gamma+1}_F$ in the following way:

    Since $|B|,|Y|\leq j(\kappa)$ and since $C^{\gamma+1}_F$ and $j''\kappa^{+\gamma+1}$ are unbounded in $j(\kappa^{+\gamma+1})$, we can find $c_0>\mu_0>\sup((B\cup Y)\cap j(\kappa^{+\gamma+1}))$ such that $\mu_0\in j''\kappa^{+\gamma+1}, c_0\in C^{\gamma+1}_F$. If for some $n<\omega$, the ordinals $\mu_n,c_n$ are defined, then since $j''\kappa^{+\gamma+1}$ and $C^{\gamma+1}_F$ are unbounded in $j(\kappa^{+\gamma+1})$, we can choose $c_{n+1}>\mu_{n+1}>c_n$. After $\omega$ many steps, we get $\mu:=\bigcup_{n<\omega} \mu_n=\bigcup_{n<\omega} c_n\in C^{\gamma+1}_F$.

    Let $E$ be the model from the $j(\kappa^{+\gamma+1})$-approximating sequence for $F$ such that $E\cap j(\kappa^{+\gamma+1}) = \mu$. Now, using the Löwenheim-Skolem-Tarski theorem, we can obtain a model $A\preceq E$ containing $Y\cup B\cup \langle \mu_n:n<\omega\rangle$ of cardinality $j(\kappa)$. Hence $\delta^{\gamma+1}_A \geq \mu$, and from $A\subseteq E$ we get the opposite inequality, and so we have equality $\delta^{\gamma+1}_A=\mu=E\cap j(\kappa^{+\gamma+1})$.

    Property $1$ holds since $E$ is from the $j(\kappa^{+\gamma+1})$-approximating sequence, and Properties $2,3$ are also satisfies by the construction. By asserting that $\langle \mu_n:n<\omega\rangle\subseteq A\cap j''\kappa^{+\gamma+1}$, we get that Property $4$ holds. Hence $(A,E)$ is a $\gamma$-suitable pair, as required.
\end{proof}

\begin{definition}\label{set.good models}
    Let $A,E\in M^*$ be models with $A\preceq E$. Denote by $\mathcal{F}^{\gamma}_{A,E}$ the family of all models $X\in M^*$ such that :
    \begin{enumerate}
        \item $M^*\models A\preceq X\preceq E$.

        \item $M^*\models |X|=j(\kappa),j(\kappa)\subseteq X$.

        \item $j''\kappa^{+\gamma}\cap X$ is unbounded in $\delta_X^{\gamma}$.

        \item For any increasing sequence of ordinals $D\subseteq X$ with cofinality $>\omega$, we have that $\bigcup D\in X$

        \end{enumerate}
\end{definition}

We now show a direct analogue of Lemma \ref{1.richness} for general $\gamma$. The proof is exactly the same as for the special case of $\gamma=2$.

\begin{lemma}\label{4. richness}
    For any $\gamma$, $\gamma$-suitable pair $(A,E)$, and $Y\in\mathcal{P}^{M^*}_{j(\kappa)^+}(E)$, there is some $X\in\mathcal{F}^\gamma_{A,E}$ such that $Y\subseteq X$. In particular, $\mathcal{F}^\gamma_{A,E}\neq\emptyset$.
\end{lemma}

\begin{proof}
    Let $A,E,Y$ be as above. Using the Löwenheim-Skolem-Tarski theorem, we build $\omega$ many models increasingly capturing all sequences of ordinals
    %and elements of $j''\kappa^{+\gamma+1}$
    in order to satisfy $3,4$ in Definition \ref{set.good models}, and then take union.

    Begin by using Löwenheim-Skolem-Tarski to build a model $X^0$ such that:

    \begin{enumerate}
        \item $M^*\models X^0\preceq E$
        \item $M^*\models|X^0|=j(\kappa)$
        \item $A,Y\subseteq X^0$
    \end{enumerate}

    Now, define inductively $X^{k}$ for $k<\omega$ - assume $X^k$ is defined, and denote by $\langle x_{\alpha}^k:\alpha<\psi_k\rangle$  the increasing sequence of all of its ordinals, noting that $|\psi_k| = j(\kappa)$.
    %In addition, since $X^k\cap j(\kappa^{+\gamma+1})$ is bounded in $j(\kappa^{+\gamma+1})$ ($|X^k|=j(\kappa)$), we can use property $4$ of $\gamma$-suitable pairs to take some $\xi^k\in j''\kappa^{+\gamma+1}\cap E$ above $\sup(X^k\cap j(\kappa^{+\gamma+1}))<E\cap j(\kappa^{+\gamma+1})$.
    Build $X^{k+1}$ using Löwenheim-Skolem-Tarski such that:

    \begin{enumerate}
        \item $M^*\models X^{k+1}\preceq E$
        \item $M^*\models|X^{k+1}|=j(\kappa)$
        \item $X^k\subseteq X^{k+1}$
        \item $\forall\beta<\psi_k, \bigcup_{\alpha<\beta} x_\alpha^k\in X^{k+1}$

        %\item For all $1<\alpha<\kappa, \xi^k_\alpha\in X^{k+1}$
    \end{enumerate}

    Now, we can define $X=\bigcup _{k<\omega}X^k$. Note that $A,Y\subseteq X^{0}\subseteq X$ so the property stated in the lemma is satisfied. Next prove that the properties of Definition \ref{set.good models} are met:
    \begin{enumerate}
        \item Since the sequence $\langle X^k:k<\omega\rangle$  is an $\omega$-sequence of elements of $M^*$, and $M^*$ is closed under $\omega$-sequences then also $X\in M^*$. It is an elementary submodel of $E$ as an increasing union of such, and so also an elementary submodel of $\langle H_\theta^{M^*},\vartriangleleft\rangle$.

        \item From the construction, all of the models $X^k$ are of $M^*$-size $j(\kappa)$, and as the union of $\omega$-many such models, so is $X$.

        %\item Let $1<\alpha<\kappa$ and some $\eta\in \sup(X\cap j(\kappa^{+\alpha}))$, so there is some $\beta\in X\cap j(\kappa^{+\alpha})$ such that $\beta\geq \eta$. By the definition of $X$, there is some $k<\omega$ such that $\beta\in X^k\cap j(\kappa^{+\alpha})$. By the choice of $\xi^k_\alpha\in j''\kappa^{+\alpha}$, we have that $\xi^k_\alpha>\sup(X^k\cap j(\kappa^{+\alpha}))>\beta$, and $\xi^k_\alpha\in X^{k+1}\subseteq X$. Thus $j''\kappa^{+\alpha}\cap X$ is unbounded in $\sup(X\cap j(\kappa^{+\alpha}))$.

        \item Now, let $\langle d_{\alpha}:\alpha<\psi\rangle =D\subseteq X$ be an increasing sequence of ordinals with $cof(\psi)>\omega$, and assume that $\psi$ is regular. Thus $\psi$ is uncountable, and $X$ is the union of countably many sets, so by the pigeonhole principle there is some $k<\omega$ such that for unboundedly many $\alpha$'s we have $d_\alpha\in X^k$. Denote the set of these $\alpha$'s by $S$, and note that $\bigcup D=\cup_{\alpha\in S} d_\alpha$. From the last requirement on $X^{k+1}$ we have that $\bigcup D=\cup_{\alpha\in S} d_\alpha\in X^{k+1}\subseteq X$, as required.
    \end{enumerate}

    We have already shown above that $X\preceq E$, and so $X\in\mathcal{F}^\gamma_{A,E}$ and $Y\subseteq X$, as required.
\end{proof}

\begin{lemma}\label{set.pw image unbounded gamma}
    Let $(A,E)$ be a $\gamma$-suitable pair, then for any $X\in\mathcal{F}^\gamma_{A,E}$ we have that $X\cap j''\kappa^{+\gamma+1}$ is unbounded in $\delta^{\gamma+1}_X$. In particular, if $(B,F)$ is a $\gamma+1$-suitable pair with $B\preceq A\preceq E\preceq F$ then $\mathcal{F}^\gamma_{A,E}\subseteq \mathcal{F}^{\gamma+1}_{B,F}$.
\end{lemma}

\begin{proof}
    Let $X\in\mathcal{F}^\gamma_{A,E}$. We have that  $A\cap j(\kappa^{+\gamma+1})\subseteq X\cap j(\kappa^{+\gamma+1})\subseteq E\cap j(\kappa^{+\gamma+1})$, and hence $\delta^{\gamma+1}_A \leq \delta^{\gamma+1}_X \leq E\cap j(\kappa^{+\gamma+1})$. But now since $\delta^{\gamma+1}_A=E\cap j(\kappa^{+\gamma+1})$, we deduce the equality $\delta^{\gamma+1}_A=\delta^{\gamma+1}_X$.

    From Property $4$ in Definition \ref{suitable}, we have that $j''\kappa^{+\gamma+1}\cap A\subseteq j''\kappa^{+\gamma+1}\cap X$ is unbounded in $\delta^{\gamma+1}_X$, and we get the property for $X$ as well.
\end{proof}

The conclusion stated at the end of this lemma is the reason in Definition \ref{suitable} we require unboundedness in $\delta_A^{\gamma+1}$ for a $\gamma$-suitable pair.
In this way, we can use models from $\mathcal{F}^\gamma_{A,E}$ in the construction of a range sequence for $\gamma+1$, and they will be elements of $\mathcal{F}^{\gamma+1}_{B,F}$.

Lastly, for the case where $\gamma$ is limit, we construct a coherent sequence of $\alpha$-suitable pairs for all $\alpha<\gamma$.

\begin{lemma}\label{lim.omega to n}
    If $(A,E)$ is a $\gamma$-suitable pair for limit $\gamma$, and $Y\in \mathcal{P}^{M^*}_{j(\kappa^+)}(j(\kappa^{+\gamma}))$,
    then there is an increasing sequence $\langle E^\alpha:\alpha<\gamma\rangle$ and a model $A'$ such that for every $\alpha<\beta<\gamma$,
    $(A',E^\alpha)$ is an $\alpha$-suitable pair,
    $A\cup Y\subseteq A'\preceq E^\alpha\preceq E^\beta\preceq E$,
    and $\delta^{\gamma+1}_{A'}=\delta^{\gamma+1}_{E^\alpha}=\delta^{\gamma+1}_A$.
\end{lemma}

\begin{remark}
    The lemma also implies that $\mathcal{F}^{\alpha}_{A',E^\alpha}\subseteq \mathcal{F}^{\gamma+1}_{A,E}$, by calculations similar to those done in \ref{set.pw image unbounded gamma}.
\end{remark}

\begin{proof}
   Working in $M^*$, construct a model $E_0^0\preceq E$ be such that $j(\kappa),Y,A\subseteq E_0^0$ and $|E_0^0|^{M^*}=j(\kappa)$.
   By induction assume that $E_0^\beta$ is constructed for all $\beta<\alpha$ for some $\alpha<\gamma$, and choose a model $E_0^{\alpha}\preceq E$ such that $j(\kappa^{+\alpha}),\bigcup_{\beta<\alpha} E_0^\beta\subseteq E_0^{\alpha}$ and $|E_0^{\alpha}|^{M^*}=j(\kappa^{+\alpha})$.
   We get an increasing sequence $\langle E_0^\alpha:\alpha<\gamma\rangle$.

    Now assume we have built an increasing sequence $\langle E_k^\alpha:\alpha<\gamma\rangle$ for some $k<\omega$, such that for each $\alpha<\gamma,|E^\alpha_k|^{M^*}=j(\kappa^{+\alpha})$, and define the sequence $\langle E_{k+1}^\alpha:\alpha<\gamma\rangle$.
    Let

    $$F_k = \{\sup (E_k^\alpha\cap j(\kappa^{+\beta+1})):\alpha\leq\beta<\gamma\}$$

    and note that $|F|^{M^*}=|\gamma|\leq\kappa^{+\gamma}\leq j(\kappa)$.
    Since $|E^0_k|^{M^*}=j(\kappa)$ and $j(\kappa^{+\alpha+1})$ is regular in $M^*$, $\sup(E^0_k\cap j(\kappa^{+\alpha+1}))<j(\kappa^{+\alpha+1})$, and since $j''\kappa^{+\alpha+1}$ is unbounded in $j(\kappa^{+\alpha+1})$, we can choose (in $V^*$) for each $\alpha<\gamma$ some $\xi^\alpha_k\in j''\kappa^{+\alpha+1}$ above $\sup(E^0_k\cap j(\kappa^{+\alpha+1}))$.
    Let $E_{k+1}^0\preceq E$ be such that $j(\kappa)\cup \{\xi^\alpha_k:\alpha<\gamma\}\cup F_k\subseteq E_{k+1}^0$ and $|E_{k+1}^0|^{M^*}=j(\kappa)$.
    Again we used that $|\gamma|\leq j(\kappa)$, and that $j(\kappa)\cup \{\xi^\alpha_k:\alpha<\gamma\}\subseteq j(\kappa^{+\gamma})\subseteq E$.
    Assuming that $E_{k+1}^\beta$ is constructed for all $\beta<\alpha$ for some $\alpha<\gamma$, let $E_{k+1}^{\alpha}\preceq E$ be such that $j(\kappa^{+\alpha})\cup \bigcup_{\beta<\alpha} E_{k+1}^\beta\cup E_k^\alpha\subseteq E_{k+1}^\alpha$ and $|E_{k+1}^\alpha|^{M^*}=j(\kappa^{+\alpha})$.
    This is possible since $j(\kappa^{+\alpha})\subseteq j(\kappa^{+\gamma})\subseteq E$ and $E_{k+1}^\beta\cup E_k^\alpha\subseteq E$.

    Eventually we get a sequence $\langle E_k^\alpha:\alpha<\gamma,k<\omega\rangle$.
    For each $\alpha<\gamma$ let $E_\omega^\alpha = \bigcup_{k<\omega} E_k^\alpha$.
    Since all the $E_k^\alpha$ are elementary submodels of $E$, we have that $\langle E_k^\alpha:k<\omega\rangle$ is an elementary chain, so $E_\omega^\alpha$ is also an elementary submodel of $E$.

    \begin{claim}\label{lim.claim1}
        For all $\alpha\leq\beta\leq\delta<\gamma$, $\sup \left(E_\omega^\alpha\cap j(\kappa^{+\delta+1})\right) = \sup \left(E_\omega^\beta\cap j(\kappa^{+\delta+1})\right)$.
    \end{claim}

    \begin{proof}
        To prove $\leq$, recall that $E_k^\alpha\cap j(\kappa^{+\delta+1})\subseteq E_k^\beta\cap j(\kappa^{+\delta+1})$ for all $k<\omega$, whence we get by taking union that $E_\omega^\alpha\cap j(\kappa^{+\delta+1})\subseteq E_\omega^\beta\cap j(\kappa^{+\delta+1})$.

        To prove $\geq$, let there be some $\xi\in E_\omega^\beta\cap j(\kappa^{+\delta+1})$, and prove that there is some $\zeta\in E_\omega^\alpha\cap j(\kappa^{+\delta+1})$ above $\xi$.
        By the definition of $E_\omega^\beta$, there is some $k<\omega$ such that $\xi\in E_k^\beta\cap j(\kappa^{+\delta+1})$, so $\xi<\sup(E^\beta_k\cap j(\kappa^{+\delta+1}))\in F_k\subseteq E^{0}_{k+1}$.
        Thus $\zeta:=\sup(E^\beta_k\cap j(\kappa^{+\delta+1}))$ is as desired, since $\xi<\zeta\in E^{0}_{k+1}\subseteq E^\alpha_{k+1}\subseteq E^\alpha_\omega$.
    \end{proof}

    \begin{claim}\label{lim.claim2}
        For every $\alpha<\gamma$, $\sup \left(E_\omega^\alpha\cap j(\kappa^{+\gamma+1})\right) = \delta^{\gamma+1}_A$
    \end{claim}

    \begin{proof}
        Since $A\subseteq E_0^0\subseteq E_0^\alpha$, we have that $A\cap j(\kappa^{+\gamma+1})\subseteq E_\omega^\alpha\cap j(\kappa^{+\gamma+1})$, so it must hold that $\delta^{\gamma+1}_A\leq \sup \left(E_\omega^\alpha\cap j(\kappa^{+\gamma+1})\right)$.
        On the other hand, $E_\omega^\alpha\subseteq E$, and since $E\cap j(\kappa^{+\gamma+1}) = \delta^{\gamma+1}_A$ ($(A,E)$ is a $\gamma$-suitable pair), we have that $\delta^{\gamma+1}_A\geq \sup \left(E_\omega^\alpha\cap j(\kappa^{+\gamma+1})\right)$.
    \end{proof}

    Denote $A':=E^0_\omega$ and for each $\alpha<\gamma,E^\alpha:=E^\alpha_\omega$.
    Then indeed in $M^*$ it holds that $|A'|=j(\kappa), |E^\alpha|=j(\kappa^{+\alpha})$, and $j(\kappa^{+\alpha})\subseteq E^\alpha$.
    For $\alpha<\beta<\gamma$ it holds that $E^\alpha=\bigcup_{k<\omega} E^\alpha_k\subseteq \bigcup_{k<\omega} E^\beta_k=E^\beta$, as $E^\beta_k\subseteq E^\alpha_k$ for each $k<\omega$.

    Since for all $k<\omega$ and $\alpha<\gamma$, $E^\alpha_k\preceq E$, the sequence $\langle E^\alpha_k:k<\omega\rangle$ is an elementary chain, and so $A'\preceq E^\alpha\preceq E\preceq \langle H_\theta,\vartriangleleft\rangle$.
    Property $3$ in Definition \ref{suitable} follows from Claim \ref{lim.claim1}, and for Property $4$, let $\zeta<\delta^{\alpha+1}_{A'}$, so there is some $\xi\in A'\cap j(\kappa^{+\alpha+1})$ with $\xi>\zeta$. By the definition of $A'$ we have that there is some $k<\omega$ such that $\xi\in E^0_k\cap j(\kappa^{+\alpha+1})$, and so by choice of $\xi^\alpha_k$, $\xi^\alpha_k>\xi$.
    Now $\xi^\alpha_k\in E^0_{k+1}\cap j''\kappa^{+\gamma_\alpha+1}\subseteq A'\cap j''\kappa^{+\gamma_\alpha+1}$ is above $\zeta$, as required.

    Thus $(A',E^\alpha)$ is an $\alpha$-suitable pair with $A\preceq A'\preceq E^\alpha\preceq E$, and $\delta^{\gamma+1}_{A'}=\delta^{\gamma+1}_A$ by Claim \ref{lim.claim2}.
    The second equality follows from the fact that $\delta^{\gamma+1}_A\leq \delta^{\gamma+1}_{A'}\leq \delta^{\gamma+1}_{E^\alpha}\leq \delta^{\gamma+1}_E=\delta^{\gamma+1}_A$.
\end{proof}

In practice, we will take only cofinally many of the suitable pairs, for example only the successors, or some predetermined cofinal sequence in $\gamma$. Given this, we might tweak the indexation to fit more nicely with the proof at hand.
Next, we prove the following generalization of a technique used in the proof of the base case, that will come again in the successor case:

\begin{lemma}\label{not quite lemma}
    If $S\subseteq\mathcal{F}_{B,F}^{\gamma+1}$ is a sequence of models that is unbounded in $\mathcal{P}^{M^*}_{\aleph_0}(j(\kappa^{+\gamma}))$, $R\subseteq S$ a subsequence with $\left<\delta_X^{\gamma+1}\mid X\in R\right>$ increasing in the order of $S$, $X^*=\left<\nu_\xi\mid\xi<\chi\right>\subseteq j(\kappa^{+\gamma+1})\cap\bigcup R$ an increasing sequence of ordinals of regular length $\chi>\kappa$, and $\alpha^*:=\bigcup X^*$ satisfies $M^*\models cof(\alpha^*)\leq j(\kappa)$, then there is some $Z\in S$ for which $\alpha^*\in Z$.
\end{lemma}

\begin{proof}
    By the assumption, for each $\xi<\chi$ there is some $X_\xi\in R$ such that $\nu_\xi\in X_\xi$.
    By moving to a subsequence of the same length (thus staying cofinal in $\alpha^*$), we can assume that the sequence $\langle X_\xi:\xi<\chi\rangle$ is increasing in the order of $S$, whence also $\left<\delta_{X_\xi}^{\gamma+1}\mid\xi<\chi\right>$ is increasing.

    Since  $X_\xi\in R\subseteq \mathcal{F}_{B,F}^{\gamma+1}$ and $\nu_\xi<\delta_{X_\xi}^{\gamma+1}$, there is for each $\xi<\chi$ some $j(\eta_\xi)\in X_{\xi}\cap j''\kappa^{+\gamma+1}$ above $\nu_\xi$.
    Since $\left<\delta_{X_\xi}^{\gamma+1}\mid\xi<\chi\right>$ is strictly increasing, we can choose inductively $j(\eta_\xi)$ to be above $\delta_{X_\tau}^{\gamma+1}$ for all $\tau<\xi$, whence $\left<j(\eta_\xi)\mid \xi<\chi\right>$ is strictly increasing.

    Begin by finding a model $Z\in S$ that has an element in $j(\kappa^{+\gamma+1})$ that is $\geq\alpha^*$.
    Assume that there are no such model and ordinal element, i.e. for all $Z\in S$ and all $\gamma\in Z\cap j(\kappa^{+\gamma+1})$, $\alpha^*>\gamma$.
    In particular
    $\alpha^*>j(\eta_\xi)$ for all $\xi<\chi$, which  implies that $\alpha^*\geq\bigcup_{\xi<\chi} j(\eta_\xi)$.
    But by the choice of $\eta_\xi$ we have that $\alpha^*=\bigcup_{\xi<\chi} \nu_\xi\leq\bigcup_{\xi<\chi} j(\eta_\xi)$. Now, since $\chi>\kappa$ is a continuity point of $j$, can write:

    $$\alpha^*=\bigcup_{\xi<\chi} j(\eta_\xi) = j\left(\bigcup_{\xi<\chi}\eta_\xi\right)$$

    But now, since the $\eta_\xi$'s are increasing we get:

    $$M^{*}\models cof(\alpha^*)=j\left(cof\left(\bigcup_{\xi<\chi} \eta_\xi\right)\right)
    = j(\chi)>j(\kappa)$$

    contradicting the assumption.

    Thus there must be a model $Z\in S$ and $\tau\in Z\cap j(\kappa^{+\gamma+1})$,
    such that $\tau\geq\alpha^*$.
    Denote by $\tau^*$
    the minimal ordinal in $j(\kappa^{+\gamma+1})$ for which there is a model in $S$ containing it, and its model by $Z$.
    We would like to show that $\tau^*=\alpha^*$.

    Assume otherwise, that $\tau^{*}>\alpha^{*}$. If $\tau^{*}=\tau+1$
    then also $\tau\in Z$, contradicting minimality.
    Thus $\tau^{*}$ is a limit.
    Take $C_{\tau^*}\subseteq\tau^*$ to be the $\vartriangleleft$-minimal club in $\tau^*$, so $C_{\tau^*}\in Z$.
    Since $\tau^*<j(\kappa^{+\gamma+1})$, and by the choice of $C_{\tau^*}$, we have that $otp(C_{\tau^*})\leq j(\kappa^{+\gamma})$, and so there is some $\delta^*<j(\kappa^{+\gamma})$
    such that $\alpha^*\leq C_{\tau^*}(\delta^*)<\tau^*$.
    Since $S$ is unbounded in $\mathcal{P}^{M^*}_{\aleph_0}(j(\kappa^{+\gamma}))$, there is some $Z'\in S$ with $\{\delta^*,\tau^*\}\subseteq Z'$.
    But we would then have that $C_{\tau^*}(\delta^*)\in Z'$,
    contradicting minimality of $\tau^*$.

    Hence, we get that $\tau^*=\alpha^*$,
    meaning $\alpha^{*}\in Z\in S$.
\end{proof}

Finally, we make the following definition, setting our goal:

\begin{definition}
    Let $\gamma$ be an ordinal, and $(A,E)$ be a $\gamma$-suitable pair. A $\gamma$-range sequence for $(A,E)$ is a sequence denoted $S^{\gamma}(A,E)$ of models in $\mathcal{F}^\gamma_{A,E}$ that satisfies the following properties:

    \begin{enumerate}
        \item \underline{$(*)_\gamma$:}
            Let $X\in S^{\gamma}(A,E)$ be with index $\mu$, there is a family $\{B_\alpha:\alpha<\kappa\}\subseteq S^{\gamma}(A,E)\upharpoonright\mu$ of predecessors of $X$ such that $X\cap \bigcup \left(S^{\gamma}(A,E)\upharpoonright\mu\right)\cap j(\kappa^{+\gamma})\subseteq\bigcup_{\alpha<\kappa}B_\alpha$

        \item $S^{\gamma}(A,E)$ is unbounded in $\mathcal{P}^{M^*}_{j(\kappa)^+}(E)$, i.e. for each $Y\in\mathcal{P}^{M^*}_{j(\kappa)^+}(E)$ there is some $Z\in S^{\gamma}(A,E)$ such that $Y\subseteq Z$.
    \end{enumerate}
\end{definition}

\newpage
\section{Construction of $S^{\gamma+1}$ Given $S^\gamma$\protect \\}\label{succ}

\subsection{Induction Hypothesis}

Assume that for each $\gamma$-suitable pair $(A,E)$, there is a corresponding $\gamma$-range sequence $S^{\gamma}(A,E)$.

We begin by setting some helpful notations:

Let $(A,E)$ be a $\gamma$-suitable pair, and let  $S^{\gamma}(A,E)$ be its corresponding $\gamma$-range.
For simplicity, and for the purposes of this section, denote it by $S^{\gamma}=\langle X_\mu:\mu<\kappa^{+\gamma}\rangle$. We proceed to prove a few lemmas that transfer the ordinals from $[j(\kappa^{+\gamma}),j(\kappa^{+\gamma+1}))$ to ordinals bellow $j(\kappa^{+\gamma})$, thus allowing us to use the property $(*)_\gamma$ that is given by the induction hypothesis.

\begin{lemma}\label{4. pushing down}
   Let $\mu<\kappa^{+\gamma}$. For every  $\nu\in X_\mu\cap [j(\kappa^{+\gamma}),j(\kappa^{+\gamma+1}))$ there is some $\nu'\in X_\mu\cap j(\kappa^{+\gamma})$ and $\rho\in A\cap [j(\kappa^{+\gamma}),j(\kappa^{+\gamma+1}))$ such that $t_\rho(\nu')=\nu$, where $t_\rho:j(\kappa^{+\gamma})\leftrightarrow \rho$ is the $\vartriangleleft$-minimal bijection.
\end{lemma}

\begin{proof}
    Let $\mu,\nu$ be as above. Since $X_\mu\in\mathcal{F}^\gamma_{A,E}$, we have that $X_\mu\subseteq E$ and so $\nu\in E\cap j(\kappa^{\gamma+1})=\delta^{\gamma+1}_A$. Now since $A$ is unbounded in $\delta^{\gamma+1}_A$, there is some $\rho\in A\cap [j(\kappa^{+\gamma}),j(\kappa^{+\gamma+1}))$ above $\nu$. Since $\rho\in A$ we have that $t^{-1}_\rho\in A\subseteq X_\mu$ as well, and so taking $\nu'=t^{-1}_\rho(\nu)\in X_\mu\cap j(\kappa^{+\gamma})$ yields the result.
\end{proof}

\begin{lemma}\label{4. inductive star}
    The sequence $S^{\gamma}$ satisfies $(*)_{\gamma+1}$, i.e. for any $\mu<\kappa^{+\gamma}$, there are some $\{\mu^*_\alpha:\alpha<\kappa\}\subseteq\mu$ such that $\bigcup_{\mu'<\mu}X_{\mu'}\cap X_\mu\cap j(\kappa^{+\gamma+1})\subseteq\bigcup_{\alpha<\kappa} X_{\mu_\alpha^*}$.
\end{lemma}

\begin{proof}
    Denote $X:=\bigcup_{\mu'<\mu}X_{\mu'}\cap X_\mu\cap j(\kappa^{+\gamma+1})$, and take an enumeration $X=\langle \nu_\xi:\xi<\chi\rangle$, for $\chi\leq j(\kappa)$.
    For each $\xi<\chi$ there is some $\mu_\xi<\mu$ such that $\nu_\xi\in X_{\mu_\xi}$.
    Denote $X^0=X\cap j(\kappa^{+\gamma})$, so by property $(*)_\gamma$ of $S^{\gamma}$, there are $\kappa$ many models before $X_\mu$ that cover $X^0$.
    We can therefore assume $X\subseteq [j(\kappa^{+\gamma}),j(\kappa^{+\gamma+1}))$, and add the $\kappa$ many models that cover $X^0$ to the covering collection. Namely, we assume that for all $\xi<\chi$ we have $\nu_\xi \geq j(\kappa^{+\gamma})$.
    From Lemma \ref{4. pushing down}, there are $\nu'_\xi\in X_{\mu_\xi}\cap j(\kappa^{+\gamma})$ and $\rho_\xi\in A\cap [j(\kappa^{+\gamma}),j(\kappa^{+\gamma+1}))$ such that $t_{\rho_\xi}(\nu'_\xi)=\nu_\xi$. Note that since $\rho_\xi,\nu_\xi\in X_\mu$, we have that also $\nu'_\xi=t^{-1}_{\rho_\xi}(\nu_\xi)\in X_\mu$.
    We now have a sequence $\langle\nu'_\xi:\xi<\chi\rangle\subseteq X_\xi\cap j(\kappa^{+\gamma})$ such that $\langle\nu'_\xi:\xi<\chi\rangle\subseteq\bigcup_{\mu'<\mu} X_{\mu'}$.

    Since $S^{\gamma}$ satisfies $(*)_\gamma$, we have that there are some $\mu_\alpha^*<\mu$ for $\alpha<\kappa$ such that $\langle \nu'_\xi:\xi<\chi\rangle\subseteq\bigcup_{\alpha<\kappa} X_{\mu^*_\alpha}$.
    But now if for some $\xi<\chi$ and $\alpha<\kappa$ we have that $\nu'_\xi\in X_{\mu^*_\alpha}$, then also $\rho_\xi\in A\subseteq X_{\mu^*_\alpha}$, and thus from definability we get that $t_{\rho_\xi}(\nu'_\xi)=\nu_\xi \in X_{\mu^*_\alpha}$.
    We then get that $X=\langle \nu_\xi:\xi<\chi\rangle\subseteq\bigcup_{\alpha<\kappa} X_{\mu^*_\alpha}$ as required.
\end{proof}

\subsection{Constructing $S^{\gamma+1}$}
Let $(B,F)$ be a $\gamma+1$-suitable pair. We now construct the $\gamma+1$-range sequence associated with $(B,F)$.

From $|F|=|j(\kappa^{+\gamma+1})|=\kappa^{+\gamma+1}$ along with $GCH$, we have that $|\mathcal{P}^{M^*}_{j(\kappa)^+}(F)|=\kappa^{+\gamma+1}$, so let there be some bijection $p:\kappa^{+\gamma+1}\rightarrow \mathcal{P}^{M^*}_{j(\kappa)^+}(F)$.
Construct $S^{\gamma+1}(B,F)$ (for brevity, henceforth referred to simply as $S^{\gamma+1}$) by induction, adding at each stage a $\gamma$-range sequence, that we get from the induction hypothesis.

Begin by using lemma \ref{set.gamma+1 to gamma suitable} to get a $\gamma$-suitable pair $(A^0,E^0)$, with $B\preceq A^0\preceq E^0\preceq F$ and $p(0)\subseteq A^0$.
Now, we can use the induction hypothesis to get a $\gamma$-range sequence $S^{\gamma}(A^0,E^0)$, using models in $\mathcal{F}^\gamma_{A^0,E^0}\subseteq\mathcal{F}^{\gamma+1}_{B,E}$ (inclusion is gotten from \ref{set.pw image unbounded gamma}).
These are the first $\kappa^{+\gamma}$ many elements of $S^{\gamma+1}$.
Denote $T_0=S^{\gamma}(A^0,E^0),S_0=\emptyset$.

Define $S_\alpha,T_\alpha$ for non-zero $\alpha$ by induction, such that $|T_\alpha|=|S_\alpha|\leq\kappa^{+\gamma}$, and $T_\alpha$ is a $\gamma$-range sequence.
Assume that for some $\alpha<\kappa^{+\gamma+1}$ we have defined $S_\beta,T_\beta$ for all $\beta<\alpha$.
If $\alpha$ is limit, set $S_\alpha := \bigcup_{\beta<\alpha}S_\beta$.
Note that since $\alpha<\kappa^{+\gamma+1}$, we indeed have $|S_\alpha|=|\alpha|\cdot\kappa^{+\gamma}=\kappa^{+\gamma}$.
If $\alpha$ is a successor, say $\alpha=\beta+1$, let $S_{\alpha}:=(S_\beta)^\frown(T_\beta)$, and indeed $|S_\alpha|=\kappa^{+\gamma}$, as $|T_\beta|=\kappa^{+\gamma}$.
We have left to define $T_\alpha$ in both cases.

For every $X\in S_\alpha$, $M^*\models |X|=j(\kappa)<j(\kappa^{+\gamma+1})$, and so $\delta_X^{\gamma+1}<j(\kappa^{+\gamma+1})$.
Since $|S_\alpha| = \kappa^{+\gamma}$, also $\sup_{X\in S_\alpha}\delta_X^{\gamma+1}$ is bounded in $j(\kappa^{+\gamma+1})$, whereas $j''\kappa^{+\gamma+1}$ is unbounded there.
In particular we can find an ordinal $\mu^\alpha<\kappa^{+\gamma+1}$ such that $j(\mu^\alpha)>\sup_{X\in S_\alpha} \delta_X^{\gamma+1}$.

Note that $j(\mu^\alpha)\in j(\kappa^{+\gamma+1})\subseteq F$, as $(B,F)$ is a $\gamma+1$-suitable pair, so we can use lemma \ref{set.gamma+1 to gamma suitable} to get a $\gamma$-suitable pair $(A^\alpha,E^\alpha)$ with $B\preceq A^\alpha\preceq E^\alpha\preceq F$ such that

$$p(\alpha)\cup\{j(\mu^\alpha)\}\subseteq A^\alpha$$

Apply the induction hypothesis to get the sequence $S^{\gamma}(A^\alpha,E^\alpha)$ of models in $\mathcal{F}^\gamma_{A^\alpha,E^\alpha}\subseteq \mathcal{F}^{\gamma+1}_{B,F}$, and denote it by $T_\alpha:=S^{\gamma}(A^\alpha,E^\alpha)$.
This finishes the inductive definition of $S^{\gamma+1}$.

To prove Property $2$, let $Y\in \mathcal{P}^{M^*}_{j(\kappa)^+}(F)$ and find some $\beta<\kappa^{+\gamma+1}$ such that $p(\beta)=Y$. Then any choice of $Z\in T_\beta$ will satisfy $p(\beta)=Y\subseteq A^\beta\subseteq Z$ as required.

%Prove by induction that for all $\beta$ the sequence $S_{\beta}$ satisfies $(*)_{\gamma+1}$. Since for all $X\in S^{\gamma+1}$ there is some $\beta<j(\kappa^{+\gamma+1})$ for which $X\in S_\beta$, this will prove $(*)_{\gamma+1}$ for $S^{\gamma+1}$. For $\beta=0$, the property holds vacuously.

%For limit $\beta$, the induction hypothesis states that for every $\alpha<\beta$, $S_{\alpha}$ satisfies $(*)_{\gamma+1}$. In particular, for any $X\in S_{\beta}$ there is some $\alpha<\beta$ for which $X\in S_{\alpha}$, and so $(*)_{\gamma+1}$ is satisfied for that $X$. Taking into account each such $X$ separately, we can deduce that $(*)_{\gamma+1}$ holds for $S_\beta$.

%For successor $\beta=\alpha+1$, we have that $S_\beta=(S_\alpha)^\frown(T_\alpha)$ where $S_\alpha$ satisfies $(*)_{\gamma+1}$, so it is enough to prove the result for $X$ added after $S_\alpha$.

\begin{lemma}
    The sequence $S^{\gamma+1}$ satisfies $(*)_{\gamma+1}$.
\end{lemma}

\begin{proof}

Let there be some $X\in S^{\gamma+1}$, so there is some $\alpha<j(\kappa^{+\gamma+1})$ such that $X\in T_{\alpha}$. Denote the index of $X$ inside $T_\alpha$ by $\mu$. The set of predecessors of $X$ can be divided into two subsets - $S_\alpha$ (previous blocks) and $T_\alpha\upharpoonright\mu$ (within the same block).
Hence the intersection described in $(*)_{\gamma+1}$ is exactly

$$X\cap \bigcup (S_\alpha\cup(T_\alpha\upharpoonright\mu))\cap j(\kappa^{+\gamma+1})=
\left(X\cap \bigcup S_\alpha\cap j(\kappa^{+\gamma+1})\right)\cup \left(X\cap \bigcup (T_\alpha\upharpoonright\mu)\cap j(\kappa^{+\gamma+1})\right)$$

Denote $X^*_0:=X\cap (T_\alpha\upharpoonright\mu)\cap j(\kappa^{+\gamma+1})$.
Then since $T_\alpha$ is a $\gamma$-range sequence, by lemma \ref{4. inductive star} there are some $A'_\xi\in T_\alpha$ for $\xi<\kappa$ such that $X^*_0\subseteq\bigcup_{\xi<\kappa}
A'_\gamma$.
We have thus left to deal only with $X\cap\bigcup S_\alpha\cap j(\kappa^{+\gamma+1})$, and add the $A'_\gamma$ in the end, since there are only $\kappa$ many of them.

Let $X^*\subseteq X\cap\bigcup S_\alpha\cap j(\kappa^{+\gamma+1})$ be an initial segment, and proceed by induction on $otp(X^*)$. Firstly, if $otp(X^*)$ is a successor then we can omit it, use the induction hypothesis for $X^*\setminus\{\max X^*\}$,
and add one model containing $\max X^*$ itself to the $\leq\kappa$ many models covering $X^*\setminus\{\max X^*\}$.
For limit $otp(X^*)$, if $cof(otp(X^*))\leq \kappa$ let $C\subseteq\sup X^*$ be cofinal with $otp(C)\leq \kappa$.
Since for each $\xi\in C$ it holds that $otp(X^*\cap\xi)<otp(X^*)$, we can use the induction hypothesis to get $\leq \kappa$ many predecessors of $X$ covering $X^*\cap\xi$.
Then, since there are $\leq \kappa$ many such $\xi$'s, we get $\leq \kappa\cdot\kappa=\kappa$ many predecessors of $X$ covering all of the $X^*\cap\xi$, hence covering $X^*$ itself.
Finally, we have left to deal with the case where $cof(otp(X^*))>\kappa$.
Denote $\alpha^*:=\sup X^*$ and $\chi=cof(\alpha^*)>\kappa$, and let $\langle\nu_\xi:\xi<\chi\rangle\subseteq X^*$ be a cofinal sequence in $\alpha^*$.

If there is some $\rho<\alpha$ such that for unboundedly many $\xi$'s, we have $X_\xi\in T_\rho$, then $\alpha^*$ can be obtained as the limit of $\langle \nu_{\xi_\tau}:\tau<\chi\rangle\subseteq\bigcup T_\rho\subseteq E^\rho$.
In this case $\langle \nu_{\xi_\tau}:\tau<\chi\rangle\subseteq E^\rho\cap X\in \mathcal{P}^{M^*}_{j(\kappa)^+}(E^\rho)$, so we can use Property 2 of the induction hypothesis to get a model $Z\in T_\rho$ such that $X\cap E^\rho\subseteq Z$, and so $\langle \nu_{\xi_\tau}:\tau<\chi\rangle\subseteq Z$.
By Property $4$ of Definition \ref{set.good models}, we get that $\alpha^*\in Z$.

Assume now that for each $\beta<\alpha$ only boundedly many $X_\xi$'s are in $T_\beta$.
    Let $\langle \beta_\xi:\xi<\chi\rangle$ be a (perhaps weakly) increasing sequence such that for each $\xi<\chi$ we have $X_\xi\in T_{\beta_\xi}$.
    Since $\chi$ is regular, there must be $\chi$ many different $\beta$'s in the sequence, so by moving to a subsequence, we can assume that the sequence $\langle \beta_\xi:\xi<\chi\rangle$ is strictly increasing.

    We are now in the the scenario described in Lemma \ref{not quite lemma}, with $S=S_\alpha$ and $R=\{X_\xi\mid\xi<\chi\}$, where indeed by assuming that $\left<T_{\beta_\xi}\mid\xi<\chi\right>$ is increasing, we get that $\left<\delta_{A^{\beta_\xi}}^{\gamma+1}=\delta_{X_\xi}^{\gamma+1}\mid\xi<\chi\right>$ is increasing, and $M^*\models cof(\alpha^*)\leq |X\cap\alpha^*|\leq j(\kappa)$, so we have that $\alpha^*\in Z\in T_\rho$ for some $\rho<\alpha$.

    In both cases, we get $\alpha^*\in Z\in T_\rho$.

Hence $(X\cap j(\kappa^{+\gamma}))\cup Z\in \mathcal{P}^{M^*}_{j(\kappa)^+} (E^{\rho})$ (recall that $j(\kappa^{+\gamma})\subseteq E^\beta$ for all $\beta$), so by unboundedness of $T_\rho$, take some $Z'\in T_\rho$ such that $(X\cap j(\kappa^{+\gamma}))\cup Z\subseteq Z'$, and show that $X^*\subseteq Z'$. Let $\nu\in X^*$, and take the minimal bijection $t_{\alpha^*}:|\alpha^*|^{M^*}\rightarrow \alpha^*$.
Since $X\cap \alpha^*$ is unbounded in $\alpha^*$, by Property $4$ of $X\in \mathcal{F}^{\gamma+1}_{B,F}$ we get that $\alpha^*\in X$, and so $t_{\alpha^*}\in X\cap Z'$.
Thus $t^{-1}_{\alpha^*}(\nu)\in X\cap|\alpha^*|^{M^*}\subseteq X\cap j(\kappa^{+\gamma})\subseteq Z'$, whnce $\nu=t_{\alpha^*}(t^{-1}_{\alpha^*}(\nu))\in Z'$ as required.
\begin{comment}Define a walk from $\alpha^*$ to $\nu$ in $X$ using the $\vartriangleleft$-minimal
clubs $C_*$, in the following way:

\begin{align*}
\alpha_0= & \alpha^*\\
\alpha_{k+1}= & \min\left(C_{\alpha_{k}}\backslash \nu\right)
\end{align*}

This walk must end after finitely many steps, since it is a decreasing sequence of ordinals, say at stage $k_0$ with $\alpha_{k_0}=\nu$. Since $j(\kappa^{+\gamma+1})>\alpha_0>\cdots>\alpha_{k_0}$, we have that for all $k\leq k_0, otp(C_k)\leq j(\kappa^{+\gamma})$.
Let $\delta_k< j(\kappa^{+\gamma})$ for each $k\leq k_{0}$ be the ordinal such that $C_{\alpha_{k}}(\delta_{k})=\alpha_{k+1}$. Notice that $\forall k\leq k_{0},\delta_{k}\in X\cap j\left(\kappa^{+\gamma}\right)$
by definability, and so $\forall k\leq k_{0},\delta_{k}\in A'$ as well.
Since $\alpha^*\in A'$, we can
define by recursion a sequence in $A'$:

\begin{align*}
\beta_0= & \alpha^*\\
\beta_{k+1}= & C_{\beta_k}(\delta_{k})
\end{align*}

But for all $k\leq k_{0}$ we have that $\beta_{k}=\alpha_{k}$, in
particular $\beta_{k_{0}}=\alpha_{k_{0}}=\nu$. We get that indeed $\nu\in A'$,
as required.
\end{comment}
\end{proof}

\newpage
\section{Construction of $S^{\gamma+1}$ for Limit $\gamma<\kappa$ \protect\\}\label{lim}

We now assume that $\gamma<\kappa$ is a limit ordinal, and show how to produce $S^{\gamma+1}$ assuming we have built $S^\alpha$ for all $\alpha<\gamma$.
In fact, this proof generalizes quite nicely to the case where $cof(\gamma)<\kappa$, even above $\kappa$. We show the generalization in detail in Chapter \ref{cof<k}, and give the detailed construction for the special case to provide the reader with a simpler exposition to the general one.

\subsection{Induction Hypothesis}

Let $\gamma<\kappa$ be a limit ordinal, and assume that for all $\alpha<\gamma$, and each $\alpha+1$-suitable pair $(A,E)$, there is a corresponding $\alpha+1$-range sequence $S^{\alpha+1}(A,E)$.

We begin by setting some helpful notations:

Let $(A,E)$ be an $\gamma$-suitable pair. By lemma \ref{lim.omega to n}, for each $\alpha<\gamma$ there is an $\alpha+1$-suitable pair $(A',E^{\alpha+1})$ with the properties stated in the lemma. We can thus apply the induction hypothesis to get a corresponding $\alpha+1$-range sequence $S^{\alpha+1}(A',E^{\alpha+1})$. For simplicity, and for the purposes of this section, denote it by $S^{\alpha+1}=\langle A^\alpha_\mu:\mu<\kappa^{+\alpha+1}\rangle$. Similarly to the successor case, We proceed to prove a few lemmas that transfer the ordinals from $\left[j(\kappa^{+\gamma}),j(\kappa^{+\gamma+1})\right)$ to ordinals bellow $j(\kappa^{+\alpha+1})$, thus allowing us to use the induction hypothesis.

\begin{lemma}\label{lim.push down once}
    Let $\alpha\leq\beta\leq\gamma,\mu<\kappa^{+\alpha+1}$, and $\nu\in A^\alpha_\mu\cap \left[j(\kappa^{+\beta}),j(\kappa^{+\beta+1})\right)$, then there is some $\rho\in A'\cap \left[j(\kappa^{+\beta}),j(\kappa^{+\beta+1})\right)$ above $\nu$ and $\nu'\in A^\alpha_\mu\cap j(\kappa^{+\beta})$ such that $t_{\rho}(\nu')=\nu$.
\end{lemma}

\begin{proof}
   Since $\nu\in A^\alpha_\mu\subseteq E^\alpha$, we have that $\nu<\delta^{\beta+1}_{E^\alpha}$. If $\beta<\gamma$ we have by Claim \ref{lim.claim1} in the proof of Lemma \ref{lim.omega to n}, that $A'\cap j(\kappa^{+\beta+1})$ is unbounded in $\delta^{\beta+1}_{E^\alpha}$, hence there is some $\rho\in A'\cap \left[j(\kappa^{+\beta}),j(\kappa^{+\beta+1})\right)$ such that $\rho>\nu$.
   If $\beta=\gamma$, this follows in a similar fashion from Claim \ref{lim.claim2}.

   Since $\rho\in A'$, also $t_\rho^{-1}\in A'\subseteq A^\alpha_\mu$ and $t_\rho:j(\kappa^{+\beta})\rightarrow \rho$, so we have by definability that $\nu':=t_\rho^{-1}(\nu)\in A^\alpha_\mu\cap j(\kappa^{+\beta})$, which yields the result.
\end{proof}

\begin{lemma}\label{lim.push down}
    Let $\alpha<\gamma, \mu<\kappa^{+\alpha+1}$, and $\nu\in A^\alpha_\mu\cap j(\kappa^{+\gamma+1})$, then there is some $\nu^\alpha\in A^\alpha_\mu\cap j(\kappa^{+\alpha+1})$ and a one-to-one function $f_\nu\in A'$ such that $f_\nu(\nu^\alpha)=\nu$.
\end{lemma}

\begin{proof}
    Prove by induction on $|\nu|^{M^*}$.
    First, if $|\nu|^{M^*}< j(\kappa^{+\alpha+1})$, then we can take $\nu^\alpha=\nu$. and $f_\nu=id$.
    
    In general, denote $j(\kappa^{+\beta}):=|\nu|^{M^*}$, so $\nu\in A^\alpha_\mu\cap \left[j(\kappa^{+\beta}),j(\kappa^{+\beta+1})\right)$.
    Assume by induction that for all $\delta<\beta$ and any $\nu_\delta\in A^\alpha_\mu\cap \left[j(\kappa^{+\delta}),j(\kappa^{+\delta+1})\right)$, there is an ordinal $\nu_\delta'\in A^\alpha_\mu\cap j(\kappa^{+\alpha+1})$ and a function $f_{\nu_\delta}\in A'$ such that $f_{\nu_\delta}(\nu_\delta')=\nu_\delta$.
    Use lemma \ref{lim.push down once} to get appropriate $\rho\in A'\cap \left[\nu+1,j(\kappa^{+\beta+1})\right)$ and $\nu'\in A^\alpha_\mu\cap j(\kappa^{+\beta})$.
    Let $\delta<\beta$ be such that $\nu'\in A^\alpha_\mu\cap \left[j(\kappa^{+\delta}),j(\kappa^{+\delta+1})\right)$, and use the induction hypothesis to get an appropriate function $f_{\nu'}\in A'$ and ordinal $\nu^\alpha\in A^\alpha_\mu\cap j(\kappa^{+\alpha+1})$ such that $f_{\nu'}(\nu^\alpha)=\nu'$.
    Denote $f_{\nu}:=t_\rho\circ f_{\nu'}$, where we ignore all inputs for which the composition is not defined, i.e. $dom(f_\nu)=f_{\nu'}^{-1} [j(\kappa^{+\beta})]$. This function is one-to-one as a composition of such.

    We have by definability that $f_\nu\in A'$, and $f_\nu(\nu^\alpha)=t_\rho(f_{\nu'}(\nu^\alpha))=t_\rho(\nu')=\nu$ as required (in particular $f_\nu$ is defined on $\nu^\alpha$).
\end{proof}

\begin{lemma}\label{lim.n is omega+1}
    The sequence $S^{\alpha+1}=\langle A^\alpha_\mu:\mu<\kappa^{+\alpha+1}\rangle$ satisfies $(*)_{\gamma+1}$, i.e. for any $\mu<\kappa^{+\alpha+1}$ there are some $\mu^*_\beta<\mu$ for $\beta<\kappa$ such that $A^\alpha_\mu\cap \bigcup_{\mu'<\mu}A^\alpha_{\mu'}\cap j(\kappa^{+\gamma+1})\subseteq\bigcup_{\beta<\kappa} A^\alpha_{\mu_\beta^*}$.
\end{lemma}

\begin{proof}
    Let $X=A^\alpha_\mu\cap\bigcup_{\mu'<\mu}A^\alpha_{\mu'}\cap j(\kappa^{+\gamma+1})$ such that for each $\nu\in X$ there is some $\mu_\nu<\mu$ such that $\nu\in A^\alpha_{\mu_\nu}$.
    From Lemma \ref{lim.push down},
    there a set $X_\alpha:=\{ \nu^\alpha:\nu\in X\}\subseteq A^\alpha_\mu\cap j(\kappa^{+\alpha+1})$ and there are functions $f_{\nu}\in A'$ for each $\nu\in X$ such that $f_\nu(\nu^\alpha)=\nu$.
    Since $f_\nu\in A'\subseteq A^\alpha_{\mu_\nu}$ and $\nu\in A^\alpha_{\mu_\nu}$, by definability also $\nu^\alpha=f_\nu^{-1}(\nu)\in A^\alpha_{\mu_\nu}$. We now have that $\{\nu^\alpha:\nu\in X\}\subseteq\bigcup_{\mu'<\mu} A^\alpha_{\mu'}\cap A^\alpha_\mu\cap j(\kappa^{+\alpha+1})$.
    
    Since $S^{\alpha+1}$ satisfies $(*)_{\alpha+1}$, there are some $\mu_\beta^*<\mu$ for $\beta<\kappa$ such that\\
    $\{\nu^\alpha: \nu\in X\}\subseteq\bigcup_{\beta<\kappa} A^\alpha_{\mu^*_\beta}$.
    But now if for some $\nu\in X$ and $\beta<\kappa$ we have that $\nu^\alpha\in A^\alpha_{\mu^*_\beta}$, then also $\nu= f_\nu(\nu^\alpha)\in A^\alpha_{\mu^*_\beta}$, as $f_\nu\in A'\subseteq A^\alpha_{\mu^*_\beta}$.
    We then get that $X^*\subseteq\bigcup_{\beta<\kappa}A_{\mu^*_\beta}$ as required.
\end{proof}

\subsection{Constructing $S^{\gamma+1}$}
Let $(B,F)$ be a $\gamma+1$-suitable pair. We now construct the $\gamma+1$-range sequence associated with $(B,F)$, and prove it is unbounded in $\mathcal{P}^{M^*}_{j(\kappa^+)}(F)$, and that $(*)_{\gamma+1}$ holds.

Since $|F|=|j(\kappa^{+\gamma+1})|=\kappa^{+\gamma+1}$, $GCH$ implies that $|\mathcal{P}^{M^*}_{j(\kappa)^+}(F)|=\kappa^{+\gamma+1}$, so let there be some bijection $p:\kappa^{+\gamma+1}\rightarrow \mathcal{P}^{M^*}_{j(\kappa)^+}(F)$.
Construct $S^{\gamma+1}(B,F)$ (for brevity, henceforth referred to simply as $S^{\gamma+1}$) by induction, adding at each stage an $\alpha$-range sequence for each successor $\alpha<\gamma$ ($\gamma$ many sequences at each stage), that we get from the induction hypothesis.

Begin by using lemma \ref{set.gamma+1 to gamma suitable} to get a $\gamma$-suitable pair $(B^0,F^0)$, with $B\preceq B^0\preceq F^0\preceq F$ and $p(0)\subseteq B^0$.
Now, by lemma \ref{lim.omega to n}, we get for each $\alpha<\gamma$ an $\alpha+1$-suitable pair $(A^0,E^{0,\alpha+1})$, and use the induction hypothesis to get an $\alpha+1$-range sequence

$$T_{0,\alpha}:=S^{\alpha+1}(A^0,E^{0,\alpha+1})=\langle X^0_{\alpha,\mu}:\mu<\kappa^{+\alpha+1}\rangle$$

using models in $\mathcal{F}^{\alpha+1}_{A^0,E^{0,\alpha+1}}\subseteq\mathcal{F}^{\gamma+1}_{B,F}$ (using the remark to Lemma \ref{lim.omega to n}).
Denote $S_0=T_0=\langle X^0_{\alpha,\mu}:\alpha<\gamma,\mu<\kappa^{+\alpha+1}\rangle$ with the order inherited from the lexicographical order on $\gamma\times \kappa^{+\gamma}$, namely $X^0_{\alpha,\mu}<_{T_0}X^0_{\beta,\nu}$ iff $(\alpha,\mu)<_{lex}(\beta,\nu)$.
Note that $|T_{0,\alpha}|=\kappa^{+\alpha+1}$ and so $|S_0|=\kappa^{+\gamma}$.

Now, assume by induction that for some $\beta<\kappa^{+\gamma+1}$, we have defined the sequences $S_\delta,\langle T_{\delta,\alpha}:\alpha<\gamma\rangle$ for all $\delta<\beta$, such that $|S_\delta|=\kappa^{+\gamma}$ and $|T_{\delta,\alpha}|=\kappa^{+\alpha+1}$.
If $\beta$ is limit, set $S_\beta:= \bigcup_{\delta<\beta} S_\delta$.
Note that since $\beta<\kappa^{+\gamma+1}$, we indeed have $|S_\beta|=|\beta|\cdot \kappa^{+\gamma}=\kappa^{+\gamma}$.
If $\beta$ is a successor, say $\beta=\beta^*+1$, denote $T_{\beta^*,\alpha}=\langle X^{\beta^*}_{\alpha,\mu}:\mu<\kappa^{+\alpha+1}\rangle$ and let $T_{\beta^*}:=\langle X^{\beta^*}_{\alpha,\mu}:\alpha<\gamma,\mu<\kappa^{+\alpha+1}\rangle$ with the order inherited from the lexicographical order, i.e. $X^{\beta^*}_{\alpha,\mu}<X^{\beta^*}_{\delta,\nu}$ iff $(\alpha,\mu)<_{lex} (\delta,\nu)$.
Now set $S_{\beta}:=(S_{\beta^*})^\frown(T_{\beta^*})$, and indeed $|S_\beta|=\kappa^{+\gamma}$, as $|T_{\beta^*}|=\sum_{\alpha<\gamma}\kappa^{+\alpha+1}=\kappa^{+\gamma}$.
We have left to define the $T_{\beta,\alpha}$ in both cases, for all $\alpha<\gamma$.

%If $\gamma<\kappa$ is limit, then $cof(\kappa^{+\gamma})=cof(\gamma)\leq\gamma<\kappa$, so it cannot be the case that $2^\kappa=\kappa^{+\gamma}$. Hence we need not include this case in our analysis.

For every $X\in S_\beta$, $|X|^{M^*}=j(\kappa)$, but $j(\kappa^{+\gamma+1})$ is regular in $M^*$, and so $\sup(X\cap j(\kappa^{+\gamma+1}))<j(\kappa^{+\gamma+1})$.
Since $j''\kappa^{+\gamma+1}$ is unbounded in $j(\kappa^{+\gamma+1})$, $cof^{V^*}(j(\kappa^{+\gamma+1}))=\kappa^{+\gamma+1}$, and so since $|S_\beta| = \kappa^{+\gamma}$, also $\sup_{X\in S_\beta}(\sup (X\cap j(\kappa^{+\gamma+1})))$ is bounded in $j(\kappa^{+\gamma+1})$.
In particular we can find an ordinal $\mu^\beta<\kappa^{+\gamma+1}$ such that $j(\mu^\beta)>\sup_{X\in S_\beta} (\sup (X\cap j(\kappa^{+\gamma+1})))$.

Use lemma \ref{set.gamma+1 to gamma suitable} to get a $\gamma$-suitable pair $(B^\beta,F^\beta)$ with $B\preceq B^\beta\preceq F^\beta\preceq F$ such that

$$p(\beta)\cup\{j(\mu^\beta)\}\subseteq B^\beta$$

Now use lemma \ref{lim.omega to n} to get for each $\alpha<\gamma$ an $\alpha+1$-suitable pair $(A^\beta,E^{\beta,\alpha+1})$ with $B^\beta\preceq A^\beta\preceq E^{\beta,\alpha+1}\preceq F^\beta$, and apply the induction hypothesis to get for each $\alpha<\gamma$ the sequence $S^{\alpha+1}(A^\beta,E^{\beta,\alpha+1})$ of models in $\mathcal{F}^{\alpha+1}_{A^\beta,E^{\beta,\alpha+1}}\subseteq \mathcal{F}^{\gamma+1}_{B,F}$.
Denote this sequence by $T_{\beta,\alpha}:=S^{\alpha+1}(A^\beta,E^{\beta,\alpha+1})=\langle X^\beta_{\alpha,\mu}:\mu<\kappa^{+\alpha+1}\rangle$.

This finishes the inductive definition of $S^{\gamma+1}$.

%To prove $2$, recall that for any $X$ in $S^{\gamma+1}$ there are some $\alpha<j(\kappa^{+\gamma+1}),\alpha<\gamma$ and $\mu<j(\kappa^{+\alpha})$ for which $X=X^\alpha_{n,\mu}\in T_{\alpha,n}\subseteq S^{+\omega+1}$. Hence, we can write its set of predecessors as $(T_{\alpha,n}\upharpoonright\mu)\cup \bigcup_{m<n} T_{\alpha,m}\cup S_\alpha$. By Property $3$ of the induction hypothesis for $T_{\alpha,n}$ applied to $\gamma\geq\omega$, $X$ has an element $j(\xi_{\gamma+1})>\sup_{A\in T_{\alpha,n}\upharpoonright\beta}(\sup(A\cap j(\kappa^{+\gamma})))$, and by the above construction $X$ has an element $j(\eta^m_\alpha)>\sup_{A\in S_\alpha}(\sup(A\cap j(\kappa^{+m})))$ (recalling that $A^\alpha\subseteq X$). Taking $\zeta_m=\max(\eta_m,\xi_m)$, we get that $j(\zeta_m)\in X$ is above $\sup_{A\in S_\alpha\cup T_\alpha\upharpoonright\beta}(\sup(A\cap j(\kappa^{+\alpha+1}))$ as required.\color{black}

For Property $2$, let $Y\in \mathcal{P}^{M^*}_{j(\kappa^+)}(F)$ and find some $\beta<\kappa^{+\gamma+1}$ such that $p(\beta)=Y$. Then any choice of $Z\in T_\beta$ will satisfy $p(\beta)=Y\subseteq A^\beta\subseteq Z$ as required.

\begin{lemma}
    The sequence $S^{\gamma+1}$ satisfies $(*)_{\gamma+1}$.
\end{lemma}

\begin{proof}
Let there be some $X\in S^{\gamma+1}$  and initial segment $X^*$ of the intersection described in $(*)_{\gamma+1}$.
There are some $\beta<\kappa^{+\gamma+1},\delta<\gamma$ and $\mu<\kappa^{+\delta+1}$ such that $X=X^\beta_{\delta,\mu}\in T_{\beta,\delta}$. The set of predecessors of $X$ can be written as $(T_{\beta,\delta}\upharpoonright\mu)\cup \bigcup_{\alpha<\delta} T_{\beta,\alpha}\cup S_\beta$, and thus by the assumption $X^*\subseteq \bigcup (T_{\beta,\delta}\upharpoonright\mu)\cup \bigcup\bigcup_{\alpha<\delta} T_{\beta,\alpha}\cup \bigcup S_\beta$.
Note that by Lemma \ref{lim.n is omega+1}, $X^*\cap \bigcup(T_{\beta,\delta}\upharpoonright\mu)$ is covered by at most $\kappa$ many members of $(T_{\beta,\delta}\upharpoonright\mu)$. We may thus assume that $X^*\subseteq \bigcup\bigcup_{\alpha<\delta} T_{\beta,\alpha}\cup \bigcup S_\beta$, and add the models covering $X^*\cap \bigcup(T_{\beta,\delta}\upharpoonright\mu)$ in the end. Denote for each $\zeta<\delta,X^*_\zeta=X^*\cap \bigcup T_{\beta,\zeta}$, and $X^{**}=X^*\cap \bigcup S_\beta$, and deal with each part separately. In the end we will have $<\gamma$ many sets of models covering each part, each of size at most $\kappa$, and so when we take union we will get a set of at most $\kappa$ many predecessors of $X$ that covers $X^*$, as required.
Namely we must prove $(*)_{\gamma+1}$ for $X^*_\zeta$ for each $\zeta<\delta$ and for $X^{**}$.

Begin with $X^{**}$, and proceed by induction on $otp(X^{**})$.
If $otp(X^{**})$ is a successor, we can omit the maximal element of $X^{**}$, use the induction hypothesis to get $\leq \kappa$ many models covering $X^{**}\setminus\{\max(X^{**})\}$, and then add one model containing the maximal element itself.
If $otp(X^{**})$ is a limit of cofinality $\leq \kappa$, we can take some cofinal sequence $C\subseteq X^{**}$ of minimal length, obtain $\leq\kappa$ many models containing $X^{**}\cap \zeta$ for each $\zeta\in C$, and end up with $\leq\kappa\cdot\kappa=\kappa$ many models covering the entirety of $X^{**}$.
Finally, we have left to deal with the case where $otp(X^{**})$ is a limit of cofinality $>\kappa$.
Define $\alpha^{**}=\bigcup X^{**}$.
Note that since $X\cap \alpha^{**}\supseteq X^{**}\cap \alpha^{**}$ is unbounded in $\alpha^{**}$, we have from Property $4$ of Definition \ref{set.good models} that $\alpha^{**}\in X$, and so also $M^*\models cof(\alpha^{**})\leq j(\kappa)$,
since $M^*\models|X\cap\alpha^{**}|\leq j(\kappa)$. Denote $\chi=cof(\alpha^{**})$, and let $\langle\nu_\xi:\xi<\chi\rangle\subseteq X^{**}$ be a cofinal sequence in $\alpha^{**}$.

For each $\xi<\chi$ there is some $X_\xi\in S_\beta$ such that $\nu_\xi\in X_\xi$.
By moving to a subsequence of the same length (thus staying cofinal in $\alpha^{**}$), we can assume that the sequence $\langle X_\xi:\xi<\chi\rangle$ is increasing in the order of $S_\beta$.
If there is some $\rho<\beta$ such that for unboundedly many $\xi$'s, we have $X_\xi\in T_\rho$, then $\alpha^{**}$ can be obtained as the limit of $\langle \nu_{\xi_\tau}:\tau<\chi\rangle\subset \bigcup T_\rho = \bigcup\bigcup_{\alpha<\gamma} T_{\rho,\alpha}$.
By the Pigeonhole Principle, there is some $\alpha<\gamma$ for which unboundedly many of the $\nu_{\xi_\tau}$'s are in $\bigcup T_{\rho,\alpha}$, so by restricting again to an unbounded subsequence we may assume that $\langle \nu_{\xi_\tau}:\tau<\chi\rangle\subset \bigcup T_{\rho,\alpha}\subseteq E^{\rho,\alpha+1}$.
In this case $\langle \nu_{\xi_\tau}:\tau<\chi\rangle\subseteq E^{\rho,\alpha+1}\cap X\in \mathcal{P}^{M^*}_{j(\kappa)^+}(E^{\rho,\alpha+1})$, so we can use Property $2$ of the induction hypothesis to get a model $Z\in T_{\rho,\alpha}$ such that $X\cap E^{\rho,\alpha+1}\subseteq Z$, and so $\langle \nu_{\xi_\tau}:\tau<\chi\rangle\subseteq Z$. By Property $4$ of Definition \ref{set.good models}, we get that $\alpha^{**}\in Z$.

We would like to get the same conclusion in the complementary case, using Lemma \ref{not quite lemma}.
Assume now that for each $\beta^*<\beta$ only boundedly many $X_\xi$'s are in $T_{\beta^*}$.
Let $\langle \beta_\xi:\xi<\chi\rangle$ be a (perhaps weakly) increasing sequence such that for each $\xi<\chi$ we have $X_\xi\in T_{\beta_\xi}$.
Since $\chi$ is regular, there must be $\chi$ many different $\beta$'s in the sequence, so by moving to a subsequence, we can assume that the sequence $\langle \beta_\xi:\xi<\chi\rangle$ in strictly increasing.

We are now in the scenario described in Lemma \ref{not quite lemma}, with $S=S_\beta$ and $R=\{X_\xi\mid\xi<\chi\}$ where indeed assuming that $\left<T_{\beta_\xi}\mid\xi<\chi\right>$ is increasing gives us that $\left<\delta_{B^{\beta_\xi}}^{\gamma+1}=\delta_{X_\xi}^{\gamma+1}\mid\xi<\chi\right>$ is increasing as well, by the construction, and $M^*\models cof(\alpha^{**})\leq |X\cap \alpha^{**}|\leq j(\kappa)$.
Thus, by the lemma, we get some $Z\in S_\beta$ such that $\alpha^{**}\in Z$.

We get in both cases that there are $\tau<\gamma$ and $\rho<\beta$ for which $\alpha^*\in Z\in T_{\rho,\tau}$, whence $\alpha^*\in E^{\rho,\tau+1}$.

For every $\alpha<\gamma$ above $\tau$, we can use Property $2$ of $T_{\rho,\alpha}$ to get an $A_\alpha\in T_{\rho,\alpha}$ such that $(X\cap j(\kappa^{+\alpha+1}))\cup\{\alpha^{**}\}\subseteq A_\alpha$, as $\alpha^{**}\in E^{\rho,\tau+1}\subseteq  E^{\rho,\alpha+1}$.
Prove now that $X^{**}\subseteq \bigcup_{\alpha<\gamma} A_\alpha$.
Let $\nu\in X^{**}$, and take the $\vartriangleleft$-minimal bijection $t_{\alpha^{**}}:|\alpha^{**}|^{M^*}\rightarrow\alpha^{**}$.
So since $\alpha^{**}\in X$ we get that $t_{\alpha^{**}}^{-1}(\nu)\in X\cap |\alpha^{**}|^{M^*}\subseteq X\cap j(\kappa^{+\gamma})$.
Thus there is some $\alpha_\nu<\gamma$ for which $t_{\alpha^{**}}^{-1}(\nu)\in X\cap j(\kappa^{+\alpha_\nu+1})\subseteq A_{\alpha_\nu}$.
We now get that $\nu=t_{\alpha^{**}}(t_{\alpha^{**}}^{-1}(\nu))\in A_{\alpha_\nu}$, as required.

We thus have $<\kappa$ many models in $S_\beta$ that cover $X^{**}$, as required.

We now move our attention to $X^*_\zeta\subseteq \bigcup T_{\beta,\zeta}$ for $\zeta<\delta$. For each $\nu\in X^*_\zeta$ there is some $\mu_\nu<\kappa^{+\zeta+1}$ such that $\nu\in X^\beta_{\zeta,\mu_\nu}\in T_{\beta,\zeta}$.
By Lemma \ref{lim.push down}, there is for each $\nu\in X^*_\zeta$ some $\nu^\zeta\in X^\beta_{\zeta,\mu_\nu}\cap j(\kappa^{+\zeta+1})$ and a one-to-one function $f_\nu\in A^\beta$ for which $f_\nu(\nu^\zeta)=\nu$.
Let $X^{**}_\zeta=\{\nu^\zeta:\nu\in X^*_\zeta\}$, and proceed by induction on $otp(X^{**}_\zeta)$, just as in the treatment of $X^{**}$.
In the same fashion, we can assume that $otp(X^{**}_\zeta)$ is limit with cofinality $>\kappa$.
Set $\alpha^*_\zeta=\bigcup X^{**}_\zeta<j(\kappa^{+\zeta+1})$.
Since $
(X\cap j(\kappa^{+\zeta+1}))\cup \{\alpha^*_\zeta\}\in \mathcal{P}^{M^*}_{j(\kappa^+)}(E^{\beta,\zeta+1})$, we can use Property $2$ in the induction hypothesis on $T_{\beta,\zeta}$ to find a model $Z_\zeta\in T_{\beta,\zeta}$ with $(X\cap j(\kappa^{+\zeta+1}))\cup \{\alpha^*_\zeta\}\subseteq Z_\zeta$.

We claim that $X^{**}_\zeta\subseteq Z_\zeta$.
Let $\nu^\zeta\in X^{**}_\zeta$, and take the minimal bijection $t_{\alpha_\zeta^*}:|\alpha_\zeta^*|^{M^*}\rightarrow \alpha_\zeta^*$.
So $t_{\alpha_\zeta^*}\in X\cap Z_\zeta$, since $\alpha_\zeta^*\in X$.
Thus $t^{-1}_{\alpha_\zeta^*}(\nu^\zeta)\in X\cap|\alpha_\zeta^*|^{M^*}\subseteq X\cap j(\kappa^{+\zeta+1})\subseteq Z_\zeta$.
Thus, we get that $\nu^\zeta=t_{\alpha_\zeta^*}(t^{-1}_{\alpha_\zeta^*}(\nu^\zeta))\in Z_\zeta$, as required.

Finally, for each $\nu\in X^*_\zeta$ we have that $\nu=f_\nu(\nu^\zeta)\in Z_\zeta$, as $f_\nu\in A^\beta\subseteq Z_\zeta$. We thus get that $X^*_\zeta\subseteq Z_\zeta$, as required.

\end{proof}

\newpage
\section{Construction for $cof(\gamma)<\kappa$ \protect\\}\label{cof<k}

Let $\gamma$ be a limit ordinal with $cof(\gamma)=\psi<\kappa$, and set $\left<\gamma_\alpha\mid \alpha<\psi\right>$ a cofinal sequence of successor ordinals.
In this chapter we will construct a $\gamma+1$-range sequence, in a direct generalization of Chapter \ref{lim}.

\subsection{Induction Hypothesis}

Assume by induction that for each successor $\alpha<\gamma$, and each $\alpha$-suitable pair, there is a corresponding $\alpha$-range sequence.

We begin by setting some helpful notations:

Let $(A,E)$ be a $\gamma$-suitable pair.
By lemma \ref{lim.omega to n}, for each $\alpha<\psi$ there is a $\gamma_\alpha$-suitable pair $(A',E^\alpha)$ with the properties stated in the lemma.
We can thus apply the induction hypothesis to get a corresponding $\gamma_\alpha$-range sequence $S^\alpha(A',E^\alpha)$. For simplicity, and for the purposes of this section, denote it by $S^\alpha=\langle A^\alpha_\mu:\mu<\kappa^{+\gamma_\alpha}\rangle$. We proceed to prove the following direct generalizations Lemmas \ref{lim.push down once} and \ref{lim.push down}, this times allowing us to transfer the ordinals from $j(\kappa^{+\gamma+1})$ to ordinals bellow $j(\kappa^{+\gamma_\alpha})$.
The proofs will be exactly the same.

\begin{lemma}\label{cof<k.push down once}
    Let $\alpha<\psi,\beta\leq\gamma,\mu<\kappa^{+\gamma_\alpha}$, and $\nu\in A^\alpha_\mu\cap \left[j(\kappa^{+\beta}),j(\kappa^{+\beta+1})\right)$, then there is some $\rho\in A'\cap \left[j(\kappa^{+\beta}),j(\kappa^{+\beta+1})\right)$ above $\nu$ and $\nu'\in A^\alpha_\mu\cap j(\kappa^{+\beta})$ such that $t_{\rho}(\nu')=\nu$.
\end{lemma}

\begin{proof}
   Since $\nu\in A^\alpha_\mu\subseteq E^\alpha$, we have that $\nu<\delta^{\beta+1}_{E^\alpha}$. If $\beta<\gamma$ we have by Claim \ref{lim.claim1} in the proof of Lemma \ref{lim.omega to n}, that $A'\cap j(\kappa^{+\beta+1})$ is unbounded in $\delta^{\beta+1}_{E^\alpha}$, hence there is some $\rho\in A'\cap \left[j(\kappa^{+\beta}),j(\kappa^{+\beta+1})\right)$ such that $\rho>\nu$.
   If $\beta=\gamma$, this follows in a similar fashion from Claim \ref{lim.claim2}.

   Since $\rho\in A'$, also $t_\rho^{-1}\in A'\subseteq A^\alpha_\mu$ and $t_\rho:j(\kappa^{+\beta})\rightarrow \rho$, so we have by definability that $\nu':=t_\rho^{-1}(\nu)\in A^\alpha_\mu\cap j(\kappa^{+\beta})$, which yields the result.
\end{proof}

\begin{lemma}\label{cof<k.push down}
    Let $\alpha<\psi, \mu<\kappa^{+\gamma_\alpha}$, and $\nu\in A^\alpha_\mu\cap j(\kappa^{+\gamma+1})$, then there is some $\nu^\alpha\in A^\alpha_\mu\cap j(\kappa^{+\gamma_\alpha})$ and a one-to-one function $f_\nu\in A'$ such that $f_\nu(\nu^\alpha)=\nu$.
\end{lemma}

\begin{proof}
    Prove by induction on $|\nu|^{M^*}$.
    First, if $|\nu|^{M^*}< j(\kappa^{+\gamma_\alpha})$, then we can take $\nu^\alpha=\nu$. and $f_\nu=id$.
    
    In general, denote $j(\kappa^{+\beta}):=|\nu|^{M^*}$, so $\nu\in A^\alpha_\mu\cap \left[j(\kappa^{+\beta}),j(\kappa^{+\beta+1})\right)$.
    Assume by induction that for all $\delta<\beta$ and any $\nu_\delta\in A^\alpha_\mu\cap \left[j(\kappa^{+\delta}),j(\kappa^{+\delta+1})\right)$, there is an ordinal $\nu_\delta'\in A^\alpha_\mu\cap j(\kappa^{+\gamma_\alpha})$ and a function $f_{\nu_\delta}\in A'$ such that $f_{\nu_\delta}(\nu_\delta')=\nu_\delta$.
    Use lemma \ref{cof<k.push down once} to get appropriate $\rho\in A'\cap \left[\nu+1,j(\kappa^{+\beta+1})\right)$ and $\nu'\in A^\alpha_\mu\cap j(\kappa^{+\beta})$.
    Let $\delta<\beta$ be such that $\nu'\in A^\alpha_\mu\cap \left[j(\kappa^{+\delta}),j(\kappa^{+\delta+1})\right)$, and use the induction hypothesis to get an appropriate function $f_{\nu'}\in A'$ and ordinal $\nu^\alpha\in A^\alpha_\mu\cap j(\kappa^{+\gamma_\alpha})$ such that $f_{\nu'}(\nu^\alpha)=\nu'$.
    Denote $f_{\nu}:=t_\rho\circ f_{\nu'}$, where we ignore all inputs for which the composition is not defined, i.e. $dom(f_\nu)=f_{\nu'}^{-1} [j(\kappa^{+\beta})]$. This function is one-to-one as a composition of such.

    We have by definability that $f_\nu\in A'$, and $f_\nu(\nu^\alpha)=t_\rho(f_{\nu'}(\nu^\alpha))=t_\rho(\nu')=\nu$ as required (in particular $f_\nu$ is defined on $\nu^\alpha$).
\end{proof}

\begin{lemma}\label{cof<k.omega+1 to omega}
    The sequence $S^{\alpha+1}=\langle A^\alpha_\mu:\mu<\kappa^{+\gamma_\alpha}\rangle$ satisfies $(*)_{\gamma+1}$, i.e. for any $\mu<\kappa^{+\gamma_\alpha}$ there are some $\mu^*_\beta<\mu$ for $\beta<\kappa$ such that $A^\alpha_\mu\cap \bigcup_{\mu'<\mu}A^\alpha_{\mu'}\cap j(\kappa^{+\gamma+1})\subseteq\bigcup_{\beta<\kappa} A^\alpha_{\mu_\beta^*}$.
\end{lemma}

\begin{proof}
    Let $X=A^\alpha_\mu\cap\bigcup_{\mu'<\mu}A^\alpha_{\mu'}\cap j(\kappa^{+\gamma+1})$ such that for each $\nu\in X$ there is some $\mu_\nu<\mu$ such that $\nu\in A^\alpha_{\mu_\nu}$.
    From Lemma \ref{cof<k.push down},
    there a set $X_\alpha:=\{ \nu^\alpha:\nu\in X\}\subseteq A^\alpha_\mu\cap j(\kappa^{+\gamma_\alpha})$ and there are functions $f_{\nu}\in A'$ for each $\nu\in X$ such that $f_\nu(\nu^\alpha)=\nu$.
    Since $f_\nu\in A'\subseteq A^\alpha_{\mu_\nu}$ and $\nu\in A^\alpha_{\mu_\nu}$, by definability also $\nu^\alpha=f_\nu^{-1}(\nu)\in A^\alpha_{\mu_\nu}$. We now have that $\{\nu^\alpha:\nu\in X\}\subseteq\bigcup_{\mu'<\mu} A^\alpha_{\mu'}\cap A^\alpha_\mu\cap j(\kappa^{+\gamma_\alpha})$.
    
    Since $S^{\alpha}$ satisfies $(*)_{\gamma_\alpha}$, there are some $\mu_\beta^*<\mu$ for $\beta<\kappa$ such that\\
    $\{\nu^\alpha: \nu\in X\}\subseteq\bigcup_{\beta<\kappa} A^\alpha_{\mu^*_\beta}$.
    But now if for some $\nu\in X$ and $\beta<\kappa$ we have that $\nu^\alpha\in A^\alpha_{\mu^*_\beta}$, then also $\nu= f_\nu(\nu^\alpha)\in A^\alpha_{\mu^*_\beta}$, as $f_\nu\in A'\subseteq A^\alpha_{\mu^*_\beta}$.
    We then get that $X^*\subseteq\bigcup_{\beta<\kappa}A_{\mu^*_\beta}$ as required.
\end{proof}

\subsection{Constructing $S^{\gamma+1}$}
Let $(B,F)$ be a $\gamma+1$-suitable pair. We now construct the $\gamma+1$-range sequence associated with $(B,F)$, and prove it is unbounded in $\mathcal{P}^{M^*}_{j(\kappa^+)}(F)$, and that $(*)_{\gamma+1}$ holds.

From $|F|^{M^*}=j(\kappa^{+\gamma+1})$ along with $GCH$, we have that $M^*\models|\mathcal{P}_{j(\kappa)^+}(F)|=j(\kappa^{+\gamma+1})$, so let there be some bijection $p:j(\kappa^{+\gamma+1})\rightarrow \mathcal{P}^{M^*}_{j(\kappa)^+}(F)$ in $M^*$.
Construct $S^{\gamma+1}(B,F)$ (for brevity, henceforth referred to simply as $S^{\gamma+1}$) by induction, adding at each stage a $\gamma_\alpha$-range sequence for all $\alpha<\psi$ ($\psi$ many sequences at each stage), that we get from the induction hypothesis.

Begin by using Lemma \ref{set.gamma+1 to gamma suitable} to get a $\gamma$-suitable pair $(B^0,F^0)$, with $B\preceq B^0\preceq F^0\preceq F$ and $p(0)\subseteq B^0$.
Now, by lemma \ref{lim.omega to n}, we get for each $\alpha<\psi$ a $\gamma_\alpha$-suitable pair $(A^0,E^{0,\alpha})$, and use the induction hypothesis to get for each $\alpha<\psi$ a $\gamma_\alpha$-range sequence, denoted $T_{0,\alpha}:=S^{\gamma_\alpha}(A^0,E^{0,\alpha})=\langle X^0_{\alpha,\mu}:\mu<\kappa^{+\gamma_\alpha}\rangle$, using models in $\mathcal{F}^{\gamma_\alpha}_{A^0,E^{0,\alpha}}\subseteq\mathcal{F}^{\gamma+1}_{B,F}$.
Denote $T_0=\langle X^0_{\alpha,\mu}:\alpha<\psi,\mu<\kappa^{+\gamma_\alpha}\rangle$ with the order inherited from the lexicographical order on $\psi\times \kappa^{+\gamma}$, namely $X^0_{\alpha,\mu}<_{T_0}X^0_{\beta,\nu}$ iff $(\alpha,\mu)<_{lex}(\beta,\nu)$.
Note that $|T_{0,\alpha}|=\kappa^{+\gamma_\alpha}$ and so $|T_0|=\sum_{\alpha<\psi} \kappa^{+\gamma_\alpha}=\kappa^{+\gamma}$.

Define $S_\beta$ and $\langle T_{\beta,\alpha}:\alpha<\psi\rangle$ for non-zero $\beta<\kappa^{+\gamma+1}$ by induction, ensuring at each step that $|S_\beta|=\kappa^{+\gamma}$ and $|T_{\beta,\alpha}|=\kappa^{+\gamma_\alpha}$.
Assume that for some $\beta<\kappa^{+\gamma+1}$ we have defined $S_\delta,\langle T_{\delta,\alpha}:\alpha<\psi\rangle$ for all $\delta<\beta$.
If $\beta$ is limit, define $S_\beta:= \bigcup_{\delta<\beta} S_\delta$.
Note that since $\beta<\kappa^{+\gamma+1}$, we indeed have $|S_\beta|=|\beta|\cdot \kappa^{+\gamma}=\kappa^{+\gamma}$.
If $\beta$ is a successor, say $\beta=\beta^*+1$, denote $T_{\beta^*,\alpha}=\langle X^{\beta^*}_{\alpha,\mu}:\mu<\kappa^{+\gamma_\alpha}\rangle$ and let $T_{\beta^*}:=\langle X^{\beta^*}_{\alpha,\mu}:\alpha<\psi,\mu<\kappa^{+\gamma_\alpha}\rangle$ with the order inherited from the lexicographical order, i.e. $X^{\beta^*}_{\alpha,\mu}<X^{\beta^*}_{\delta,\nu}$ iff $(\alpha,\mu)<_{lex} (\delta,\nu)$.
Now set $S_{\beta}:=(S_{\beta^*})^\frown(T_{\beta^*})$, and indeed $|S_\beta|=\kappa^{+\gamma}$, as $|T_{\beta^*}|=\kappa^{+\gamma}$.
We have left to define the $T_{\beta,\alpha}$ in both cases, for all $\alpha<\psi$.

%If $\gamma<\kappa$ is limit, then $cof(\kappa^{+\gamma})=cof(\gamma)\leq\gamma<\kappa$, so it cannot be the case that $2^\kappa=\kappa^{+\gamma}$. Hence we need not include this case in our analysis.

For every $X\in S_\beta$, $|X|^{M^*}=j(\kappa)$, and $j(\kappa^{+\gamma+1})$ is regular in $M^*$, and so $\sup(X\cap j(\kappa^{+\gamma+1}))<j(\kappa^{+\gamma+1})$.
Since $|S_\beta| = \kappa^{+\gamma}$, also $\sup_{X\in S_\beta}(\sup (X\cap j(\kappa^{+\gamma+1})))$ is bounded in $j(\kappa^{+\gamma+1})$, whereas $j''\kappa^{+\gamma+1}$ is unbounded there.
In particular we can find an ordinal $\mu^\beta<\kappa^{+\gamma+1}$ such that $j(\mu^\beta)>\sup_{X\in S_\beta} (\sup (X\cap j(\kappa^{+\gamma+1})))$.

Use Lemma \ref{set.gamma+1 to gamma suitable} to get a $\gamma$-suitable pair $(B^\beta,F^\beta)$ with $B\preceq B^\beta\preceq F^\beta\preceq F$ such that

$$p(\beta)\cup\{j(\mu^\beta)\}\subseteq B^\beta$$

Now use Lemma \ref{lim.omega to n} to get for each $\alpha<\psi$ a $\gamma_\alpha$-suitable pair $(A^\beta,E^{\beta,\alpha})$ with $B^\beta\preceq A^\beta\preceq E^{\beta,\alpha}\preceq F^\beta$, and apply the induction hypothesis to get for each $\alpha<\psi$ the sequence $S^{\gamma_\alpha}(A^\beta,E^{\beta,\alpha})$ of models in $\mathcal{F}^{\gamma_\alpha}_{A^\beta,E^{\beta,\alpha}}\subseteq \mathcal{F}^{\gamma+1}_{B,F}$.
Denote this sequence by $T_{\beta,\alpha}:=S^{\gamma_\alpha}(A^\beta,E^{\beta,\alpha})=\langle X^\beta_{\alpha,\mu}:\mu<\kappa^{+\gamma_\alpha}\rangle$.

This finishes the inductive definition of $S^{\gamma+1}$.

%To prove $2$, recall that for any $X$ in $S^{\gamma+1}$ there are some $\alpha<j(\kappa^{+\gamma+1}),\alpha<\gamma$ and $\mu<j(\kappa^{+\alpha})$ for which $X=X^\alpha_{n,\mu}\in T_{\alpha,n}\subseteq S^{+\omega+1}$. Hence, we can write its set of predecessors as $(T_{\alpha,n}\upharpoonright\mu)\cup \bigcup_{m<n} T_{\alpha,m}\cup S_\alpha$. By Property $3$ of the induction hypothesis for $T_{\alpha,n}$ applied to $\gamma\geq\omega$, $X$ has an element $j(\xi_{\gamma+1})>\sup_{A\in T_{\alpha,n}\upharpoonright\beta}(\sup(A\cap j(\kappa^{+\gamma})))$, and by the above construction $X$ has an element $j(\eta^m_\alpha)>\sup_{A\in S_\alpha}(\sup(A\cap j(\kappa^{+m})))$ (recalling that $A^\alpha\subseteq X$). Taking $\zeta_m=\max(\eta_m,\xi_m)$, we get that $j(\zeta_m)\in X$ is above $\sup_{A\in S_\alpha\cup T_\alpha\upharpoonright\beta}(\sup(A\cap j(\kappa^{+\alpha+1}))$ as required.\color{black}

For Property $2$, let $Y\in \mathcal{P}^{M^*}_{j(\kappa^+)}(F)$ and find some $\beta<\kappa^{+\gamma+1}$ such that $p(\beta)=Y$. Then any choice of $Z\in T_\beta$ will satisfy $p(\beta)=Y\subseteq A^\beta\subseteq Z$ as required.

\begin{lemma}
    The sequence $S^{\gamma+1}$ satisfies $(*)_{\gamma+1}$.
\end{lemma}

\begin{proof}

Let there be some $X\in S^{\gamma+1}$  and initial segment $X^*$ of the intersection described in $(*)_{\gamma+1}$.
There are some $\beta<\kappa^{+\gamma+1},\delta<\psi$ and $\mu<\kappa^{+\gamma_\delta}$ such that $X=X^\beta_{\delta,\mu}\in T_{\beta,\delta}$.
The set of predecessors of $X$ can be written as $(T_{\beta,\delta}\upharpoonright\mu)\cup \bigcup_{\alpha<\delta} T_{\beta,\alpha}\cup S_\beta$, and thus by the assumption $X^*\subseteq \bigcup (T_{\beta,\delta}\upharpoonright\mu)\cup \bigcup\bigcup_{\alpha<\delta} T_{\beta,\alpha}\cup \bigcup S_\beta$.
Note that by Lemma \ref{cof<k.omega+1 to omega}, $X^*\cap \bigcup(T_{\beta,\delta}\upharpoonright\mu)$ is covered by at most $\kappa$ many members of $(T_{\beta,\delta}\upharpoonright\mu)$.
We may thus assume that $X^*\subseteq \bigcup\bigcup_{\alpha<\delta} T_{\beta,\alpha}\cup \bigcup S_\beta$, and add the models covering $X^*\cap \bigcup(T_{\beta,\delta}\upharpoonright\mu)$ in the end. Denote for each $\zeta<\delta,X^*_\zeta=X^*\cap \bigcup T_{\beta,\zeta}$, and $X^{**}=X^*\cap \bigcup S_\beta$, and deal with each part separately. In the end we will have $<\psi$ many sets of models covering each part, each of size at most $\kappa$, and so when we take union we will get a set of at most $\kappa$ many predecessors of $X$ that covers $X^*$, as required, so we will be done. Namely we must prove $(*)_{\gamma+1}$ for $X^*_\zeta$ for each $\zeta<\delta$ and for $X^{**}$.

Begin with $X^{**}$, and proceed by induction on $otp(X^{**})$.
If $otp(X^{**})$ is a successor, we can omit the maximal element of $X^{**}$, use the induction hypothesis to get $\leq \kappa$ many models covering $X^{**}\setminus\{\max(X^{**})\}$, and then add one model containing the maximal element itself.
If $otp(X^{**})$ is a limit of cofinality $\leq \kappa$, we can take some cofinal sequence $C\subseteq X^{**}$ of minimal length, obtain $\leq\kappa$ many models containing $X^{**}\cap \zeta$ for each $\zeta\in C$, and end up with $\leq\kappa\cdot\kappa=\kappa$ many models covering the entirety of $X^{**}$.
Finally, we have left to deal with the case where $otp(X^{**})$ is a limit of cofinality $>\kappa$.
Define $\alpha^{**}=\bigcup X^{**}$.
Note that since $X\cap \alpha^{**}\supseteq X^{**}\cap \alpha^{**}$ is unbounded in $\alpha^{**}$, we have from Property $4$ of Definition \ref{set.good models} that $\alpha^{**}\in X$, and so also $M^*\models cof(\alpha^{**})\leq j(\kappa)$,
since $M^*\models|X\cap\alpha^{**}|\leq j(\kappa)$. Denote $\chi=cof(\alpha^{**})$, and let $\langle\nu_\xi:\xi<\chi\rangle\subseteq X^{**}$ be a cofinal sequence in $\alpha^{**}$.

For each $\xi<\chi$ there is some $X_\xi\in S_\beta$ such that $\nu_\xi\in X_\xi$.
By moving to a subsequence of the same length (thus staying cofinal in $\alpha^{**}$), we can assume that the sequence $\langle X_\xi:\xi<\chi\rangle$ is increasing in the order of $S_\beta$.
If there is some $\rho<\beta$ such that for unboundedly many $\xi$'s, we have $X_\xi\in T_\rho$, then $\alpha^{**}$ can be obtained as the limit of $\langle \nu_{\xi_\tau}:\tau<\chi\rangle\subset \bigcup T_\rho = \bigcup_{\alpha<\psi} T_{\rho,\alpha}$.
By the Pigeonhole Principle, there is some $\alpha<\psi$ for which unboundedly many of the $\nu_{\xi_\tau}$'s are in $T_{\rho,\alpha}$, so by restricting again to an unbounded subsequence we may assume that $\langle \nu_{\xi_\tau}:\tau<\chi\rangle\subset \bigcup T_{\rho,\alpha}\subseteq E^{\rho,\alpha}$.
In this case $\langle \nu_{\xi_\tau}:\tau<\chi\rangle\subseteq E^{\rho,\alpha}\cap X\in \mathcal{P}^{M^*}_{j(\kappa^+)}(E^{\rho,\alpha})$, so we can use Property 2 of the induction hypothesis to get a model $Z\in T_{\rho,\alpha}$ such that $X\cap E^{\rho,\alpha}\subseteq Z$, and so $\langle \nu_{\xi_\tau}:\tau<\chi\rangle\subseteq Z$. By Property $3$ of Definition \ref{set.good models}, we get that $\alpha^{**}\in Z$ and so $\alpha^{**}\in E^{\rho,\alpha}$.

We would like to get the same conclusion in the complementary case.
Assume now that for each $\beta'<\beta$ only boundedly many $X_\xi$'s are in $T_{\beta'}$.
Let $\langle \beta_\xi:\xi<\chi\rangle$ be a (perhaps weakly) increasing sequence such that for each $\xi<\chi$ we have $X_\xi\in T_{\beta_\xi}$.
Since $\chi$ is regular, there must be $\chi$ many different $\beta$'s in the sequence, so by moving to a subsequence, we can assume that the sequence $\langle \beta_\xi:\xi<\chi\rangle$ is strictly increasing.

We are now in the scenario described in Lemma \ref{not quite lemma}, with $S=S_\beta$ and $R=\{X_\xi\mid\xi<\chi\}$ where indeed assuming that $\left<T_{\beta_\xi}\mid\xi<\chi\right>$ is increasing gives us that $\left<\delta_{B^{\beta_\xi}}^{\gamma+1}=\delta_{X_\xi}^{\gamma+1}\mid\xi<\chi\right>$ is increasing as well, by the construction, and $M^*\models cof(\alpha^{**})\leq |X\cap \alpha^{**}|\leq j(\kappa)$.
Thus, by the lemma, we get some $Z\in S_\beta$ such that $\alpha^{**}\in Z$.

Hence, in both cases there is some $\rho<\beta$ and $\tau<\psi$ for which $\alpha^*\in Z\in T_{\rho,\tau}$, whence $\alpha^*\in E^{\rho,\tau}$.

For every $\alpha<\psi$ above $\tau$, we can use Property $2$ of $T_{\rho,\alpha}$ to get an $A_\alpha\in T_{\rho,\alpha}$ such that $(X\cap j(\kappa^{+\gamma_\alpha}))\cup\{\alpha^{**}\}\subseteq A_\alpha$, as $\alpha^{**}\in E^{\rho,\tau}\subseteq E^{\rho,\alpha}$.
Prove now that $X^{**}\subseteq \bigcup_{\alpha<\psi} A_\alpha$.
Let $\nu\in X^{**}$, and take the $\vartriangleleft$-least bijection $t_{\alpha^{**}}:|\alpha^{**}|^{M^*}\rightarrow \alpha^{**}$.
Since $\left<j(\kappa^{+\gamma_\alpha})\mid\alpha<\psi\right>$ is unbounded in $j(\kappa^{+\gamma})$, there is some $\alpha_\nu<\psi$ for which $t^{-1}_{\alpha^{**}}(\nu)\in j(\kappa^{+\gamma_{\alpha_\nu}})\cap X\subseteq A_{\alpha_\nu}$.
Now, since $t_{\alpha^{**}},t^{-1}_{\alpha^{**}}(\nu)\in A_{\alpha_\nu}$ we get that $\nu=t_{\alpha^{**}}(t^{-1}_{\alpha^{**}}(\nu))\in A_{\alpha_\nu}$, as required.

We now move our attention to $X^*_\zeta\subseteq \bigcup T_{\beta,\zeta}$ for $\zeta<\delta$. For each $\nu\in X^*_\zeta$ there is some $\mu_\nu<\kappa^{+\gamma_\zeta}$ such that $\nu\in X^\beta_{\zeta,\mu_\nu}\in T_{\beta,\zeta}$.
By Lemma \ref{cof<k.push down}, there is for each $\nu\in X^*_\zeta$ some $\nu^\zeta\in X^\beta_{\zeta,\mu_\nu}\cap j(\kappa^{+\gamma_\zeta})$ and a one-to-one function $f_\nu\in A^\beta$ for which $f_\nu(\nu^\zeta)=\nu$.
Let $X^{**}_\zeta=\{\nu^\zeta:\nu\in X^*_\zeta\}$, and proceed by induction on $otp(X^{**}_\zeta)$, just as in the treatment of $X^{**}$.
In the same fashion, we can assume that $otp(X^{**}_\zeta)$ is limit with cofinality $>\kappa$.
Set $\alpha^*_\zeta=\bigcup X^{**}_\zeta\leq j(\kappa^{+\gamma_\zeta})$.
Since $
(X\cap j(\kappa^{+\gamma_\zeta}))\cup \{\alpha^*_\zeta\}\in \mathcal{P}^{M^*}_{j(\kappa^+)}(E^{\beta,\zeta})$, we can use Property $2$ in the induction hypothesis on $T_{\beta,\zeta}$ to find a model $Z_\zeta\in T_{\beta,\zeta}$ with $(X\cap j(\kappa^{+\gamma_\zeta}))\cup \{\alpha^*_\zeta\}\subseteq Z_\zeta$.

We claim that $X^{**}_\zeta\subseteq Z_\zeta$.
Let $\nu^\zeta\in X^{**}_\zeta$, and take the minimal bijection $t_{\alpha_\zeta^*}:|\alpha_\zeta^*|^{M^*}\rightarrow \alpha_\zeta^*$.
So $t_{\alpha_\zeta^*}\in X\cap Z_\zeta$, since $\alpha_\zeta^*\in X$.
Thus $t^{-1}_{\alpha_\zeta^*}(\nu^\zeta)\in X\cap|\alpha_\zeta^*|^{M^*}\subseteq X\cap j(\kappa^{+\gamma_\zeta})\subseteq Z_\zeta$.
Thus, we get that $\nu^\zeta=t_{\alpha_\zeta^*}(t^{-1}_{\alpha_\zeta^*}(\nu^\zeta))\in Z_\zeta$, as required.

Finally, for each $\nu\in X^*_\zeta$ we have that $\nu=f_\nu(\nu^\zeta)\in Z_\zeta$, as $f_\nu\in A^\beta\subseteq Z_\zeta$. We thus get that $X^*_\zeta\subseteq Z_\zeta$, as required.
\end{proof}

\newpage
\section{Construction for $\kappa^{+\kappa+1}$}\label{k}

In this chapter we show how to build a $\kappa+1$-range sequence, assuming we have built an $\alpha$-range sequence for all eligible $\alpha<\kappa$.
We use the method from the limit case to amalgamate the $\alpha$-range sequences into a range sequence that is unbounded in $j(\kappa)^{+\kappa}$ and satisfies $(*)$ for ordinals in $j(\kappa)^{+\kappa}$.
The problem is that we need to build a sequence that is unbounded in $j(\kappa^{+\kappa+1})=j(\kappa)^{+j(\kappa)+1}$, which the previous method is not strong enough to accomplish.
This is because $j''On$ was used in the previous method as a controlling set, but it is bounded in $j(\kappa)^{+j(\kappa)}$, so we are missing a way to control the gap between $j(\kappa)^{+\kappa}$ and $j(\kappa)^{+j(\kappa)}$.
We do this via a sequence of models, $\vec{N}$, constructed in $V^*$, that will act as our substitute for $On$.
Then we will use $j''\vec{N}$ along with the sequence obtained by the induction hypothesis to built the eventual $\kappa+1$-range sequence.
Note that we will not deal with suitable pairs in this section, and thus from here alone we will not be able to progress the induction to $\kappa+2$.
This is done only to help with the readability of the section, and highlight its main ideas, without concerning ourselves with the technical issues that arise from suitable pairs.
The complete construction for general $\kappa^{+\gamma+1}$ for $cof(\gamma)=\kappa$ and incorporating suitable pairs is detailed in full in the following section.

\subsection{Preliminaries and Definitions}\label{k. prems and defs}

 As we are interested in ordinals $<\kappa^{+\kappa+1}$, we can choose $\chi = \kappa^{+\kappa+1}$, whence $H_\chi\cap On = \kappa^{+\kappa+1}$. Assume there are subsets of $H_\chi$, a $\square_{\kappa^{+\kappa}}$ sequence $\vec{C}=\langle C_i\mid i<\kappa^{+\kappa+1}\rangle$ and a $\square_{\kappa^{+\kappa}}(\{i<\kappa^{+\kappa+1}\mid cof(i)\leq \kappa\})$ sequence $\vec{C^1}=\langle C^1_i\mid i<\kappa^{+\kappa+1}, cof(i)\leq \kappa\rangle$ such that

\begin{enumerate}
    \item $C_i,C^1_i$ are clubs in $i$, for all relevant limit $i$, respectively. If $i$ is a successor then $C_i=\{i-1\}$.

    \item $|C_i|<\kappa^{+\kappa}$ for all $i<\kappa^{+\kappa+1}$, and if in addition $cof(i)\leq \kappa$ then $otp(C^1_i)\leq \kappa$.

    \item Coherency: For all $\gamma\in acc(C^1_i)$, we have that $C^1_\gamma = C^1_i\cap \gamma$, and for all $\gamma\in acc(C_i)$ we have that $C_\gamma = C_i\cap \gamma$.
\end{enumerate}

\begin{note}
    A sequence such as $\vec{C}^1$ can be obtained from a square $\vec{C}$, so the assumption is equivalent to assuming one square sequence.
\end{note}

Define by induction also for each $i<\kappa^{+\kappa+1}$ and each set $\alpha\leq\kappa$, the models $N^*_{0,\alpha}:=cl(\kappa^{+\alpha})$ and $N^*_{i,\alpha}:=cl(C_i\cup \kappa^{+\alpha}\cup \left<N_{\tau,\alpha}^*\mid\tau\in C_i\right>)$, the Skolem closure in $H_\chi$ as calculated in $V^*$.
Note that in all cases $\sup(N_{i,\alpha}^*\cap \chi)\geq i$, and if $\tau\in C_i$ then $N^*_{\tau,\alpha}\in N^*_{i,\alpha}$.
For $\alpha=0$ denote $N^*_{i,0}=:N^*_i$.
We will use these models only in the case where $cof(i)>\kappa$.

Next, we define a scale. From $GCH$ we have $|\prod_{\eta<\kappa}\kappa^{+\eta+1}| = \kappa^{+\kappa+1}$, so we can take $\vec{g}=\{ g_\alpha \mid \alpha<\kappa^{+\kappa+1}\}$ to be an enumeration of $\prod_{\eta<\kappa}\kappa^{+\eta+1}$.
Using this enumeration and the two square sequences we build by induction a scale $\vec{h}=\langle h_\alpha\mid \alpha<\kappa^{+\kappa+1}\rangle\subseteq \prod_{\eta<\kappa}\kappa^{+\eta+1}$ modulo bounded (for a relation $R$ on $\kappa$, denote $fR_{bd} g \iff \{\alpha<\kappa\mid \neg f(\alpha)Rg(\alpha)\}$ is bounded).

Begin by setting $h_0 := g_0$, and for each $\alpha<\kappa^{+\kappa+1}$, set $h_{\alpha+1}(\eta) := \max\{h_\alpha(\eta),g_\alpha(\eta)\}+1$.
We have that $h_{\alpha+1}>h_\alpha,g_\alpha$ pointwise.
At limit stage $\alpha<\kappa^{+\kappa+1}$ use Property $2$ of $\vec{C}$ to find some $\eta_0<\kappa$ such that $|C_\alpha|\leq \kappa^{+\eta_0}$, and then set:

$$h_\alpha(\eta) :=
\begin{cases}
\bigcup_{\alpha'\in C_\alpha}h_{\alpha'}(\eta) & cof(\alpha)\geq\kappa^+ \text{ and } \eta\geq\eta_0
\\
0 & cof(\alpha)\geq\kappa^+ \text{ and } \eta<\eta_0
\\
\bigcup_{\alpha'\in C^1_\alpha}h_{\alpha'}(\eta) & cof(\alpha)\leq\kappa \text{ for all }\eta<\kappa
\end{cases}$$

Indeed $h_\alpha(\eta)<\kappa^{+\eta+1}$, as if $cof(\alpha)\geq\kappa^+$ and $\eta\geq\eta_0$ then $h_\alpha (\eta)$ is defined by a limit of a sequence in $\kappa^{+\eta+1}$ of cardinality $\leq\kappa^{+\eta_0}<\kappa^{+\eta+1}$, and since $\kappa^{+\eta+1}$ is regular the limit stays inside $\kappa^{+\eta+1}$.
If $cof(\alpha)\leq \kappa$, then $h_\alpha(\eta)$ is defined by a limit of a sequence of length $\leq\kappa$ in $\kappa^{+\eta+1}$ , and again as $\kappa^{+\eta+1}$ is regular the limit stays inside $\kappa^{+\eta+1}$.
All in all we get that $h_\alpha \in \prod_{\eta<\kappa} \kappa^{+\eta+1}$.

Note as well that for each $\alpha'<\alpha$ we have that $h_{\alpha'}\leq_{bd} h_\alpha$,
since if $cof(\alpha)\geq\kappa^+$ there is some $\alpha''\in C_\alpha\setminus \alpha'$, and so by definition $h_{\alpha''}\leq_{bd} h_\alpha$,
and by the inductive assumption $h_{\alpha'}\leq_{bd} h_{\alpha''}$, thus in total $h_{\alpha'}\leq_{bd} h_\alpha$.
The same argument holds if $cof(\alpha)\leq\kappa$,
using $C^1_\alpha$ instead of $C_\alpha$.
We thus indeed get a scale.

We take now a language $\mathcal{L}=\{\vec{C}, \vec{C^1},\vec{h},\vartriangleleft,\in\}$ such that $\vec{C}, \vec{C^1}$ are interpreted as functions attaching to each $i$, $C_i, C^1_i$ respectively; $\vec{h}$ is interpreted as a function attaching to each $\alpha$ the function $h_\alpha$ above; and $\vartriangleleft$ is interpreted as a well-order on $H_\chi$ of order type $\chi$.
Thus for any elementary submodel $N\preceq\langle H_\chi,\mathcal{L}\rangle$ and any $i\in N$ it holds that $C_i,C^1_i,h_i\in N$, and if $x\in H_\chi$ is an object that is $\vartriangleleft$-minimal satisfying a certain formula with parameters in $N$, then $x\in N$.

\begin{definition}
    Let $N\preceq H_\chi$. Define the following:
    \begin{enumerate}
        \item Let $O_N := \sup(N\cap\kappa^{+\kappa+1})$. Note that $O_N$ is a limit ordinal with $cof(O_N)\leq |N|$.
        \item For each $\eta<\kappa$ let $ch_N(\eta)=\sup(N\cap \kappa^{+\eta+1})$. This is the characteristic function of $N$.
    \end{enumerate}
\end{definition}

Before the main construction, we prove the following general lemma.

\begin{lemma}\label{k.NA}
    For each $A\in \mathcal{P}_{\kappa^+}(H_\chi)$ and model $N\preceq \left<H_\chi,\mathcal{L}\right>$ of size $\kappa$, there is some $N^A\preceq \left<H_\chi,\mathcal{L}\right>$ of size $\kappa$ containing $N\cup A$ such that for all $D\subseteq N^A\cap On$ with $|D|<\kappa$, it holds that $\bigcup D\in N^A$.
\end{lemma}

\begin{proof}
    We would like to close $N$ under sequences of length $<\kappa$.
    Define an $\in$-chain of models $\left<X_\xi\mid \xi<\kappa\right>$ with $X_0=cl(N\cup A)$; for limit $\xi$, set $X_\xi=\bigcup_{\xi'<\xi}X_{\xi'}$; for the successor case $\xi+1$ let $X_{\xi+1}=cl(X_\xi\cup\{X_\xi\}\cup\{\bigcup X_\xi\cap \beta\mid \beta<\kappa^{+\kappa+1}\})$ (note that since by induction $|X_\xi|=\kappa$, the last set in this union is of size $\kappa$, and thus so is $X_{\xi+1}$).
     Now, set $N^A:=\bigcup_{\xi<\kappa}X_\xi\supseteq N\cup A$, and let $D\subseteq N^A\cap On$ with $|D|<\kappa$. By the definition of $N^A$, for each $d\in D$ there is some $\xi_d<\kappa$ such that $d\in X_{\xi_d}$, and since $\kappa$ is regular we have that $\xi^*:=\bigcup_{d\in D}\xi_d<\kappa$, and so $D\subseteq X_{\xi^*}$. But now

     $$\bigcup D = \bigcup D\cap X_{\xi^*}=\bigcup\left(X_{\xi^*}\cap \bigcup D\right)\in X_{\xi^*+1}\subseteq N^A$$

     as required.
\end{proof}

Now for the main construction:

\begin{lemma}\label{k.seq}
    There are a set of indices $I = \langle i_\ell\mid \ell<\kappa^{+\kappa+1}\rangle\subseteq \kappa^{+\kappa+1}\setminus \kappa^{+\kappa}$ club in $\kappa^{+\kappa+1}$, and a sequence of models $\vec{N}=\langle N_i\mid i\in I\rangle$, such that for each $i_\ell\in I$:

\begin{enumerate}
    \item $N_{i_\ell}\preceq \left< H_\chi,\mathcal{L}\right>$. \label{k.prop elem}

    \item $\kappa+1\subseteq N_{i_\ell},|N_{i_\ell}|=\kappa$. In particular, together with $1$ we get that every $x\in N_{i_\ell}$ with $|x|\leq\kappa$ is a subset of $N_{i_\ell}$. \label{k.prop kappa}

    \item $i_{\ell+1}=\max(O_{N_{i_\ell}},O_{N^*_{i_\ell,\kappa}})+1$.
    Note that $|N^*_{i_\ell,\kappa}|=|C_{i_\ell}|\cdot \kappa^{+\kappa}=\kappa^{+\kappa}$, and so the ordinal $O_{N^*_{i_\ell,\kappa}}$ is of cofinality $<\kappa^{+\kappa}$ and thus must itself be $<\kappa^{+\kappa+1}$. \label{k. prop succ}

    \item  $\left<N_{i'}\mid i'\in I\cap i_{\ell+1}\right>, \left<N_{\tau,\alpha}^*\mid \tau\leq i_\ell,\alpha<\kappa\right>\in N_{i_{\ell+1}}$, and $N_{i_{\ell+1}}$ is closed under limits of sequences of length $<\kappa$ (as in Lemma \ref{k.NA}). In particular, by $3$, $i_{\ell},i_{\ell+1},N_{i_\ell}\in N_{i_{\ell+1}}$.\label{k.prop succ model}

    \item If $\ell$ is limit with $acc(C^1_\ell)$ bounded in $\ell$, then\\
    $\left<N_{i_{\ell'}}\mid i'\in I\cap i_\ell\right>,\left<N_{\tau,\alpha}^*\mid \tau\leq i_\ell,\alpha<\kappa\right>\in N_{i_\ell}$.
    In particular, since $\ell=otp(I\cap i_\ell)$ and $\vec{C}^1$ are both definable in $N_{i_\ell}$, we have that $\bigcup_{\ell'\in C^1_\ell} N_{i_{\ell'+1}}\in N_{i_\ell}$, and from $1,2$ also $\bigcup_{\ell'\in C^1_\ell} N_{i_{\ell'+1}}\subseteq N_{i_\ell}$. Note that this case only occurs for $cof(\ell)=\omega$, though not for all such $\ell$.\label{k.prop omega}

    \item If $\ell$ is limit with $cof(\ell)\leq\kappa$ and $acc(C^1_\ell)$ is unbounded in $\ell$, then $N_{i_\ell}=\bigcup_{\ell'\in C^1_\ell} N_{i_{\ell'+1}}$.\\
    In particular, by $4$, $\{i_{\ell'}\mid \ell'\in C^1_\ell\}\subseteq N_{i_\ell}$.\label{k.prop small}

    \item If $\ell$ is limit with $cof(\ell)>\kappa$, then $\left<N_{i'}\mid i'\in I\cap i_\ell\right>,\left<N_{\tau,\alpha}^*\mid \tau\leq i_\ell,\alpha<\kappa\right>\in N_{i_\ell}$, and $N_{i_\ell}$ is closed under sequences of length $<\kappa$ (as in Lemma \ref{k.NA}). In particular, since $I\cap i_\ell$ is unbounded in $i_\ell$, $i_\ell = \sup(I\cap i_\ell), N_{i_\ell}^*\in N_{i_\ell}$, and $\sup_{i'\in I\cap i_\ell}O_{N_{i'}}\in N_{i_\ell}$.\label{k.prop large}

    \item For each $A\in \mathcal{P}_{\kappa^+}(\kappa^{+\kappa+1})$ there is some $i\in I$ such that $A\subseteq N_i$. \label{k.pr unbdd}

\end{enumerate}

\end{lemma}

\begin{proof}

    We build $\vec{N}$ alongside $I$ by induction.
    Let $p:\kappa^{+\kappa+1}\rightarrow \mathcal{P}_{\kappa^+}(\kappa^{+\kappa+1})$ be an enumeration given by $GCH$.
    Begin by setting $i_0=\kappa^{+\kappa}$ and letting $N_{i_0}$ be some model satisfying \ref{k.prop elem} and \ref{k.prop kappa} above.
    Now assume $i_{\ell}$ and $N_{i_{\ell}}$ are defined for some $\ell<\kappa^{+\kappa+1}$.
    Let $i_{\ell+1}:= \max(O_{N_{i_{\ell}}},O_{N^*_{i_\ell,\kappa}})+1$ as dictated by Property \ref{k. prop succ}.
    It is indeed the case that $i_{\ell+1}>i_\ell$, since $O_{N^*_{i_\ell,\kappa}}\geq i_\ell$.
    Let $N_{i_{\ell+1}}$ be some model satisfying \ref{k.prop elem},\ref{k.prop kappa} and \ref{k.prop succ model}, such that $p(\ell)\subseteq N_{i_{\ell+1}}$, using Lemma \ref{k.NA}.
    This ensures that for each $\ell<\kappa^{+\kappa+1}$ the model $N_{i_{\ell+1}}$ contains $p(\ell)$, thus satisfying Property \ref{k.pr unbdd}.

    If $\ell$ is a limit then set $i_\ell=\bigcup_{\ell'<\ell}i_{\ell'}$, and divide into case.
    If $acc(C^1_\ell)$ is bounded in $\ell$ (this is a special case of $cof(\ell)=\omega$, where $C^1_\ell$ ends in a copy isomorphic to $\omega$), then let $N_{i_\ell}$ be a model satisfying \ref{k.prop elem}, \ref{k.prop kappa} and \ref{k.prop omega}.
    Note that $\ell=otp(I\cap i_\ell)\in N_{i_\ell}$ as it is definable from parameters there, and so $C^1_\ell\in N_{i_\ell}$. By the note on Property \ref{k.prop kappa}, this yields $C^1_\ell\subseteq N_{i_\ell}$.

    If $cof(\ell)>\kappa$, let $N_{i_\ell}$ satisfy \ref{k.prop large}, using Lemma \ref{k.NA}.

    lastly, if $cof(\ell)\leq\kappa$ and $acc(C^1_\ell)$ is unbounded in $\ell$, set $N_{i_\ell} = \bigcup_{\ell'\in C^1_\ell} N_{i_{\ell'+1}}$ as dictated by Property \ref{k.prop small}.
    Note that by induction, all of the $N_{i_{\ell'+1}}$ in the union satisfy Properties \ref{k.prop elem},\ref{k.prop kappa}, so it would be helpful if this sequence were an elementary chain.
    Unfortunately, this is not the case, but we will be able to show that that the sequence $\langle N_{i_{\ell'+1}}\mid \ell'\in acc(C^1_\ell)\rangle$ is an $\in$-chain and that $\bigcup_{\ell'\in acc(C^1_\ell)}N_{i_{\ell'+1}}=\bigcup_{\ell'\in C^1_\ell}N_{i_{\ell'+1}}$, thus yielding that $N_{i_\ell}$ is equal to the union of an elementary chain of length $\leq\kappa$, therefore satisfying \ref{k.prop elem} and \ref{k.prop kappa}.
    We do this by induction on $otp(C^1_\ell)$.
    %For each $\tau\in C^1_{\ell}$, if $\tau=\tau'+1$ then $\tau'\in C^1_\ell$ by Property $3$ of $\vec{C}^1$, and so by Property \ref{k. prop succ} above $N_{i_{\tau'+1}}=N_{i_\tau}\in N_{i_{\tau+1}}$, as required.
    For the base case, assume $otp(C^1_\ell)=\omega\cdot\omega$, which is the first ordinal with unboundedly many accumulation points.
    Let $C^1_\ell=\langle \ell_\alpha \mid \alpha<\omega^2\rangle$ be an increasing enumeration.
    Note that for each $n<\omega$, coherency implies that $C^1_\ell\cap \ell_{\omega\cdot n} = C^1_{\ell_{\omega\cdot n}}$, but then $acc(C^1_{\ell_{\omega\cdot n}})=\{\ell_{\omega\cdot m}\mid m<n\}$ which is bounded in $\ell_{\omega\cdot n}$ (perhaps even empty, when $n=0$).
    Thus we are in the previous case, where $C^1_\ell\cap \ell_{\omega\cdot n} = C^1_{\ell_{\omega\cdot n}}\subseteq N_{i_{\ell_{\omega\cdot n}}}$, meaning that for each $n<\omega$ and $\alpha<\omega\cdot n$ we have $\ell_\alpha\in N_{i_{\ell_{\omega\cdot n}}}$, and in particular $N_{i_{\ell_\alpha}}\in N_{i_{\ell_{\omega\cdot n}}}$ and $N_{i_{\ell_\alpha}}\subseteq N_{i_{\ell_{\omega\cdot n}}}$ (by the note on Property \ref{k.prop kappa}).
    Again, by the note to Property \ref{k.prop kappa} and Property \ref{k.prop succ model}, we have that $N_{i_{\ell_\alpha}}\in N_{i_{\ell_{\omega\cdot n}}}\subseteq N_{i_{\ell_{\omega\cdot n}+1}}$, which implies that $\langle N_{i_{\ell_{\omega\cdot n}+1}}\mid n<\omega\rangle= \langle N_{i_{\ell'+1}}\mid \ell'\in acc(C^1_\ell)\rangle$ is an $\in$-chain, and that $\bigcup_{\ell'\in C^1_\ell}N_{i_{\ell'+1}}= \bigcup_{n<\omega}N_{i_{\ell_{\omega\cdot n+1}}}$ is a union along an elementary chain of length $\omega$, as required.

    Now, for the inductive step, assume that for all limit $\tau$ with $otp(C^1_\tau)<otp(C^1_\ell)$ and $acc(C^1_\tau)$ unbounded in $\tau$, the inductive hypothesis holds, and divide into cases.
    If $acc(acc(C^1_\ell))$ is bounded in $\ell$, then necessarily there is an end-segment of $C^1_\ell$ which is isomorphic to $\omega^2$, and so we can argue exactly as in the base case of $\omega^2$.
    Assume now that $acc(acc(C^1_\ell))$ is unbounded in $\ell$, then for $\tau\in acc(acc(C^1_\ell))$ we have
    $C^1_\ell\cap\tau=C^1_\tau$ and thus $otp(C^1_\tau)<otp(C^1_\ell)$, and $acc(C^1_\tau)$ is unbounded in $\tau$ by the definition of $acc(acc(C^1_\ell))$.
    Thus the induction hypothesis says that the sequence $\langle N_{i_{\ell'+1}}\mid \ell'\in acc(C^1_\tau)\rangle$ is an $\in$-chain, and that $\bigcup_{\ell'\in acc(C^1_\tau)} N_{i_{\ell'+1}} = \bigcup_{\ell'\in C^1_\tau} N_{i_{\ell'+1}}$.
    This is true for all $\tau\in acc(acc(C^1_\ell))$, and since we assumed that $acc(acc(C^1_\ell))$ is unbounded in $\ell$, this gives us also that the full sequence is an $\in$-chain (using coherency), and that

    $$\bigcup_{\ell'\in acc(C^1_\ell)} N_{i_{\ell'+1}} = \bigcup_{\tau\in acc(acc(C^1_\ell))}\bigcup_{\ell'\in acc(C^1_\tau)} N_{i_{\ell'+1}} = \bigcup_{\tau\in acc(acc(C^1_\ell))}\bigcup_{\ell'\in C^1_\tau} N_{i_{\ell'+1}} = \bigcup_{\ell'\in C^1_\ell} N_{i_{\ell'+1}}$$

    Where again we used coherency of the sequence.

    %by Property \ref{k. prop succ}, $\tau=otp(I\cap i_{\tau+1}\setminus \{i_\tau\})\in N_{i_{\tau+1}}$, we have also that $C^1_\tau\in N_{i_{\tau+1}}$,
    %and so $\langle N_{i_{\ell'+1}}\mid \ell'\in C^1_\ell\cap\tau\rangle = \langle N_{i_{\ell'+1}}\mid \ell'\in C^1_\tau\rangle\in N_{i_{\tau+1}}$.
    %Since $|C^1_\tau|\leq\kappa$, we have that $\langle N_{i_{\ell'+1}}\mid \ell'\in C^1_\tau\rangle\subseteq N_{i_{\tau+1}}$, meaning that for all $\ell'\in C^1_\ell\cap\tau$ we have that $N_{i_{\ell'+1}}\in N_{i_{\tau+1}}$. Thus indeed the sequence described along $C^1_\ell$ is an $\in$-chain of length $\leq\kappa$, and so $N_{i_\ell}$, being its limit, satisfies \ref{k.prop elem} and \ref{k.prop kappa}.

    This concludes the construction of the lemma.

    \end{proof}

A few remarks are in order.
First, note that by the construction $i_\ell$ is a successor iff $\ell$ is, and in the limit case we have $cof(i_\ell)=cof(\ell)$, so we will sometimes use $i$ to distinguish between the cases, instead of $\ell$.
Second, note that we distinguish between three separate limit cases, namely \ref{k.prop omega}, \ref{k.prop small} and \ref{k.prop large}. In actuality, case \ref{k.prop omega} will not concern us, and is stated merely to make the construction more explicit. In fact, using a following lemma we will be able to reduce some of the arguments to cofinality $\omega_1$, specifically, which lands in the category of \ref{k.prop small}.
First we need to prove the following lemma.

\begin{lemma}
    The sequence $\left<O_{N_i}\mid i\in I\right>$ is increasing, and for each $i\in I$ we have that $i\leq O_{N_i}$.
\end{lemma}\label{k. incO}

\begin{proof}
    First, if one of cases \ref{k.prop succ model},\ref{k.prop omega} or \ref{k.prop large} hold, then $i\in N_i$, and so $O_{N_i}>i$. If case \ref{k.prop small} holds with $i=i_\ell$ then $N_i=\bigcup_{\ell'\in C^1_\ell}N_{i_{\ell'+1}}$, and so by induction $O_{N_i}=\bigcup_{\ell'\in C^1_\ell}O_{N_{i_{\ell'+1}}}\geq \bigcup_{\ell'\in C^1_\ell}i_{\ell'+1}=i_\ell=i$, thus proving the second part.

    Now for monotonicity, if $i=i_{\ell+1}$ then $N_{i_\ell}\in N_{i_{\ell+1}}$ and so $O_{N_{i_\ell}}< O_{N_{i_{\ell+1}}}$.
    If case \ref{k.prop omega} or \ref{k.prop small} hold, then $N_i\supseteq \bigcup_{\ell'\in C^1_\ell}N_{i_{\ell'+1}}$, and so $O_{N_i}\geq\bigcup_{\ell'\in C^1_\ell}O_{N_{i_{\ell'+1}}}$. Now, let $i'\in I\cap i_\ell$, so there is some $\ell'\in C^1_\ell$ such that $i_{\ell'}>i'$, and by induction we have that $O_{N_i}\geq O_{N_{i_{\ell'+1}}}> O_{N_{i'}}$.
    Lastly, in case \ref{k.prop large}, it holds that $\sup_{i'\in I\cap i}O_{N_{i'}}<O_{N_i}$, by definability, and we are done.
\end{proof}

Now, we prove the lemma referenced above, that provides us with a degree of monotonicity in segments of length $\kappa^+$ in the sequence.

\begin{lemma}\label{k.monotone}
    For each $\ell<\kappa^{+\kappa+1}$ the sequence $\langle N_{i_{\ell+\alpha}}\mid \alpha<\kappa^+\rangle$ is an $\subseteq$-chain, and for each limit $\alpha<\kappa^+$ of cofinality $>\omega$ we have $O_{N_{i_{\ell+\alpha}}}=i_{\ell+\alpha}$.
\end{lemma}

\begin{proof}
    For the successor case, let $\alpha<\kappa^+$, and by Property \ref{k.prop succ model}, we have that $N_{i_{\ell+\alpha}}\in N_{i_{\ell+\alpha+1}}$.
    Since $|N_{i_{\ell+\alpha}}|=\kappa$, the note to Property \ref{k.prop kappa} implies that $N_{i_{\ell+\alpha}}\subseteq N_{i_{\ell+\alpha+1}}$, as required.
    For the limit case, let $\alpha<\kappa^+$ be limit, and assume by induction that $\langle N_{i_{\ell+\beta}}\mid \beta<\alpha\rangle$ is an $\subseteq$-chain.
    Since $cof(\alpha)\leq \kappa$ then $\bigcup_{\ell'\in C^1_{\ell+\alpha}} N_{i_{\ell'+1}}\subseteq N_{i_{\ell+\alpha}}$, whether $otp(C^1_{\ell+\alpha})$ is bounded or not, by the note to \ref{k.prop omega}.
    But then for each $\beta<\alpha$ there is some $\ell'\in C^1_{\ell+\alpha} \setminus \ell+\beta$, and so $N_{i_{\ell+\beta}}\subseteq N_{i_{\ell'+1}}\subseteq N_{i_{\ell+\alpha}}$ by the induction hypothesis. We thus have the desired inclusions for each $\beta<\alpha$.

    For the second part, let $\alpha$ be a limit of uncountable cofinality, so by Properties \ref{k.prop small} and \ref{k. prop succ}
    \begin{align*}
        i_{\ell+\alpha}\leq O_{N_{i_{\ell+\alpha}}}
        =& \sup(N_{i_{\ell+\alpha}}\cap\kappa^{+\kappa+1}) =
        \sup\left(\bigcup_{\ell'\in C^1_{\ell+\alpha}} N_{i_{\ell'+1}}\cap\kappa^{+\kappa+1}\right)\\
        =&
        \bigcup_{\ell'\in C^1_{\ell+\alpha}} \sup\left(N_{i_{\ell'+1}}\cap\kappa^{+\kappa+1}\right)
        =\bigcup_{\ell'\in C^1_{\ell+\alpha}} O_{N_{i_{\ell'+1}}}\\
        \leq&
        \bigcup_{\ell'\in C^1_{\ell+\alpha}}i_{\ell'+2}=i_{\ell+\alpha}
    \end{align*}

    Where the first inequality is by the previous lemma, and in the last line we used Property \ref{k. prop succ} and the fact that $\{i_{\ell'+2}\mid \ell'\in C^1_{\ell+\alpha}\}$ is unbounded in $i_{\ell+\alpha}$.
    We get that $i_{\ell+\alpha}=O_{N_{i_{\ell+\alpha}}}$, as required.
\end{proof}

\begin{lemma}\label{k. sclae in character}
     For each $\ell<\kappa^{+\kappa+1}$ and limit $\alpha<\kappa$, there is some $A\subseteq N_{i_{\ell+\alpha}}$ club in $O_{N_{i_{\ell+\alpha}}}$ such that for all but boundedly many $\eta<\kappa$, the sequence $\left<h_\beta(\eta)\mid \beta\in A\right>$ is increasing, and

     $$\sup_{\beta\in A}h_\beta(\eta) = ch_{N_{i_{\ell+\alpha}}}(\eta).$$

\end{lemma}

\begin{proof}

    Build $A$ by induction.
    Since for each $\xi<\alpha$, $N_{i_{\ell+\xi}}\in N_{i_{\ell+\xi+1}}$ and $\vec{h}$ is a definable scale, we have that $N_{i_{\ell+\xi+1}}\models "\exists\beta .h_\beta>_{bd}ch_{N_{i_{\ell+\xi}}}$".
    Take $\beta_{\xi+1}\in N_{i_{\ell+\xi+1}}$ to be the least ordinal witnessing this, so $h_{\beta_{\xi+1}}\in N_{i_{\ell+\xi+1}}$ as well, and so $h_{\beta_{\xi+1}}(\eta)<ch_{N_{i_{\ell+\xi+1}}}(\eta)$ for all $\eta<\kappa$.
    We get also some $\eta_\xi<\kappa$ for which the inequality $h_{\beta_{\xi+1}}(\eta)>ch_{N_{i_{\ell+\xi}}}(\eta)$ holds for all $\eta>\eta_\xi$.
    Note also that $\beta_{\xi+1} <O_{N_{i_{\ell+\xi+1}}}$.
    If $\beta_{\xi+1}<O_{N_{i_{\ell+\xi}}}$ then there is some $\gamma\in N_{i_{\ell+\xi}}\setminus\beta_{\xi+1}$, and thus $h_\gamma>_{bd}h_{\beta_{\xi+1}}$ since $\vec{h}$ is increasing modulo bounded.
    But then we get $ch_{N_{i_{\ell+\xi}}}(\eta)> h_{\gamma}(\eta)> h_{\beta_{\xi+1}}(\eta)$ unboundedly often, contradicting the above. Thus $\beta_{\xi+1}\in [O_{N_{i_{\ell+\xi}}}, O_{N_{i_{\ell+\xi+1}}})$.

    For limit $\xi<\alpha$, assume by induction that $\langle\beta_{\xi'}\mid \xi'<\xi\rangle$ is increasing and closed, and let $\beta_\xi=\bigcup_{\xi'<\xi}\beta_\xi$.
    Recall that by Property \ref{k.prop succ model} $\langle N_{i_{\ell+\xi'}}\mid \xi'<\xi\rangle\in N_{i_{\ell+\xi+1}}$, thus the above argument is made with parameters in $N_{i_{\ell+\xi+1}}$,
    so $\langle\beta_{\xi'}\mid \xi'<\xi\rangle$ is definable by induction in $N_{i_{\ell+\xi+1}}$, whence $\beta_\xi\in N_{i_{\ell+\xi+1}}$ and $h_{\beta_\xi}\in N_{i_{\ell+\xi+1}}$.

    Let $A=\{\beta_\xi\mid \beta<\alpha\}$, so indeed for each $\xi<\alpha$,
    Lemma \ref{k.monotone} implies $\beta_\xi\in N_{i_{\ell+\xi+1}}\subseteq N_{i_{\ell+\alpha}}$, so $A\subseteq N_{i_{\ell+\alpha}}$.
    To show that $A$ is unbounded in $O_{N_{i_{\ell+\alpha}}}$, let $\gamma<O_{N_{i_{\ell+\alpha}}}$,
    so there is some $\gamma^*\in N_{i_{\ell+\alpha}}\setminus \gamma$, and by Lemma \ref{k.monotone} there is some $\xi^*<\alpha$ such that $\gamma^*\in N_{i_{\ell+\xi^*}}$.
    But now, $\beta_{\xi^*+1}\geq O_{N_{i_{\ell+\xi^*}}}> \gamma^*\geq\gamma$,  thus indeed $A$ is unbounded.
    By the construction $A$ is closed, and so $A$ is indeed a club in $O_{N_{i_{\ell+\alpha}}}$.

    Note that sequence $\langle h_\beta\mid \beta\in A\rangle$ is increasing modulo bounded, as a subsequence of $\vec{h}$, and so for each $\beta<\gamma\in A$ there is some $\eta_{\beta,\gamma}$ for which for all $\eta>\eta_{\beta,\gamma}$ the inequality $h_\beta(\eta)<h_\gamma(\eta)$ holds.
    Denote $\eta^*=\sup\{\eta_{\beta,\gamma},\eta_\xi\mid \beta<\gamma\in A, \xi<\alpha\}$, then since this set is of cardinality $\leq|\alpha|^3<\kappa$, by regularity we get $\eta^*<\kappa$.
    Thus, for all $\eta>\eta^*$, we have $h_{\beta_{\xi+1}}(\eta)>ch_{N_{i_{\ell+\xi}}}(\eta)$, and the sequence $\langle h_\beta(\eta)\mid \beta\in A\rangle$ is increasing, whence $\sup_{\xi<\alpha}h_{\beta_\xi}(\eta)=\sup_{\xi<\alpha}h_{\beta_{\xi+1}}(\eta)$.
    Finally, by Lemma \ref{k.monotone} $N_{i_{\ell+\alpha}}=\bigcup_{\beta<\alpha} N_{i_{\ell+\beta}}$, and so for all $\eta>\eta^*$:

    \begin{align*}
    \sup_{\xi<\alpha}h_{\beta_{\xi+1}}(\eta) &\leq \sup_{\xi<\alpha} ch_{N_{i_{\ell+\xi+1}}}(\eta)=\sup_{\beta<\alpha} ch_{N_{i_{\ell+\beta}}}(\eta)=ch_{N_{i_{\ell+\alpha}}}(\eta)\\
    \sup_{\xi<\alpha} h_{\beta_{\xi+1}}(\eta) &\geq \sup_{\xi<\alpha} ch_{N_{i_{\ell+\xi}}}(\eta)=ch_{N_{i_{\ell+\alpha}}}(\eta)
    \end{align*}

    We get that $\sup_{\beta\in A} h_\beta(\eta)=\sup_{\xi<\alpha}h_{\beta_{\xi+1}}(\eta)=ch_{N_{i_{\ell+\alpha}}}(\eta)$, as required.

\end{proof}

Lemma \ref{k. sclae in character} will, in fact, only be used for $\alpha=\omega_1$, but we state it in full generality to provide a more complete picture.

\begin{definition}
    For each limit $i_\ell\in I$, finite $n<\omega$ and $A\in\mathcal{P}_{\kappa^+}(H_\chi)$, let $\delta_{i_{\ell+n}} := \sup(N_{i_{\ell+n}}\cap i_\ell)$, and $\delta_{i_{\ell+n}}^A := \sup(N_{i_{\ell+n}}^A\cap i_\ell)$, where $N^A_{i_{\ell+n}}$ is given by Lemma \ref{k.NA}.
    In particular $\delta_i=\delta_i^\emptyset$
\end{definition}

\begin{lemma}\label{k. delta is good}
    Let there be a limit $i_\ell\in I$, a finite $n<\omega$, and a set $A\in\mathcal{P}_{\kappa^+}(\kappa^{+\kappa})$.
    If $cof(i_\ell)>\kappa$, then $\delta_{i_{\ell+n}}^A\in I$ and $cof(\delta_{i_{\ell+n}}^A)=\kappa$.
    In particular $\delta_{i_{\ell+n}}^A<i_\ell$.
\end{lemma}

\begin{proof}
    First note that $\delta_{i_{\ell+n}}^A \notin N_{i_{\ell+n}}^A$ as $N_{i_{\ell+n}}^A$ is closed under successor and otherwise we would have that $\delta_{i_{\ell+n}}^A+1\in N_{i_{\ell+n}}^A\cap {i_\ell}$, contradicting the definition of $\delta_{i_{\ell+n}}^A$.
    We thus get that $\delta_{i_{\ell+n}}^A$ is a limit ordinal with $cof(\delta_{i_{\ell+n}}^A)\leq\kappa$, as it is the limit of a set of cardinality $\kappa$.
    Assume that there is some $D$ unbounded in $\delta_{i_{\ell+n}}^A$ with $|D|<\kappa$, and define $\widetilde{D}=\{\min(N_{i_{\ell+n}}^A\setminus d)\mid d\in D\}\subseteq N_{i_{\ell+n}}^A$. As $N_{i_{\ell+n}}^A$ and $D$ are unbounded in $\delta_{i_{\ell+n}}^A$, so is $\widetilde{D}$, but since $|\widetilde{D}|<\kappa$ and $N_{i_{\ell+n}}^A$ is closed under sequences of length $<\kappa$ in both cases described in the lemma (either successor, or limit with cofinality $>\kappa$), we have that $\delta_{i_{\ell+n}}^A=\bigcup\widetilde{D}\in N_{i_{\ell+n}}^A$, and so $\delta_{i_{\ell+n}}^A+1\in N_{i_{\ell+n}}^A\cap i$ as well, again contradicting the definition of $\delta_{i_{\ell+n}}^A$.
    Thus $cof(\delta_{i_{\ell+n}}^A)=\kappa$, as required.

    To show that $\delta_{i_{\ell+n}}^A\in I$ it suffices to show that $I\cap\delta_{i_{\ell+n}}^A$ is unbounded in $\delta_{i_{\ell+n}}^A$, as $I$ is closed.
    Let $\alpha<\delta_{i_{\ell+n}}^A<i_\ell$, so by the definition of $\delta_{i_{\ell+n}}^A$ there is some $\alpha'\in N_{i_{\ell+n}}^A\cap i_\ell$ above $\alpha$. Since $i_\ell$ is a limit ordinal, $I\cap i_\ell$ is unbounded in $i_\ell$ (by the construction of $I$), so $H_\chi\models \exists\beta\in I\cap i_\ell:\beta>\alpha'$.
    By elementarity the same holds in $N_{i_{\ell+n}}^A$, as $\alpha',I\cap i_\ell\in N_{i_{\ell+n}}^A$ by Properties \ref{k.prop large} and \ref{k.prop succ model}.
    There is thus some $\beta\in I\cap i_\ell\cap N_{i_{\ell+n}}^A\subseteq I\cap \delta_{i_{\ell+n}}^A$ such that $\beta>\alpha'$. We get that $I\cap\delta_{i_{\ell+n}}^A$ is unbounded in $\delta_{i_{\ell+n}}^A$, and as $I$ is closed, this implies that $\delta_{i_{\ell+n}}^A\in I$.

\end{proof}

This lemma allows us to talk about $N_{\delta_i^A}$ for $i\in I $ of cofinality $>\kappa$ and successor $i$, which will prove useful for the inductive argument, as $\delta_i^A<i$ is of small cofinality.
Next, we prove the following property, for which $I$ was constructed the way it was.

\begin{lemma}\label{k.closed}
    For each $\ell'<\ell<\kappa^{+\kappa+1}$ with $cof(\ell)>\kappa$, it holds that $O_{N_{i_{\ell'}}}<i_\ell$, and for each $\alpha<\kappa$ we have $O_{N_{i_\ell,\alpha}^*}=i_\ell$.
\end{lemma}

\begin{proof}
    By Property \ref{k. prop succ} we have that $i_{\ell}\geq i_{\ell'+1} > O_{N_{i_{\ell'}}}$, thus yielding the first part.
    For the second part, denote $i_\ell=i$, and note that as $C_i\subseteq N_{i,\alpha}^*$, we have in general that $O_{N_{i,\alpha}^*}\geq i$.
    We also have that

    \begin{align*}
        N_{i,\alpha}^*=&cl(C_i\cup\kappa^{+\alpha}\cup \left<N^*_{\tau,\alpha}\mid \tau\in C_i\right>)=\bigcup_{i'\in acc(C_i)}cl((C_i\cap i')\cup \kappa^{+\alpha}\cup \left<N^*_{\tau,\alpha}\mid \tau\in C_i\cap i'\right>)\\
        =&\bigcup_{i'\in acc(C_i)}cl(C_{i'}\cup \kappa^{+\alpha}\cup \left<N^*_{\tau,\alpha}\mid \tau\in C_{i'}\right>)=\bigcup_{i'\in acc(C_i)}N_{i',\alpha}^*
    \end{align*}

    by coherency and as $acc(C_i)$ is unbounded in $i$. Since $I\cap i$ is a club in $i$, and since this is an increasing union, we have that also $N_{i,\alpha}^*=\bigcup_{i'\in acc(C_i)\cap I}N_{i',\alpha}^*$, and by Property \ref{k. prop succ} we get

    $$O_{N_{i,\alpha}^*}=\bigcup_{i_{\ell'}\in acc(C_i)\cap I} O_{N_{i_{\ell'},\alpha}^*} \leq \bigcup_{i_{\ell'}\in acc(C_i)\cap I} O_{N^*_{i_{\ell'},\kappa}}\leq \bigcup_{i_{\ell'}\in acc(C_i)\cap I}i_{\ell'+1}=i$$

    Together, this yields $O_{N_{i,\alpha}^*}=i$.
\end{proof}

We end this section with two general lemmas, stated generally enough to be applicable to the next chapter as well:

\begin{lemma}\label{k.ord}
    Let $F\preceq\left<H_\theta,\mathcal{L}'\right>$ for some $\theta$ and language $\mathcal{L}'$.
    If
    $N,N'\preceq \langle F,\mathcal{L}' \rangle$, then $cl^F(N\cap On) = N$ and $cl^F(N\cap N'\cap On) = cl^F(N\cap N')$.
\end{lemma}

\begin{proof}
    Let $x\in N$, so it holds that $F\models"\exists\eta\in On, x$ is the $\eta$-th element of the order $\vartriangleleft"$, and so by elementarity $N$ satisfies the same.
    Thus there is some $\eta\in N\cap On$ such that $N\models"x\text{ is the }\eta\text{-th element of the order }\vartriangleleft"$. By uniqueness of such an ordinal, the same must also hold in $F$, thus $x$ is definable in $F$ from ordinals in $N\cap On$, so $x\in cl(N\cap On)$, as required.

    For the second part, let $x=t(y)$ where $y\in N\cap N'$ and $t$ is a term with one free variable. Again, as above, there are $\eta_0\in N\cap On,\eta_1\in N'\cap On$ such that $N\models"y$ is the $\eta_0$-th element of the order $\vartriangleleft"$ and $N'\models"y$ is the $\eta_1$-th element of the order $\vartriangleleft"$.
    But since both $N,N'$ are elementary submodels of $F$, in $F$ both of these statements hold and thus $\eta_0=\eta_1\in N\cap N'$. We get that $y$ is definable in $F$ from ordinals in $N\cap N'\cap On$, and thus $x=t(y)\in cl(N\cap N'\cap On)$.
\end{proof}

Using this, we will be able to deduce that if the set of ordinals of a model is included in another, then the entire model is also included in it, and likewise for the intersection of models.

Next, we need the following lemma due to S. Shelah from \cite{Sh}, relativized to our context (again, stated generally enough to be applicable to the next section):

\begin{lemma}\label{cof=k.Shelah}
    Assume $F\preceq\left<H_\theta,\mathcal{L}'\right>$ for some $\theta>\kappa$ and language $\mathcal{L}'$ including a scale $\vec{h}$ in $\prod Reg_\theta$.
    Let $N\preceq \left<F,\mathcal{L}'\right>$ with $\kappa\subseteq N$, and let $A\subseteq N$ be unbounded in $O_N$.
    Assume that there is some $\eta_0<\theta$ such that for all $\eta\in Reg\cap [\eta_0,\theta)$, the inequality $\sup_{\beta\in A}h_\beta(\eta)\geq ch_N(\eta)$ holds.
    Then $N = cl((N\cap\eta_0)\cup A)$.
\end{lemma}

\begin{proof}
    Denote $K := cl((N\cap\eta_0)\cup A)$, so indeed $K\subseteq N$. Assume toward a contradiction that $K\subsetneq N$, so $N\setminus K\neq \emptyset$.
    By Lemma \ref{k.ord}, if $N\cap\theta = K\cap \theta$ then $N=K$, and so it must also hold that $(N\cap\theta)\setminus K\neq\emptyset$.
    Let $\zeta := min ((N\cap \theta)\setminus K)$ and as $\zeta\in N$ and $A\subseteq K$ is unbounded in $O_N$, there is some ordinal of $K$ above $\zeta$. In particular $K\cap \theta\setminus \zeta\neq\emptyset$, so we can define $\xi := min ((K\cap \theta)\setminus \zeta)$.
    Note that $\zeta<\xi$ and there is no element of $K$ in the interval $[\zeta,\xi)$, thus $K\cap\xi\subseteq \zeta$.

    Split into cases according to $\xi$, and get a contradiction in each case.
    If $\xi = \xi'+1$ is a successor, then also $\xi'\in K$. But $\zeta\leq \xi'<\xi$, contradicting minimality.

    If $\xi$ is limit and either not a cardinal or is a singular cardinal, then there is a sequence $\vec{X}$ cofinal in $\xi$ with $|\vec{X}|=cof(\xi)<\xi$.
    Thus in $F$ it holds that there is some $\vartriangleleft$-minimal such cofinal sequence $\vec{X}$, and so this holds in $N$ and in $K$ as well, as $\xi\in K\subseteq N$.
    Take $\vec{X}_0\in N, \vec{X}_1\in K$ to witness this fact in $N,K$ respectively, and by elementarity, in $F$ both $\vec{X}_0,\vec{X}_1$ are $\vartriangleleft$-minimal, thus by uniqueness of the minimal element, $\vec{X}_0=\vec{X}_1\in N\cap K$.
    As $\zeta,\xi\in N$, it holds in $N$ that there is some $\alpha<cof(\xi)$ such that $\zeta< \vec{X}_0(\alpha)<\xi$.
    Since $cof(\xi)<\xi$ is definable in $K$ it holds that $cof(\xi)\in K\cap\xi\subseteq \zeta$, and so $\alpha\in N\cap \zeta$.
    But by the definition of $\zeta$ it holds that $N\cap\zeta=K\cap\zeta$, and so $\alpha\in K$ as well, whence $\vec{X}_0(\alpha)\in K\cap [\zeta,\xi)$, contradicting minimality.

    Lastly, if $\xi$ is a regular cardinal, then since $N\cap\eta_0\subseteq K$, we have that $\xi>\zeta\geq\eta_0$, and so $\xi\in Reg\cap (\eta_0,\theta)$.
    By the assumption on the scale we get $\sup_{\beta\in A}h_\beta(\xi)\geq ch_N(\xi)$.
    But since $A\subseteq K$ and $\vec{h}$ is a class in $K$, for each $\beta\in A$ we have that $h_\beta(\xi)\in K\cap \xi$. Thus, we get that $\sup_{\beta\in A} h_\beta(\xi)\leq \sup(K\cap\xi)$. Now, since $K\cap \xi\subseteq \zeta$, we get the following contradiction:

    $$\zeta\geq\sup(K\cap\xi)\geq\sup_{\beta\in A}h_\beta(\xi)\geq \sup(N\cap \xi)\geq \zeta+1>\zeta$$

    Thus in all cases we got a contradiction, so necessarily $K=N$, as required.
\end{proof}

For this section, we will use $\theta=\kappa^{+\kappa},F=H_\theta$ and the $\vec{h}$ constructed above.

\subsection{Properties and Proofs}

In this section we prove the defining features of the sequence $\vec{N}$ that will make it useful as a seed for a range sequence.
Throughout the section $cl(A)$ signifies the Skolem closure of a set $A$ in the structure $\left<H_\chi,\mathcal{L}\right>$.

Begin with limit $i\in I$ of cofinality $> \kappa$, and successors.
In the following two lemmas, we use the models $N_{i,\alpha}^*$ to intermediate between $N_i$ and its predecessors.
The proof will utilize the set given by Lemma \ref{k. sclae in character} to get the conclusion of Lemma \ref{cof=k.Shelah}.

\begin{lemma}\label{k.Nstar}
    Let $i\in I$ be a limit, and $\mu\in I\cap i$.
    Then there is some $\alpha<\kappa$ such that
    $$N_\mu\subseteq N^*_{i,\alpha}$$
\end{lemma}

\begin{proof}
    Denote $\mu_+$ the successor of $\mu$ in the sequence $I$ (i.e., if $\mu=i_\ell$ then $\mu_+=i_{\ell+1}$), and set $\mu':=O_{N_{\mu_+}}$.
    By Property \ref{k. prop succ} of the construction of $\vec{N}$, we know that $\mu'<\mu_{++}<i$, since $i$ is a limit and $\mu<i$, and
    by Lemma \ref{k.monotone}, we know that $N_\mu\subseteq N_{\mu_+}$.

    Let $\rho_{\mu}\in C_i$ be least such that $\rho_{\mu}>\mu'\geq\kappa^{+\kappa}$, and let $t_{\rho_{\mu}}:\kappa^{+\kappa}\rightarrow \rho_{\mu}$ be the $\vartriangleleft$-minimal bijection in $\left<H_\chi,\mathcal{L}\right>$. Let $\alpha<\kappa$ be the minimal ordinal such that
    $\tau_{\mu}:=t^{-1}_{\rho_{\mu}}({\mu'})<\kappa^{+\alpha}$.
    Now, since $\rho_{\mu}\in C_i\subseteq N^*_{i,\alpha}$, we have that $\mu'=t_{\rho_{\mu}}(\tau_{\mu})\in N^*_{i,\alpha}$, whence $C^1_{\mu'}\in N^*_{i,\alpha}$ as well.
   Since $\kappa+1\in N_{i,\alpha}^*$, we deduce that $N_{i,\alpha}^*$ contains all of its elements which are of size at most $\kappa$, and so $C^1_{\mu'}\subseteq N_{i,\alpha}^*$.

    Use Lemma \ref{k. sclae in character} to get a club $A\subseteq N_{\mu_+}$ in $O_{N_{\mu_+}}=\mu'$, and denote $A'=A\cap C^1_{\mu'}$, which is also a club in $\mu'$, as $cof(\mu')=\kappa$ ($N_{\mu_+}$ is closed under sequences of length $<\kappa$).
    By the choice of $A$, we know that $\sup_{\beta\in A}h_\beta(\eta)=ch_{N_{\mu_+}}(\eta)$, and by possibly enlarging $\alpha$ we may assume that that $\left<h_\beta(\eta)\mid \beta\in A\right>$ is increasing for each $\eta>\alpha$, and so $\sup_{\beta\in A}h_\beta(\eta)=\sup_{\beta\in A'}h_\beta(\eta)$ as well.
    Thus, the requirements of Lemma \ref{cof=k.Shelah} are satisfied for $N=N_{\mu_+},\eta_0=\alpha$ and $A'$, and we get

    $$N_\mu\subseteq N_{\mu_+}\subseteq cl(\kappa^{+\alpha}\cup A')\subseteq cl(\kappa^{+\alpha}\cup C^1_{\mu'})\subseteq N_{i,\alpha}^*$$

    as required.
\end{proof}

We now prove the following lemma connecting the models $N_i$ and $N^*_{i,\alpha}$ with $N_{\delta_i}$, and more generally $N_{i}^A$ and $N^*_{i,\alpha}$ with $N_{\delta_i^A}$. We use here the fact that if $\tau\in C_i$ then $N^*_{\tau,\alpha}\in N^*_{i,\alpha}$.

\begin{lemma}\label{k.delta}
   Let $n<\omega$, $i_\ell\in I$ a limit with $cof(i_\ell)>\kappa$, $A\in \mathcal{P}_{\kappa^+}(H_\chi)$, and $\alpha<\kappa$ with $|C_i|\leq\kappa^{+\alpha}$. Then

    $$N_{i_{\ell+n}}^A\cap N^*_{i_\ell,\alpha}\subseteq cl(N_{\delta_{i_{\ell+n}}^A}\cup \kappa^{+\alpha}).$$

    Where $N_{i_{\ell+n}}^A$ is as given by Lemma \ref{k.NA}.
\end{lemma}

\begin{proof}
    We prove by induction that if $\beta\in N_{i_{\ell+n}}^A\cap N^*_{i_\ell,\alpha}\cap \kappa^{+\kappa+1}$ then $ \beta\in cl(N_{\delta_{i_{\ell+n}}^A}\cup\kappa^{+\alpha})$, and then finish by Lemma \ref{k.ord}.
    If $\beta<\kappa^{+\alpha}$ or $\beta\leq\kappa$ then automatically $\beta\in cl(N_{\delta_{i_{\ell+n}}^A}\cup\kappa^{+\alpha})$.
    Assume now that the statement holds for all $\beta'<\beta$ for some $\beta\geq\kappa^{+\alpha}$, and show it for $\beta$.
    By Lemma \ref{k.closed}, $\beta<O_{N^*_{i_\ell,\alpha}}=i_\ell$, and since $i_\ell\in N_{i_\ell}\subseteq N_{i_{\ell+n}}^A$ this also holds in $N_{i_{\ell+n}}^A$.
    This implies that $N_{i_{\ell+n}}^A\models \exists\gamma.\beta<\gamma<i_\ell$, and so there is some $\gamma\in N_{i_{\ell+n}}^A\cap i_\ell$ such that $\gamma>\beta$.
    This yields that $\beta<\delta_{i_{\ell+n}}^A$.
    We would thus like to find a club in $\delta_{i_{\ell+n}}^A$ that is contained in $N_{i_{\ell+n}}^A\cap N_{i,\alpha}^*\cap N_{\delta_{i_{\ell+n}}^A}$, to be able to control $\beta$ from within all three models.

     By Lemma \ref{k.NA}, the set $acc(C_{i_\ell})\cap N_{i_{\ell+n}}^A$ is $<\kappa$-closed. It also holds that $acc(C_{i_\ell})\cap N_{i_{\ell+n}}^A$ is unbounded in $\delta_{i_{\ell+n}}^A$, since for all $\xi<\delta_{i_{\ell+n}}^A$ there is some $\gamma>\xi$ such that $\gamma\in N_{i_{\ell+n}}^A\cap i_\ell$, and since $N_{i_{\ell+n}}^A\models "acc(C_{i_\ell})\text{ is a club in } i_\ell"$, we have that there is some $\gamma'\in acc(C_{i_\ell})\cap N_{i_{\ell+n}}^A$ above $\gamma$.
    As $\delta_{i_{\ell+n}}^A\in I$, there is some $\ell^*<\kappa^{+\kappa+1}$ such that $\delta_{i_{\ell+n}}^A=i_{\ell^*}$.
    Denoting the club $\widetilde{C}^1_{\delta_{i_{\ell+n}}^A}=\{i_{\ell'}\mid \ell'\in C^1_{\ell^*}\}\subseteq\delta_{i_{\ell+n}}^A$, the set $acc(C_{i_\ell})\cap N_{i_{\ell+n}}^A\cap\widetilde{C}^1_{\delta_{i_{\ell+n}}^A}$ is thus also unbounded in $\delta_{i_{\ell+n}}^A$ and closed under sequences of length $<\kappa$.
    Since for all $\ell'\in C^1_{\ell^*}$ we have that $i_{\ell'}\in N_{i_{\ell'+1}}\subseteq \bigcup_{\ell''\in C^1_{\ell^*}}N_{i_{\ell''+1}}= N_{i_{\ell^*}}=N_{\delta_{i_{\ell+n}}^A}$ ($cof(\delta_{i_{\ell+n}}^A)=\kappa$, and so Property \ref{k.prop small} holds), we get that $\widetilde{C}^1_{\delta_{i_{\ell+n}}^A}\subseteq N_{\delta_{i_{\ell+n}}^A}$, and so $acc(C_{i_\ell})\cap N_{i_{\ell+n}}^A\cap \widetilde{C}^1_{\delta_{i_{\ell+n}}^A}\subseteq N_{i,\alpha}^*\cap N_{i_{\ell+n}}^A\cap N_{\delta_{i_{\ell+n}}^A}$.

    Now divide into cases. If $\beta\geq \kappa^{+\kappa}$, then take some $\eta\in acc(C_{i_\ell})\cap N_{i_{\ell+n}}^A\cap \widetilde{C}^1_{\delta_{i_{\ell+n}}^A}\setminus(\beta+1)$, and let $t_\eta:\kappa^{+\kappa}\rightarrow\eta$ be the $\vartriangleleft$-minimal bijection in $\left<H_\chi,\mathcal{L}\right>$.
    Thus $t_\eta\in N_{i,\alpha}^*\cap N_{i_{\ell+n}}^A\cap N_{\delta_{i_{\ell+n}}^A}$ as well, and defining $\beta_0=t_\eta^{-1}(\beta)<\kappa^{+\kappa}<\beta$ we have that $\beta_0\in N_{i,\alpha}^*\cap N_{i_{\ell+n}}^A$.
    But now, by the induction hypothesis we know that $\beta_0\in cl(N_{\delta_{i_{\ell+n}}^A}\cup\kappa^{+\alpha})$, and since $t_\eta\in N_{\delta_{i_{\ell+n}}^A}$ we get that $\beta=t_\eta(\beta_0)\in cl(N_{\delta_{i_{\ell+n}}^A}\cup\kappa^{+\alpha})$ as well, and we are done.

    Now, assume that $\beta<\kappa^{+\kappa}$.
    By the same calculation as made in the proof of Lemma \ref{k.closed} we have that $N_{i,\alpha}^*=\bigcup_{\tau\in acc(C_{i_\ell})}N_{\tau,\alpha}^*\ni \beta$ with increasing inclusion, so take $\tau_0\in acc(C_{i_\ell})$ to be minimal such that $\beta\in N^*_{\tau_0,\alpha}$.
    Since the union is increasing, this holds for any $\tau\in acc(C_{i_\ell}\setminus\tau_0)$ as well, in particular for
    $\tau^* = \min\left(acc(C_{i_\ell})\cap N_{i_{\ell+n}}\cap \tilde{C}^1_{\delta_{i_{\ell+n}}^A}\setminus\tau_0\right)$.
    Since $\tau^*\in C_{i_\ell}$ and $\left<N^*_{\tau,\alpha}\mid\tau\in C_{i_\ell}\right>\subseteq N^*_{i_\ell,\alpha}$ we have that $N^*_{\tau^*,\alpha}\in N^*_{i_\ell,\alpha}$,
    and since $\left<N^*_{\tau,\alpha}\mid\tau<i_\ell\right>\in N_{i_{\ell+n}}^A,\left<N^*_{\tau,\alpha}\mid\tau<\delta_{i_{\ell+n}}^A\right>\in N_{\delta_{i_{\ell+n}}^A}$ and $\tau^*\in N_{i_{\ell+n}}^A\cap N_{\delta_{i_{\ell+n}}^A}\cap \delta_{i_{\ell+n}}^A$ we have that $N^*_{\tau^*,\alpha}\in N_{i_{\ell+n}}^A\cap N_{\delta_{i_{\ell+n}}^A}$ as well.
    All in all, denoting $Z:=N^*_{\tau^*,\alpha}$, we get that $Z\in N^*_{i_\ell,\alpha}\cap N_{i_{\ell+n}}^A\cap N_{\delta_{i_{\ell+n}}^A}$, and so $ch_Z\in N^*_{i,\alpha}\cap N_{i_{\ell+n}}^A\cap N_{\delta_{i_{\ell+n}}^A}$ as well.
    Thus, if we denote by $\alpha_\beta<\kappa$ the least ordinal such that $\beta<\kappa^ {+\alpha_\beta+1}$, we get $\beta<ch_Z(\alpha_\beta)$.
    Since $|Z|=\max(|C_{\tau^*}|,\kappa^{+\alpha})=\kappa^{+\alpha}\leq\beta<\kappa^{+\alpha_\beta+1}$ we get that $ch_Z(\alpha_\beta)<\kappa^{+\alpha_\beta+1}$.
    Denoting $\mu:=ch_Z(\alpha_\beta)\in N^*_{i,\alpha}\cap N_{i_{\ell+n}}^A\cap N_{\delta_{i_{\ell+n}}^A}$, we get that the $\vartriangleleft$-least bijection $t_\mu:\kappa^{+\alpha_\beta}\rightarrow\mu$ is in $N^*_{i,\alpha}\cap N_{i_{\ell+n}}^A\cap N_{\delta_{i_{\ell+n}}^A}$ as well, and so $\beta'=t^{-1}_\mu(\beta)\in N^*_{i,\alpha}\cap N_{i_{\ell+n}}^A$.
    But now, as $\beta'<\kappa^{+\alpha_\beta}\leq\beta$, the induction hypothesis yields $\beta'\in cl(N_{\delta_{i_{\ell+n}}^A}\cup\kappa^{+\alpha})$. Since $t_\mu\in N_{\delta_{i_{\ell+n}}^A}$ we get that $\beta=t_\mu(\beta')\in cl(N_{\delta_{i_{\ell+n}}^A}\cup\kappa^{+\alpha})$, as required.

    By Lemma \ref{k.ord} we get that $N^*_{i,\alpha}\cap N_{i_{\ell+n}}^A\subseteq cl(N_{\delta_{i_{\ell+n}}^A}\cup\kappa^{+\alpha})$.

\end{proof}

For $i$ of cofinality $\leq \kappa$ we have the following lemma with no use of auxiliary models. The idea is that, although we cannot get that the sequence $\langle N\mu\mid\mu\in I\cap i\rangle$ is increasing as in Lemma \ref{k.monotone}, we can add a bounded set in $\kappa^{+\kappa}$ and get analogous inclusions along the appropriate club. The proof roughly parallels that of Lemma \ref{k.Nstar}.

\begin{lemma}\label{k.small cof}
    Let $i=i_\ell\in I$ such that $cof(\ell)\leq\kappa$, for each $\mu\in I\cap i_\ell$ there are some $\alpha_\mu<\kappa$ and $\rho_\mu\in C^1_\ell$ with $\mu<i_{\rho_\mu}$ such that:

    $$N_\mu\subseteq cl(N_{i_{\rho_\mu+1}}\cup\kappa^{+\alpha_\mu})$$
\end{lemma}

\begin{proof}

    Denoting $\mu=i_{\ell'}$, let $\rho_{\mu}=\min(C^1_\ell \setminus\ell')$, so $\kappa^{+\kappa}\leq\mu<i_{\rho_{\mu}}$.
    Take  $t_{i_{\rho_{\mu}}}:\kappa^{+\kappa}\rightarrow i_{\rho_{\mu}}$ to be the $\vartriangleleft$-minimal bijection in $\left<H_\chi,\mathcal{L}\right>$, denote $\tau_\mu:=t^{-1}_{i_{\rho_\mu}}(\mu)<\kappa^{+\kappa}$, and let $\alpha_\mu<\kappa$ be such that $\tau_\mu<\kappa^{+\alpha_\mu}$.
    Thus by Property \ref{k.prop succ model} in Lemma \ref{k.seq} $\tau_\mu,i_{\rho_{\mu}}\in cl(N_{i_{\rho_{\mu}+1}}\cup\kappa^{+\alpha_\mu})$, whence $\mu=t_{i_{\rho_{\mu}}}(\tau_\mu)\in cl(N_{i_{\rho_{\mu}+1}}\cup \kappa^{+\alpha_\mu})$.
    Finally, since $\vec{N}\upharpoonright i_{\rho_\mu}\in N_{i_{\rho_{\mu}+1}}$, we get that $N_\mu\in cl(N_{i_{\rho_{\mu}+1}}\cup \kappa^{+\alpha_\mu})$ as well.
    By possibly enlarging $\alpha$ (if it is $0$) we may assume that $\kappa+1\in cl(N_{i_{\rho_{\mu}+1}} \cup \kappa^{+\alpha_\mu})$, and deduce that it contains all of its elements which are of size at most $\kappa$, and so $N_\mu\subseteq cl(N_{i_{\rho_{\mu}+1}} \cup \kappa^{+\alpha_\mu})$, as required.
\end{proof}

\subsection{Constructing the Sequence}

 Throughout the following section we denote by $cl(A)$ the Skolem closure of $A$ for the structure $\left<H_{j(\chi)},\vartriangleleft\right>$ inside $M^*:=M[G*g*H]$, since we move our discussion to $M^*$.
 We now describe the construction of the range sequence.
 Assume by induction that there is a $\gamma$-range sequence for each $\gamma<\kappa$, and using the method described in Chapter \ref{cof<k}, construct a $\kappa$-range sequence $\left<A_\mu\mid\mu<\kappa^{+\kappa+1}\right>\subseteq M^*$ that is unbounded in $\mathcal{P}_{j(\kappa)^+}(j(\kappa)^{+\kappa})$, i.e, for each $Y\in \mathcal{P}^{M^*}_{j(\kappa)^+}(j(\kappa)^{+\kappa})$ there is some $\mu<\kappa^{+\kappa+1}$ such that $A_\mu\supseteq Y$; and that satisfies $(*)_\kappa$,
 i.e., for each $\nu<\kappa^{+\kappa+1}$ there are $\langle\mu_\alpha\mid\alpha<\kappa\rangle\subseteq \nu$ such that

 $$A_{\nu}\cap \bigcup_{\mu<\nu} A_\mu\cap j(\kappa)^{+\kappa}\subseteq \bigcup_{\alpha<\kappa}A_{\mu_\alpha}$$

 This is obtained from the limit stage of the induction hypothesis.
 Assume for simplicity that $A_\mu\subseteq j(\kappa)^{+\kappa}$ by intersecting each model with $j(\kappa)^{+\kappa}$.
 Denote in addition, for each $i\in I$ the model $\bar{N}_i := j(N_i),\bar{N}^*_i := j(N^*_i)$.
 As described in the beginning, we would now like to add $j''\vec{N}$ to these models, replacing the role of $j''On$ in the previous constructions.
 First, we adjust the $A_\mu$'s by adding the information that is in $\bar{N}_i$:
 For each $i\in I,\mu<\kappa^{+\kappa+1}$, define $A^{i,\mu}=cl(\bar{N}_i\cup A_\mu)\cap j(\kappa)^{+\kappa}$, and let $T_i=\left<A^{i,\mu}\mid\mu<\kappa^{+\kappa+1}\right>$.
 Note that the new sequence $T_i$ is still unbounded in $\mathcal{P}_{j(\kappa)^+}(j(\kappa)^{+\kappa})$, and satisfies $(*)_\kappa$, as the proof works the same for such definable enlargements of the sets in the sequence.
 Note also that $cl(\bar{N}_i\cup A^{i,\mu})\cap j(\kappa)^{+\kappa}=A^{i,\mu}$, since if $t(m,a)\in cl(\bar{N}_i\cup A^{i,\mu})\cap j(\kappa)^{+\kappa}$ with $m\in \bar{N}_i,a\in A^{i,\mu}$ and $t$ a term with two free variables, then there are some $n\in \bar{N}_i,b\in A_\mu$ and term $s$ such that $a=s(n,b)$, and so $t(m,a)=t(m,s(n,b))\in cl(\bar{N}_i\cup A_\mu)\cap j(\kappa)^{+\kappa}=A^{i,\mu}$.

 Denote $\bar{N}_{i,\mu} := cl(\bar{N}_i\cup A^{i,\mu})$,
 and set $S^\kappa = \langle \bar{N}_{i,\mu}\mid (i,\mu)\in I\times\kappa^{+\kappa+1}\rangle\subseteq M^*$ with the order inherited from the lexicographic order.
 That is, we insert at each stage $i\in I$ a block of the form $\left<\bar{N}_{i,\mu}:\mu<\kappa^{+\kappa+1}\right>$.

We would now like to prove that $S^\kappa$ is a $j(\kappa)$-range sequence.

\begin{lemma}\label{k.unbdd}
    The sequence $S^\kappa$ is unbounded in $\mathcal{P}^{M^*}_{j(\kappa)^+}(j(\kappa^{+\kappa+1}))$, i.e., for all $B\in \mathcal{P}^{M^*}_{j(\kappa)^+}(j(\kappa^{+\kappa+1}))$ there is some $\bar{N}_{i,\mu}\in S^\kappa$ such that $B\subseteq \bar{N}_{i,\mu}$.
\end{lemma}

\begin{proof}
    Let $B\in\mathcal{P}^{M^*}_{j(\kappa)^+}(j(\kappa^{+\kappa+1}))$, then since $M^*$ is a ultrapower by a $(\kappa,\kappa^{+\kappa+1})$-extender, $B$ is represented by some function $f:[\kappa]^n\rightarrow \mathcal{P}_{\kappa^+}(\kappa^{+\kappa+1})$, with $B=[f]_E$.
    Define $A:=\bigcup f''[\kappa]^n\subseteq\kappa^{+\kappa+1}$, so $|A|\leq|[\kappa]^n|\cdot \kappa=\kappa$ and $B\subseteq j(A)$ since $\{\vec{a}\in [\kappa]^n\mid f(\vec{a})\subseteq A\}=[\kappa]^n$.
    By Property \ref{k.pr unbdd} of Lemma \ref{k.seq}, there is some $i<\kappa^{+\kappa+1}$ for which $A\subseteq N_i$, and so $B\subseteq j(A)\subseteq \bar{N}_{i,0}$, as required.
\end{proof}

We now prove $(*)_{j(\kappa)+1}$. We do this in two stages, first dealing with $\bar{N}_{i,\mu}\cap \bigcup_{\nu<\mu}\bar{N}_{i,\nu}$ (within the same block), and second dealing with $\bar{N}_{i,\mu}\cap \bigcup_{i'\in I\cap i,\nu<\kappa^{+\kappa+1}}\bar{N}_{i',\nu}$ (previous blocks).

For the first part, we prove the following lemma:

\begin{lemma}\label{k.star in block}
    There are $\mu_\alpha<\mu$ for $\alpha<\kappa$ such that $\bar{N}_{i,\mu}\cap \bigcup_{\nu<\mu}\bar{N}_{i,\nu}\subseteq \bigcup_{\alpha<\kappa}\bar{N}_{i,\mu_\alpha}$.
\end{lemma}

\begin{proof}
    By $(*)_\kappa$ of $T_i$ there are $\mu_\alpha$ for $\alpha<\kappa$ such that $A^{i,\mu}\cap \bigcup_{\nu<\mu}A^{i,\nu}\subseteq\bigcup_{\alpha<\kappa}A^{i,\mu_\alpha}$. We will show that $\bar{N}_{i,\mu}\cap \bigcup_{\nu<\mu} \bar{N}_{i,\nu}\subseteq\bigcup_{\alpha<\kappa}\bar{N}_{i,\mu_\alpha}$.

    Let $x\in \bar{N}_{i,\mu}\cap \bigcup_{\nu<\mu} \bar{N}_{i,\nu}$, so for some $\nu<\mu$ we have $x\in\bar{N}_{i,\mu}\cap\bar{N}_{i,\nu}$. Thus, there is a term $t$ with two free variables and $n\in \bar{N}_i,a\in A^{i,\nu}$ such that $x=t(n,a)$. Choose some such $n$ and take $a^*\leq a$ to be the minimal ordinal in $j(\kappa)^{+\kappa}$ such that $x=t(n,a^*)$.
    Since $\bar{N}_{i,\mu},\bar{N}_{i,\nu}\preceq \left<H_{j(\chi)},\mathcal{L}\right>$ and $x,n,j(\kappa)^{+\kappa}\in \bar{N}_{i,\nu}\cap \bar{N}_{i,\mu}$ we have by definability that $a^*\in \bar{N}_{i,\mu}\cap j(\kappa)^{+\kappa}=A^{i,\mu}$,
    and $a^*\in \bar{N}_{i,\nu}\cap j(\kappa)^{+\kappa}=A^{i,\nu}$ and hence $a^*\in A^{i,\nu}\cap A^{i,\mu}$.
    Thus there is some $\alpha<\kappa$ for which $a^*\in A^{i,\mu_\alpha}$, and thus $x=t(n,a^*)\in cl(\bar{N}_i\cup A^{i,\mu_\alpha})=\bar{N}_{i,\mu_\alpha}$, as required.
\end{proof}

We now prove a few lemmas that are versions of lemmas from the previous section, for the $\bar{N}_i$'s in $M^*$.

\begin{lemma}\label{k.jNstar}
    For all $i\in I$ with $cof(i)\geq \kappa^+$, $\mu\in I\cap i$, and $A\subseteq j(\kappa)^{+\kappa}$, we have that

    $$cl(\bar{N}_\mu\cup A)\subseteq cl(\bar{N}^*_i\cup j(\kappa)^{+\kappa})$$
\end{lemma}

\begin{proof}
    From Lemma \ref{k.Nstar} and elementarity we get some $\alpha<\kappa$ such that

    $$\bar{N}_\mu\subseteq cl(\bar{N}^*_i\cup j(\kappa)^{+\alpha})$$

    Let $x\in cl\left(\bar{N}_\mu\cup A\right)$, so there are $n\in \bar{N}_\mu,a\in A\subseteq j(\kappa)^{+\kappa}$ and a tern $t$ with two free variables such that $x=t(n,a)$. By the above we have that $a,n\in cl(\bar{N}^*_i\cup j(\kappa)^{+\kappa})$,
    so we have that $x=t(n,a)\in cl(\bar{N}^*_i\cup j(\kappa)^{+\kappa})$, as required.
\end{proof}

The following is an immediate consequence of Lemma \ref{k.delta}, using elementarity.

\begin{lemma}\label{k.jdelta}
    Let $i=i_\ell\in I$  be a limit with $cof(i)\geq \kappa^+$, $n<\omega$, and $\mu<\kappa^{+\kappa+1}$, then there is some $\delta_{i,n,\mu}\in I\cap i$ such that

    $$\bar{N}_{i_{\ell+n},\mu}\cap cl(\bar{N}^*_i\cup j(\kappa)^{+\kappa})\subseteq cl(\bar{N}_{\delta_{i,n,\mu}}\cup j(\kappa)^{+\kappa})$$
\end{lemma}

\begin{proof}
    Since $A^{i,\mu}\in M^*$, and $M^*$ is an ultrapower model by an extender, there is some function $f:[\kappa]^n\rightarrow \kappa^{+\kappa}$  representing $A^{i,\mu}$, i.e., $A^{i,\mu}=[f]$.
    Since $|A^{i,\mu}|\leq j(\kappa)$, we may assume that for all $\vec{a}\in [\kappa]^n$ we have $|f(\vec{a})|\leq\kappa$, and so we can denote $A:=\bigcup f''[\kappa]^n\subseteq \kappa^{+\kappa}$ and have $|A|\leq \kappa$ and $A^{i,\mu}\subseteq j(A)$.
    By Lemma \ref{k.delta}, we have for each $\alpha<\kappa$ with $\kappa^{+\alpha}>|C_i|$ that $cl(N_{i_{\ell+n}}\cup A)\cap cl(N^*_i\cup\kappa^{+\alpha})\subseteq cl(N_{\delta_{i_{\ell+n}}^A}\cup \kappa^{+\alpha})$.

    So by elementarity, for each $\alpha<j(\kappa)$ with $j(\kappa)^{+\alpha}>j(|C_i|)$:

    $$cl(\bar{N}_{i_{\ell+n}}\cup j(A))\cap cl(\bar{N}^*_i\cup j(\kappa)^{+\alpha})\subseteq cl(\bar{N}_{\delta_{i_{\ell+n}}^A}\cup j(\kappa)^{+\alpha})$$

    In particular for $\alpha=\kappa<j(\kappa)$ (recall that $j(|C_i|)<j(\kappa)^{+\kappa}$) we get $cl(\bar{N}_{i_{\ell+n}}\cup A^{i,\mu})\cap cl(\bar{N}^*_i\cup j(\kappa)^{+\kappa})\subseteq cl(\bar{N}_{\delta_{i_{\ell+n}}^A}\cup j(\kappa)^{+\kappa})$.
    Note that $\delta_{i_{\ell+n}}^A<i$ since $cof(\delta_{i_{\ell+n}}^A)=\kappa$ by Lemma \ref{k. delta is good}, where $cof(i)>\kappa$, so we are done.
\end{proof}

Now for $i$ of small cofinality we have the following lemma:

\begin{lemma}\label{k.star for small cof}
    For any $i=i_\ell\in I$ with $cof(i)\leq\kappa$ and $\mu<\kappa^{+\kappa+1}$ we have

    $$\bigcup_{i'\in I\cap i,\nu<\kappa^{+\kappa+1}}\bar{N}_{i',\nu}\subseteq \bigcup_{\rho\in C^1_\ell} cl(\bar{N}_{i_{\rho+1}}\cup j(\kappa)^{+\kappa})$$
\end{lemma}

\begin{proof}
    Let $x\in\bar{N}_{i',\nu}$ for some $\nu<\kappa^{+\kappa+1}$ and $i'\in I\cap i$. There are $n\in \bar{N}_{i'},a\in j(\kappa)^{+\kappa}$ and a term $t$ with two free variables such that $x=t(n,a)$. By Lemma \ref{k.small cof} together with elementarity, we have that $n\in\bar{N}_{i'}\subseteq cl(\bar{N}_{i_{\rho_{i'}+1}}\cup j(\kappa)^{+\alpha_{i'}})$, where $\rho_{i'}\in C^1_\ell$,
    and so $x=t(n,a)\in cl(\bar{N}_{i_{\rho_{i'}+1}}\cup j(\kappa)^{+\kappa})$ as required.

\end{proof}

\begin{lemma}\label{k.bar}
    Let $i\in I$ and $\mu<\kappa^{+\kappa+1}$, then there are $i^\alpha\in I\cap i$ for $\alpha<\kappa$ (not necessarily different) such that:

    $$\bar{N}_{i,\mu}\cap \bigcup_{i'\in I\cap i,\nu<\kappa^{+\kappa+1}}\bar{N}_{i',\nu}\subseteq \bigcup_{\alpha<\kappa}cl(\bar{N}_{i^\alpha}\cup j(\kappa)^{+\kappa})$$
\end{lemma}

\begin{proof}
    If $cof(i)\leq \kappa$, then by Lemma \ref{k.star for small cof} along with the fact that $|C^1_\ell|\leq \kappa$ (for $i=i_\ell$), we have the desired result.
    If $cof(i)>\kappa$, by Lemmas \ref{k.jNstar} and \ref{k.jdelta} we have that

    \begin{align*}
        \bar{N}_{i,\mu}\cap \bigcup_{i'\in I\cap i,\nu<\kappa^{+\kappa+1}}\bar{N}_{i',\nu}
        &\subseteq \bar{N}_{i,\mu}\cap cl\left(\bar{N}^*_i\cup j(\kappa)^{+\kappa}\right)
        \subseteq cl(\bar{N}_{\delta_{i,0,\mu}}\cup j(\kappa)^{+\kappa})
    \end{align*}

   And we are finished, as $\delta_{i,0,\mu}\in I\cap i$.
    If $i=i_{\ell+n+1}$ where $\ell$ is limit and $n<\omega$, then

    \begin{align*}
        &\bar{N}_{i_{\ell+n+1},\mu} \cap \bigcup_{i'\in I\cap i_{\ell+n+1},\nu<\kappa^{+\kappa+1}}\bar{N}_{i',\nu}=\\
        &\left( \bar{N}_{i_{\ell+n+1},\mu}\cap \bigcup_{m\leq n}\bar{N}_{i_{\ell+m},\nu}\right) \cup \left(\bar{N}_{i_{\ell+n+1},\mu}\cap \bigcup_{i'\in I\cap i_{\ell},\nu<\kappa^{+\kappa+1}}\bar{N}_{i',\nu}\right)
        \\&\subseteq cl(\bar{N}_{i_{\ell+n}}\cup j(\kappa)^{+\kappa}) \cup \left(\bar{N}_{i_{\ell+n+1},\mu}\cap \bigcup_{i'\in I\cap i_{\ell},\nu<\kappa^{+\kappa+1}}\bar{N}_{i',\nu}\right)
    \end{align*}

   Where we use Lemma \ref{k.monotone}.
   If $cof(\ell)>\kappa$ then the second term is $\subseteq cl(\bar{N}_{\delta_{i,n+1,\mu}}\cup j(\kappa)^{+\kappa})$, by the same calculation as above, and if $cof(\ell)\leq\kappa$ then the second term is $\subseteq\bigcup_{\rho\in C^1_\ell} cl(\bar{N}_{i_{\rho+1}}\cup j(\kappa)^{+\kappa})$, as required.
\end{proof}

Now, combine the previous lemmas to prove $(*)_{j(\kappa)+1}$:

\begin{lemma}\label{k.star}
    $(*)_{j(\kappa)+1}$: Let $\bar{N}_{i,\mu}\in S^\kappa$, then there are $(i^\alpha,\mu^\alpha)<_{lex}(i,\mu)$ for $\alpha<\kappa$ such that:

    $$\bar{N}_{i,\mu}\cap\bigcup_{(i',\nu)<_{lex}(i,\mu)}\bar{N}_{i',\nu}\subseteq \bigcup_{\alpha<\kappa}\bar{N}_{i^\alpha,\mu^\alpha}$$
\end{lemma}

\begin{remark}
    Note that as all models are submodels of $H_{j(\kappa^{+\kappa+1})}$, all of their ordinals are $<j(\kappa)^{+j(\kappa)+1}$, and so the statement is about ordinals in $j(\kappa)^{+j(\kappa)+1}$.
\end{remark}

\begin{proof}
    Recall that the set of lexicographical predecessors of $(i,\mu)$ can be split into two sets: $\{(i,\nu)\mid\nu<\mu\}$ (within the same block) and $\{(i',\nu)\mid i'\in I\cap i, \nu<\kappa^{+\kappa+1}\}$ (previous blocks). By Lemma \ref{k.star in block}, we have the desired result for the former set of predecessors, and by Lemma \ref{k.bar} we have it for the latter. We thus obtain two sets of size $\leq\kappa$ each, that together cover the full intersection. All in all we get in all case that:

    $$\bar{N}_{i,\mu}\cap\bigcup_{(i',\nu)<_{lex}(i,\mu)}\bar{N}_{i',\nu}\subseteq \bigcup_{\alpha<\kappa}cl(\bar{N}_{i^\alpha}\cup j(\kappa)^{+\kappa})$$

    For some $\langle i^\alpha\mid \alpha<\kappa\rangle$.

    Now, as $\bar{N}_{i,\mu},\bar{N}_{i^\alpha}\in M^*$, we can define for each $\alpha<\kappa$ a function $f_\alpha:\bar{N}_{i,\mu}\rightarrow j(\kappa)^{+\kappa}$ in $M^*$, such that for any $x\in \bar{N}_{i,\mu}$,
    if there is some term $t$ and parameters $a_{x,t}\in j(\kappa)^{+\kappa},n\in \bar{N}_{i^\alpha}$ such that $(a_{x,t},n)$ is $\vartriangleleft$-minimal satisfying $x=t(a_{x,t},n)$, then $f_\alpha(x)=a_{x,t}$ for some such $t$.
    Otherwise, set $f_\alpha(x)=0$.
    Note that from the above, we know that for all $x\in \bar{N}_{i,\mu}\cap\bigcup_{(i',\nu)<_{lex}(i,\mu)}\bar{N}_{i',\nu}$ there is some $\alpha<\kappa$ for which there are some such $t,a_{x,t},n$, even though the intersection itself is not necessarily in $M^*$.
    We now define in $M^*$ the set $Y_\alpha:=f_\alpha''\bar{N}_{i,\mu}\subseteq j(\kappa)^{+\kappa}$, and note that $Y_\alpha\in\mathcal{P}^{M^*}_{j(\kappa)^+}(j(\kappa)^{+\kappa})$, so there is some $\mu^\alpha<\kappa^{+\kappa+1}$ such that $A_{\mu^\alpha}\supseteq Y_\alpha$.
    Thus

    $$\bar{N}_{i,\mu}\cap\bigcup_{(i',\nu)<_{lex}(i,\mu)}\bar{N}_{i',\nu}\subseteq \bigcup_{\alpha<\kappa}cl(\bar{N}_{i^\alpha}\cup A_{\mu^\alpha}) \subseteq \bigcup_{\alpha<\kappa}\bar{N}_{i^\alpha,\mu^\alpha}$$

    As required.

\end{proof}

\newpage
\section{Construction for $cof(\gamma)=\kappa$}\label{cof=k}

We now show how to generalize the construction above for any $\gamma$ with $cof(\gamma)=\kappa$, in a way amenable to the continuation of the induction.
Recall that in the induction step from $\gamma$ to $\gamma+1$, we needed a slightly stronger hypothesis - namely, that for any suitable pair, we can build a $\gamma$-range sequence fitting the suitable pair.
We show here also how to get this stronger result, to be able to continue the induction after $\kappa$.
These details were omitted from the previous section, in order to allow the reader to see the main idea without complication, before then allowing them to see the full proof for the general case if they so wish.

\subsection{Preliminaries and Definitions}

Let $\gamma$ be a limit ordinal with $cof(\gamma)=\kappa$, and set some cofinal sequence $\vec{\gamma}=\left<\gamma_\eta\mid\eta<\kappa\right>$ in $\gamma$, consisting of successor cardinals all above $\kappa$.
We now deal with the case of $\kappa^{+\gamma}$, using the product $\prod Reg_{\kappa^{+\gamma}}$.

Let $\chi:=\kappa^{+\gamma+2}$, and assume there are subsets of $H_\chi$, a $\square_{\kappa^{+\gamma}}$ sequence $\vec{C}=\langle C_i\mid i<\kappa^{+\gamma+1}\rangle$ and a $\square_{\kappa^{+\gamma}}(\{i<\kappa^{+\gamma+1}\mid cof(i)\leq \kappa\})$ sequence $\vec{C^1}=\langle C^1_i\mid i<\kappa^{+\gamma+1}, cof(i)\leq \kappa\rangle$ such that

\begin{enumerate}
    \item $C_i,C^1_i$ are clubs in $i$, for all relevant limit $i$, respectively. If $i$ is a successor then $C_i=\{i-1\}$.

    \item $|C_i|<\kappa^{+\gamma}$ for all $i<\kappa^{+\gamma+1}$, and if in addition $cof(i)\leq \kappa$ then $otp(C^1_i)\leq \kappa$.

    \item Coherency: For all $\tau\in acc(C^1_i)$, we have that $C^1_\tau = C^1_i\cap \tau$, and for all $\tau\in acc(C_i)$ we have that $C_\tau = C_i\cap \tau$. A sequence such as $\vec{C}^1$ can be obtained from a square $\vec{C}$, so the assumption is equivalent to assuming one square sequence.

    %\item All elements of $C^1_i$ are either successors or limits of cofinality $\leq\kappa$, and $C^1_i$ is closed under taking predecessor, namely $\tau+1\in C^1_i\implies \tau\in C^1_i$.\\
    %We can obtain this by eliminating all ordinals of cofinality $>\kappa$, and adding all predecessors of elements in $C^1_i$.
    %This can be done without harming the above conditions, as $C^1_i$ is bounded in every ordinal of cofinality $>\kappa$ by $2$, and coherence is preserved as the same ordinals are eliminated from all the clubs in $\vec{C}^1$.

\end{enumerate}

Next, we define a scale. From $GCH$ we have $|\prod Reg_{\kappa^{+\gamma}}| = \kappa^{+\gamma+1}$, so we can take $\vec{g}=\{ g_\alpha \mid \alpha<\kappa^{+\gamma+1}\}$ to be an enumeration of $\prod Reg_{\kappa^{+\gamma}}$.
Using this enumeration and the two square sequences we build by induction a scale $\vec{h}=\langle h_\alpha\mid \alpha<\kappa^{+\gamma+1}\rangle\subseteq \prod Reg_{\kappa^{+\gamma}}$.

Begin by setting $h_0 := g_0$, and for each $\alpha<\kappa^{+\gamma+1}$, set $h_{\alpha+1}(\eta) := \max\{h_\alpha(\eta),g_\alpha(\eta)\}+1$.
We have that $h_{\alpha+1}>h_\alpha,g_\alpha$ pointwise.
At limit stage $\alpha<\kappa^{+\gamma+1}$ use Property $2$ of $\vec{C}$ to find some $\eta_0<\kappa^{+\gamma}$ such that $|C_\alpha|\leq \eta_0$, and then set:

$$h_\alpha(\eta) :=
\begin{cases}
\bigcup_{\alpha'\in C_\alpha}h_{\alpha'}(\eta) & cof(\alpha)\geq\kappa^+ \text{ and } \eta>\eta_0
\\
0 & cof(\alpha)\geq\kappa^+ \text{ and } \eta\leq\eta_0
\\
\bigcup_{\alpha'\in C^1_\alpha}h_{\alpha'}(\eta) & cof(\alpha)\leq\kappa \text{ for all }\eta<\kappa^{+\gamma}
\end{cases}$$

Indeed $h_\alpha(\eta)<\eta$, as if $cof(\alpha)\geq\kappa^+$ and $\eta\geq\eta_0$ then $h_\alpha (\eta)$ is defined by a limit of a sequence of cardinality $\leq\eta_0<\eta$ in $\eta$ , and since $\eta$ is regular the limit stays inside $\eta$.
If $cof(\alpha)\leq \kappa$, then $h_\alpha(\eta)$ is defined by a limit of a sequence of length $\leq\kappa$ in $\eta$ , and again as $\eta$ is regular the limit stays inside $\eta$.
All in all we get that $h_\alpha \in \prod Reg_{\kappa^{+\gamma}}$.

Note as well that for each $\alpha'<\alpha$ we have that $h_{\alpha'}\leq_{bd} h_\alpha$,
since if $cof(\alpha)\geq\kappa^+$ there is some $\alpha''\in C_\alpha\setminus \alpha'$, and so by definition $h_{\alpha''}\leq_{bd} h_\alpha$,
and by the inductive assumption $h_{\alpha'}\leq h_{\alpha''}$ modulo bounded, thus in total $h_{\alpha'}\leq h_\alpha$ modulo bounded.
The same argument holds if $cof(\alpha)\leq\kappa$,
using $C^1_\alpha$ instead of $C_\alpha$.
We thus indeed get a scale.
As before, set the new language $\mathcal{L}=\{\vec{C}, \vec{C^1},\vec{h},\vec{\gamma},\vartriangleleft,\in\}$.
We will need an adjusted notion of suitable pairs for this case:

\begin{definition}
    A pair $(B,F)$ is said to be "$\gamma+1$-suitable in $V^*$" if:
    \begin{enumerate}
        \item $\kappa^{+\gamma+1}+1\subseteq F, |F|=\kappa^{+\gamma+1}, F\preceq \left<H_\chi,\mathcal{L}\right>$.

        \item $|B|=\kappa, B\subseteq F$.

        \item $\delta^{\gamma+2}_B=F\cap j(\kappa^{+\gamma+2})$.

        \item $j''\kappa^{+\gamma+2}\cap B$ is unbounded in $\delta^{\gamma+2}_B$.
    \end{enumerate}
\end{definition}

Fix $(B,F)$ some $\gamma+1$-suitable pair in $V^*$.
Define by induction for each $i<\kappa^{+\gamma+1}$ and each set $\eta\leq\gamma$, the models $N^*_{0,\eta}:=cl(\kappa^{+\eta})$ and $N^*_{i,\eta}:=cl(C_i\cup \kappa^{+\eta}\cup \left<N_{\tau,\eta}^*\mid\tau\in C_i\right>)$, the Skolem closure in $\left<F,\mathcal{L}\right>$, as calculated in $V^*$.
Note that in all cases $\sup(N_{i,\eta}^*\cap \kappa^{+\gamma+1})\geq i$, and if $\tau\in C_i$ then $N^*_{\tau,\eta}\in N^*_{i,\eta}$.
For $\eta=0$ denote $N^*_{i,0}=:N^*_i$.
We will use these models only in the case where $cof(i)>\kappa$.

\begin{definition}
    Let $N\preceq F$. Define the following:
    \begin{enumerate}
        \item Let $O_N := \sup(N\cap\kappa^{+\gamma+1})$. Note that $O_N$ is a limit ordinal with $cof(O_N)\leq |N|$.
        \item For each regular cardinal $\eta<\kappa^{+\gamma}$ let $ch_N(\eta)=\sup(N\cap \eta)$. This is the characteristic function of $N$, and if $|N|\leq \kappa$, we think of $ch_N$ as an elements of $\prod Reg_{\kappa^{+\gamma}}$, ignoring its $\kappa$ first entries.
    \end{enumerate}
\end{definition}

We now formulate the versions of the lemmas from Section \ref{k. prems and defs} in our case.
most of the proofs are the exact same, in which case we will not rewrite the full proof in this context.
Whenever the proof deviates essentially from its $\kappa$-analogue, we will highlight the difference, and explain how to prove the result for our case.

\begin{lemma}\label{cof=k.NA}
    For each $A\in \mathcal{P}_{\kappa^+}(F)$ and model $N\preceq F$ of size $\kappa$, there is some $N^A\preceq F$ of size $\kappa$ containing $N\cup A$ such that for all $D\subseteq N^A\cap On$ with $|D|<\kappa$, it holds that $\bigcup D\in N^A$.
\end{lemma}

\begin{proof}
    The proof os the same as that of Lemma \ref{k.NA}, while switching $H_\chi$ with $F$.
\end{proof}

Now for the main construction:

\begin{lemma}\label{cof=k.seq}
    For each $\gamma$-suitable pair $(B,F)$, there are a set of indices $I(B,F)=I=\langle i_\ell\mid \ell<\kappa^{+\gamma+1}\rangle\subseteq \kappa^{+\gamma+1}\setminus \kappa^{+\gamma}$ club in $\kappa^{+\gamma+1}$, and a sequence of models $\vec{N}(B,F)=\vec{N}=\langle N_i\mid i\in I\rangle$, such that for each $i\in I$, $B\subseteq N_{i_\ell}\preceq \left<F,\mathcal{L}\right>$, and satisfying \ref{k.prop kappa}-\ref{k. prop succ} of Definition \ref{k.seq}, while replacing $\kappa$ with $\gamma$.

\end{lemma}

\begin{proof}
    The proof is the same as that of \ref{k.seq}, while replacing $H_\chi$ with $F$, and $\kappa$ with $\gamma$.
\end{proof}

\begin{lemma}
    The sequence $\left<O_{N_i}\mid i\in I\right>$ is increasing, and for each $i\in I$ we have that $i\leq O_{N_i}$.
\end{lemma}

\begin{proof}
    The proof is the same as that of \ref{k. incO}.
\end{proof}

\begin{lemma}\label{cof=k.monotone}
    For each $\ell<\kappa^{+\gamma+1}$ the sequence $\langle N_{i_{\ell+\alpha}}\mid \alpha<\kappa^+\rangle$ is an $\subseteq$-chain, and for each limit $\alpha<\kappa^+$ of cofinality $>\omega$ we have $O_{N_{i_{\ell+\alpha}}}=i_{\ell+\alpha}$.
\end{lemma}

\begin{proof}
    The proof is the same as that of \ref{k.monotone}.
\end{proof}

\begin{lemma}\label{cof=k. sclae in character}
     For each $\ell<\kappa^{+\gamma+1}$ and limit $\alpha<\kappa$, there is some $A\subseteq N_{i_{\ell+\alpha}}$ club in $O_{N_{i_{\ell+\alpha}}}$ such that for all but boundedly many $\eta\in Reg_{\kappa^{+\gamma}}$, the sequence $\left<h_\beta(\eta)\mid \beta\in A\right>$ is increasing, and

     $$\sup_{\beta\in A}h_\beta(\eta) = ch_{N_{i_{\ell+\alpha}}}(\eta).$$

\end{lemma}

\begin{proof}
    $A,\eta_{\beta,\delta}$ and $\eta_\xi$ are constructed exactly as in \ref{k. sclae in character}.
    We need only note that $\eta^*=\sup\{\eta_{\beta,\delta},\eta_\xi\mid \beta<\delta\in A, \xi<\alpha\}\subseteq \kappa^{+\gamma}$ is of cardinality $\leq|\alpha|^3<\kappa$ and since $cof(\kappa^{+\gamma})=\kappa$ we get $\eta^*<\kappa^{+\gamma}$.

    From here the proof work the same.
\end{proof}

\begin{definition}
    For each limit $i_\ell\in I$, finite $n<\omega$ and $A\in\mathcal{P}_{\kappa^+}(F)$, let $\delta_{i_{\ell+n}} := \sup(N_{i_{\ell+n}}\cap i_\ell)$, and $\delta_{i_{\ell+n}}^A := \sup(N_{i_{\ell+n}}^A\cap i_\ell)$, where $N^A_{i_{\ell+n}}$ is given by Lemma \ref{cof=k.NA}.
    In particular $\delta_i=\delta_i^\emptyset$
\end{definition}

\begin{lemma}\label{cof=k. delta is good}
    Let there be a limit $i_\ell\in I$, a finite $n<\omega$, and a set $A\in\mathcal{P}_{\kappa^+}(\kappa^{+\gamma})$.
    If $cof(i_\ell)>\kappa$, then $\delta_{i_{\ell+n}}^A\in I$ and $cof(\delta_{i_{\ell+n}}^A)=\kappa$.
    In particular $\delta_{i_{\ell+n}}^A<i_\ell$.
\end{lemma}

\begin{proof}
    The proof is the same as that of \ref{k. delta is good}.
\end{proof}

\begin{lemma}\label{cof=k.closed}
    For each $\ell'<\ell<\kappa^{+\gamma+1}$ with $cof(\ell)>\kappa$, it holds that $O_{N_{i_{\ell'}}}<i_\ell$, and for each $\alpha\leq\gamma$ we have $O_{N_{i_\ell,\alpha}^*}=i_\ell$.
\end{lemma}

\begin{proof}
    The proof is the same as that of \ref{k.closed}.
\end{proof}

\subsection{Properties and Proofs}

In this section we prove the defining features of the sequence $\vec{N}$ that will make it useful as a seed for a range sequence.
Throughout the following section we use the notation $cl(A)$ to signify the Skolem closure of a set $A$ in the structure $\left<F,\mathcal{L}\right>$ as calculated in $V^*$.

\begin{lemma}\label{cof=k.Nstar}
    Let $i\in I$ be a limit, and $\mu\in I\cap i$. Then there is some $\alpha<\kappa$ such that
    $$N_\mu\subseteq N^*_{i,\gamma_\alpha}$$
\end{lemma}

\begin{proof}
    The proof is the same as that of \ref{k.Nstar}, while using the fact that $\left<\kappa^{+\gamma_\alpha}\mid \alpha<\kappa\right>$ is unbounded in $\kappa^{+\gamma}$.
\end{proof}

\begin{lemma}\label{cof=k.delta}
    Let $n<\omega$, $i=i_\ell\in I$ a limit with $cof(i)>\kappa$, $A\in \mathcal{P}_{\kappa^+}(F)$, and $\alpha<\kappa$ with $|C_i|\leq\kappa^{+\gamma_\alpha}$. Then

    $$N_{i_{\ell+n}}^A\cap N^*_{i_\ell,\gamma_\alpha}\subseteq cl(N_{\delta_{i_{\ell+n}}^A}\cup \kappa^{+\gamma_\alpha})$$

    Where $N_{i_{\ell+n}}^A$ is as given by Lemma \ref{cof=k.NA}.

\end{lemma}

\begin{proof}
    We prove by induction that if $\beta\in N_{i_{\ell+n}}^A\cap N^*_{i_\ell,\gamma_\alpha}\cap \kappa^{+\gamma+1}$ then $ \beta\in cl(N_{\delta_{i_{\ell+n}}^A}\cup\kappa^{+\gamma_\alpha})$, and then finish by Lemma \ref{k.ord}.
    The proof begins the same as that of \ref{k.delta}. 
    If $\beta<\kappa^{+\gamma_\alpha}$ then automatically $\beta\in cl(N_{\delta_{i_{\ell+n}}^A}\cup\kappa^{+\gamma_\alpha})$.
    Assume now that the statement holds for all $\beta'<\beta$ for some $\beta\geq\kappa^{+\gamma_\alpha}$, and show it for $\beta$.
    By Lemma \ref{cof=k.closed}, $\beta<O_{N^*_{i_\ell,\gamma_\alpha}}=i_\ell$, and since $i_\ell\in N_{i_\ell}\subseteq N_{i_{\ell+n}}^A$ this also holds in $N_{i_{\ell+n}}^A$.
    This implies that $N_{i_{\ell+n}}^A\models \exists\eta.\beta<\eta<i_\ell$, and so there is some $\eta\in N_{i_{\ell+n}}^A\cap i_\ell$ such that $\eta>\beta$.
    This yields that $\beta<\delta_{i_{\ell+n}}^A$.
    We would thus like to find a club in $\delta_{i_{\ell+n}}^A$ that is contained in $N_{i_{\ell+n}}^A\cap N_{i,\gamma_\alpha}^*\cap N_{\delta_{i_{\ell+n}}^A}$, to be able to control $\beta$ from within all three models.

     By Lemma \ref{cof=k.NA}, the set $acc(C_i)\cap N_{i_{\ell+n}}^A$ is $<\kappa$-closed. It also holds that $acc(C_i)\cap N_{i_{\ell+n}}^A$ is unbounded in $\delta_{i_{\ell+n}}^A$, since for all $\xi<\delta_{i_{\ell+n}}^A$ there is some $\eta>\xi$ such that $\eta\in N_{i_{\ell+n}}^A\cap i$, and since $N_{i_{\ell+n}}^A\models "acc(C_i)\text{ is a club in } i"$, we have that there is some $\xi\in acc(C_i)\cap N_{i_{\ell+n}}^A$ above $\eta$.
    As $\delta_{i_{\ell+n}}^A\in I$, there is some $\ell^*<\kappa^{+\gamma+1}$ such that $\delta_{i_{\ell+n}}^A=i_{\ell^*}$.
    Denoting the club $\widetilde{C}^1_{\delta_{i_{\ell+n}}^A}=\{i_{\ell'}\mid \ell'\in C^1_{\ell^*}\}\subseteq\delta_{i_{\ell+n}}^A$, the set $acc(C_i)\cap N_{i_{\ell+n}}^A\cap\widetilde{C}^1_{\delta_{i_{\ell+n}}^A}$ is thus also unbounded in $\delta_{i_{\ell+n}}^A$ and closed under sequences of length $<\kappa$.
    Since for all $\ell'\in C^1_{\ell^*}$ we have that $i_{\ell'}\in N_{i_{\ell'+1}}\subseteq \bigcup_{\ell''\in C^1_{\ell^*}}N_{i_{\ell''+1}}= N_{i_{\ell^*}}=N_{\delta_{i_{\ell+n}}^A}$ ($cof(\delta_{i_{\ell+n}}^A)=\kappa$, and so Property \ref{k.prop small} holds), we get that $\widetilde{C}^1_{\delta_{i_{\ell+n}}^A}\subseteq N_{\delta_{i_{\ell+n}}^A}$, and so $acc(C_i)\cap N_{i_{\ell+n}}^A\cap \widetilde{C}^1_{\delta_{i_{\ell+n}}^A}\subseteq N_{i,\gamma_\alpha}^*\cap N_{i_{\ell+n}}^A\cap N_{\delta_{i_{\ell+n}}^A}$.

    Now divide into cases. If $\beta\geq \kappa^{+\gamma}$, then take some $\eta\in acc(C_i)\cap N_{i_{\ell+n}}^A\cap \widetilde{C}^1_{\delta_{i_{\ell+n}}^A}\setminus(\beta+1)$, and let $t_\eta:\kappa^{+\gamma}\rightarrow\eta$ be the $\vartriangleleft$-minimal bijection in $\left<F,\mathcal{L}\right>$.
    Thus $t_\eta\in N_{i,\gamma_\alpha}^*\cap N_{i_{\ell+n}}^A\cap N_{\delta_{i_{\ell+n}}^A}$ as well, and defining $\beta_0=t_\eta^{-1}(\beta)<\kappa^{+\gamma}<\beta$ we have that $\beta_0\in N_{i,\gamma_\alpha}^*\cap N_{i_{\ell+n}}^A$.
    But now, by the induction hypothesis we know that $\beta_0\in cl(N_{\delta_{i_{\ell+n}}^A}\cup\kappa^{+\gamma_\alpha})$, and since $t_\eta\in N_{\delta_{i_{\ell+n}}^A}$ we get that $\beta=t_\eta(\beta_0)\in cl(N_{\delta_{i_{\ell+n}}^A}\cup\kappa^{+\gamma_\alpha})$ as well, and we are done.

    Now, assume that $\beta<\kappa^{+\gamma}$.
    By the same calculation as made in the proof of Lemma \ref{cof=k.closed} we have that $N_{i,\gamma_\alpha}^*=\bigcup_{\tau\in acc(C_i)}N_{\tau,\gamma_\alpha}^*$ with increasing inclusion.
    Thus, as $\beta\in N_{i,\gamma_\alpha}^*$, there is some $\tau_0\in acc(C_i)$ such that $\beta\in N_{\tau_0,\gamma_\alpha}^*$.
    Since the union is increasing, this holds for any $\tau\in acc(C_i)\setminus \tau_0$ as well, in particular for
    $\tau^* = \min\left(acc(C_i)\cap N_{i_{\ell+n}}^A\cap \tilde{C}^1_{\delta_{i_{\ell+n}}^A}\setminus\tau_0\right)$.
    Since $\tau^*\in C_i$ and $\left<N^*_{\tau,\gamma_\alpha}\mid\tau\in C_i\right>\subseteq N^*_{i,\gamma_\alpha}$ we have that $N^*_{\tau^*,\gamma_\alpha}\in N^*_{i,\gamma_\alpha}$,
    and since $\left<N^*_{\tau,\gamma_\alpha}\mid\tau<i\right>\in N_{i_{\ell+n}}^A,\left<N^*_{\tau,\gamma_\alpha}\mid\tau<\delta_{i_{\ell+n}}^A\right>\in N_{\delta_{i_{\ell+n}}^A}$ and $\tau^*\in N_{i_{\ell+n}}^A\cap N_{\delta_{i_{\ell+n}}^A}\cap \delta_{i_{\ell+n}}^A$ we have that $N^*_{\tau^*,\gamma_\alpha}\in N_{i_{\ell+n}}^A\cap N_{\delta_i,A}$ as well.
    All in all, denoting $Z:=N^*_{\tau^*,\gamma_\alpha}$, we get that $Z\in N^*_{i,\gamma_\alpha}\cap N_{i_{\ell+n}}^A\cap N_{\delta_{i_{\ell+n}}^A}$, and so $ch_Z\in N^*_{i,\gamma_\alpha}\cap N_{i_{\ell+n}}^A\cap N_{\delta_{i_{\ell+n}}^A}$ as well.

    This is where the proof deviates from that of \ref{k.delta}.

    We would like to show that $|\beta|^+\in N^*_{i,\gamma_\alpha}\cap N_{i_{\ell+n}}^A\cap N_{\delta_{i_{\ell+n}}^A}$. Since $\beta\in N^*_{i,\gamma_\alpha}\cap N_{i_{\ell+n}}^A$, then also $|\beta|$ and $|\beta|^+$ are in $N^*_{i,\gamma_\alpha}\cap N_{i_{\ell+n}}^A$.
    Now, denote by $\eta$ the least cardinal above $\beta$ in $N^*_{i,\gamma_\alpha}\cap N_{i_{\ell+n}}^A\cap N_{\delta_{i_{\ell+n}}^A}$, and show that it is $|\beta|^+$.
    First, assume $\eta$ is a singular cardinal, and take $\left<\eta_\xi\mid\xi<cof(\eta)\right>$ to be the $\vartriangleleft$-minimal sequence in $\eta$ consisting of cardinals, whence it is in the intersection of all three models as well.
    Since $cof(\eta)<\eta$ is definable from $\eta$, $cof(\eta)$ is in all three models, so by minimality we get that $cof(\eta)<\beta<\eta$.
    Let $\xi^*<cof(\eta)$ be minimal such that $\beta<\eta_{\xi^*}$, but by definability $\xi^*\in N^*_{i,\gamma_\alpha}\cap N_{i_{\ell+n}}^A$, and since $\xi^*<\beta$ the induction hypothesis yields that also $\xi^*\in N_{\delta_{i_{\ell+n}}^A}$.
    Hence $\eta_{\xi^*}\in N^*_{i,\gamma_\alpha}\cap N_{i_{\ell+n}}^A\cap N_{\delta_{i_{\ell+n}}^A}$, contradicting minimality of $\eta$.
    Now, if $\eta$ is regular but still limit (i.e., inaccessible), then since $|Z|=\kappa^{+\gamma_\alpha}\leq\beta<\eta$, and $\beta\in Z$, we have that $ch_Z$ is defined on $\eta$ (as it is regular) and $\beta<ch_Z(\eta)<\eta$.
    But again by definability, $ch_Z(\eta)\in N^*_{i,\gamma_\alpha}\cap N_{i_{\ell+n}}^A\cap N_{\delta_{i_{\ell+n}}^A}$, contradicting minimality.
    So finally we get that $\eta$ is a successor cardinal, and since $\eta^-\in N^*_{i,\gamma_\alpha}\cap N_{i_{\ell+n}}^A\cap N_{\delta_{i_{\ell+n}}^A}$, we must have $\eta^-\leq\beta<\eta$, meaning $\eta=|\beta|^+$.

    As above, we get that $\beta<ch_Z(|\beta|^+)<|\beta|^+$, and $ch_Z(|\beta|^+)\in N^*_{i,\gamma_\alpha}\cap N_{i_{\ell+n}}^A$.
    Now, denoting by $\mu:=ch_Z(|\beta|^+)\in N^*_{i,\gamma_\alpha}\cap N_{i_{\ell+n}}^A\cap N_{\delta_{i_{\ell+n}}^A}$, we get that the $\vartriangleleft$-least bijection $t_\mu:|\mu|\rightarrow\mu$ is in $N^*_{i,\gamma_\alpha}\cap N_{i_{\ell+n}}^A\cap N_{\delta_{i_{\ell+n}}^A}$ as well, and so $\beta'=t^{-1}_\mu(\beta)\in N^*_{i,\gamma_\alpha}\cap N_{i_{\ell+n}}^A$.
    But now, as $\beta'<|\mu|=|\beta|$, the induction hypothesis yields $\beta'\in cl(N_{\delta_{i_{\ell+n}}^A}\cup\kappa^{+\gamma_\alpha})$. Since $t_\mu\in N_{\delta_{i_{\ell+n}}^A}$ we get that $\beta=t_\mu(\beta')\in cl(N_{\delta_{i_{\ell+n}}^A}\cup\kappa^{+\gamma_\alpha})$, as required.

\end{proof}

\begin{lemma}\label{cof=k.small cof}
    Let $i=i_\ell\in I$ such that $cof(\ell)\leq\kappa$.
    For each $\mu\in I\cap i_\ell$ there are some $\alpha_\mu<\kappa$ and $\rho_\mu\in C^1_\ell$ with $\mu<i_{\rho_\mu}$ such that:

    $$N_\mu\subseteq cl(N_{i_{\rho_\mu+1}}\cup\kappa^{+\gamma_{\alpha_\mu}})$$
\end{lemma}

\begin{proof}
    The proof is the same as that of \ref{k.small cof}, where we use the fact that $\left<\kappa^{+\gamma_\alpha}\mid\alpha<\kappa\right>$ is unbounded in $\kappa^{+\gamma}$.
    \end{proof}

\subsection{Constructing the Sequence}

 Throughout the following section we denote by $cl(A)$ the Skolem closure of $A$ for the structure $\left<j(F),\mathcal{L}\right>$ as calculated in $M^*:=M[G*g*H]$, since we move our discussion to $M^*$.
 Denote

 $$\tilde{\gamma}:=\bigcup_{\alpha<\kappa}j(\gamma_\alpha)$$

 We will construct a range sequence for the $\gamma+1$-suitable pair $(j(B),j(F))$.
 We will not show how to get range sequence for any suitable pair, but only for an image of a suitable pair in $V^*$.
 This is enough for the induction in Chapter \ref{succ} to proceed.
 Assume that we have a sequence $\left<A_\mu\mid\mu<\kappa^{+\tilde{\gamma}+1}\right>\subseteq M^*$ that is unbounded in
 $\mathcal{P}_{j(\kappa)^+}(j(\kappa)^{+\tilde{\gamma}})$, i.e, for each $Y\in \mathcal{P}^{M^*}_{j(\kappa)^+}(j(\kappa)^{+\tilde{\gamma}})$ there is some $\mu<\kappa^{+\tilde{\gamma}+1}$ such that $A_\mu\supseteq Y$; and that satisfies $(*)_{\tilde{\gamma}}$,
 i.e., for each $\nu<\kappa^{+\tilde{\gamma}+1}$ there are $\langle\mu_\alpha\mid\alpha<\kappa\rangle\subseteq \nu$ such that

 $$A_{\nu}\cap \bigcup_{\mu<\nu} A_\mu\cap j(\kappa)^{+\tilde{\gamma}}\subseteq \bigcup_{\alpha<\kappa}A_{\mu_\alpha}$$

 This is achieved with the technique described in Chapter \ref{cof<k}.
 Assume for simplicity that $A_\mu\subseteq j(\kappa)^{+\tilde{\gamma}}$ by intersecting each model with $j(\kappa)^{+\tilde{\gamma}}$.
 Denote in addition, for each $i\in I$ the models $\bar{N}_i := j(N_i),\bar{N}^*_i := j(N^*_i)$.
 As in the previous chapter, we would now like to add $j''\vec{N}$ to these models, replacing the role of $j''On$ in the previous constructions.
 First, we adjust the $A_\mu$'s by adding the information that is in $\bar{N}_i$:
 For each $i\in I,\mu<\kappa^{+\tilde{\gamma}+1}$, define $A^{i,\mu}=cl(\bar{N}_i\cup A_\mu)\cap j(\kappa)^{+\tilde{\gamma}}$, and let $T_i=\left<A^{i,\mu}\mid\mu<\kappa^{+\tilde{\gamma}+1}\right>$.
 Note that the new sequence $T_i$ is still unbounded in $\mathcal{P}_{j(\kappa)^+}(j(\kappa)^{+\tilde{\gamma}})$, and satisfies $(*)_{\tilde{\gamma}}$, as the proof works the same for such definable enlargements of the sets in the sequence.
 Note also that $cl(\bar{N}_i\cup A^{i,\mu})\cap j(\kappa)^{+\tilde{\gamma}}=A^{i,\mu}$, since if $t(m,a)\in cl(\bar{N}_i\cup A^{i,\mu})\cap j(\kappa)^{+\tilde{\gamma}}$ with $m\in \bar{N}_i,a\in A^{i,\mu}$ and $t$ a term with two free variables, then there are some $n\in \bar{N}_i,b\in A_\mu$ and term $s$ such that $a=s(n,b)$, and so $t(m,a)=t(m,s(n,b))\in cl(\bar{N}_i\cup A_\mu)\cap j(\kappa)^{+\tilde{\gamma}}=A^{i,\mu}$.

 Denote $\bar{N}_{i,\mu} := cl(\bar{N}_i\cup A^{i,\mu})$,
 and set $S^\gamma = \langle \bar{N}_{i,\mu}\mid (i,\mu)\in I\times\kappa^{+\tilde{\gamma}+1}\rangle\subseteq M^*$ with the order inherited from the lexicographic order.
 That is, we insert at each stage $i\in I$ a block of the form $\left<\bar{N}_{i,\mu}:\mu<\kappa^{+\tilde{\gamma}+1}\right>$.

We would now like to prove that $S^\gamma$ is a $j(\gamma)$-range sequence.

\begin{lemma}\label{cof=k.unbdd}
    The sequence $S^\gamma$ is unbounded in $\mathcal{P}^{M^*}_{j(\kappa)^+}(j(\kappa^{+\gamma+1}))$, i.e., for all $B\in \mathcal{P}^{M^*}_{j(\kappa)^+}(j(\kappa^{+\gamma+1}))$ there is some $\bar{N}_{i,\mu}\in S^\gamma$ such that $B\subseteq \bar{N}_{i,\mu}$.
\end{lemma}

\begin{proof}
    The proof is the same as that of \ref{k.unbdd}.
\end{proof}

We now prove $(*)_{j(\gamma)+1}$. We do this in two stages, first dealing with $\bar{N}_{i,\mu}\cap \bigcup_{\nu<\mu}\bar{N}_{i,\nu}$ (within the same block), and second dealing with $\bar{N}_{i,\mu}\cap \bigcup_{i'\in I\cap i,\nu<\kappa^{+\gamma+1}}\bar{N}_{i',\nu}$ (previous blocks).

For the first part, we prove the following lemma:

\begin{lemma}\label{cof=k.star in block}
    For each $\mu<\kappa^{+\tilde{\gamma}+1}$ there are $\mu_\alpha<\mu$ for $\alpha<\kappa$ such that

    $$\bar{N}_{i,\mu}\cap \bigcup_{\nu<\mu}\bar{N}_{i,\nu}\subseteq \bigcup_{\alpha<\kappa}\bar{N}_{i,\mu_\alpha}$$
\end{lemma}

\begin{proof}
    The proof is the same as that of \ref{k.star in block}, while using $(*)_{\tilde{\gamma}}$ for ordinals in $j(\kappa)^{+\tilde{\gamma}}$.
\end{proof}

This proves the inclusion of the intersection of models from within the block.
We now prove the inclusion for the previous blocks, by first proving versions of lemmas from the previous section, for the $\bar{N}_i$'s in $M^*$.

\begin{lemma}\label{cof=k.jNstar}
    For all $i\in I$ with $cof(i)> \kappa$, $\mu\in I\cap i$, and $A\subseteq j(\kappa)^{+\tilde{\gamma}}$, we have that

    $$cl(\bar{N}_\mu\cup A)\subseteq cl(\bar{N}^*_i\cup j(\kappa)^{+\tilde{\gamma}})$$
\end{lemma}

\begin{proof}
    From Lemma \ref{cof=k.Nstar} and elementarity we get some $\alpha<\kappa$ such that

    $$\bar{N}_\mu\subseteq cl(\bar{N}^*_i\cup j(\kappa)^{+j(\gamma_\alpha)})$$

    Let $x\in cl\left(\bar{N}_\mu\cup A\right)$, so there are $n\in \bar{N}_\mu,a\in A\subseteq j(\kappa)^{+\tilde{\gamma}}$ and a tern $t$ with two free variables such that $x=t(n,a)$. By the above we have that $a,n\in cl(\bar{N}^*_i\cup j(\kappa)^{+\tilde{\gamma}})$,
    so we have that $x=t(n,a)\in cl(\bar{N}^*_i\cup j(\kappa)^{+\tilde{\gamma}})$, as required.
\end{proof}

The following is a consequence of Lemma \ref{cof=k.delta}, using elementarity.

\begin{lemma}\label{cof=k.jdelta}
    For all $i=i_\ell\in I$ with $cof(i)>\kappa, n<\omega$ and $\mu<\kappa^{+\tilde{\gamma}+1}$ there is some $\delta_{i,n,\mu}\in I\cap i$ such that

    $$\bar{N}_{i_{\ell+n},\mu}\cap cl(\bar{N}^*_i\cup j(\kappa)^{+\tilde{\gamma}})\subseteq cl(\bar{N}_{\delta_{i,n,\mu}}\cup j(\kappa)^{+\tilde{\gamma}})$$
\end{lemma}

\begin{proof}
    Since $A^{i,\mu}\in M^*$, and $M^*$ is an ultrapower model by an extender, there is some function $f:[\kappa]^m\rightarrow \kappa^{+\gamma}$  representing $A^{i,\mu}$, i.e., $A^{i,\mu}=[f]$.
    Since $|A^{i,\mu}|\leq j(\kappa)$, we may assume that for all $\vec{a}\in [\kappa]^m$ we have $|f(\vec{a})|\leq\kappa$, and so we can denote $A:=\bigcup f''[\kappa]^m\subseteq \kappa^{+\gamma}$ and have $|A|\leq \kappa$ and $A^{i,\mu}\subseteq j(A)$.
    By Lemma \ref{cof=k.delta}, for all $\alpha<\kappa$ with $\kappa^{+\gamma_\alpha}>|C_i|$ we have that

    $$cl(N_{i_{\ell+n}}\cup A)\cap cl(N^*_i\cup\kappa^{+\gamma_\alpha})\subseteq cl(N_{\delta_{i_{\ell+n}}^A}\cup \kappa^{+\gamma_\alpha}).$$

    So by elementarity for each $\alpha<\kappa$ as above separately we have:

    $$cl(\bar{N}_{i_{\ell+n}}\cup j(A))\cap cl(\bar{N}^*_i\cup j(\kappa)^{+j(\gamma_\alpha)})\subseteq cl(\bar{N}_{\delta_{i_{\ell+n}}^A}\cup j(\kappa)^{+j(\gamma_\alpha)})$$

    Note that $\delta_{i_{\ell+n}}^A<i$ since $cof(\delta_{i_{\ell+n}}^A)=\kappa$ by Lemma \ref{cof=k. delta is good}, where $cof(i)>\kappa$.
    By considering all $\alpha<\kappa$ and taking increasing union, we get the inclusion

    $$cl(\bar{N}_{i_{\ell+n}}\cup j(A))\cap cl(\bar{N}^*_i\cup j(\kappa)^{+\tilde{\gamma}})\subseteq cl(\bar{N}_{\delta_{i_{\ell+n}}^A}\cup j(\kappa)^{+\tilde{\gamma}})$$

    using the fact that $\bigcup_{\alpha<\kappa}j(\gamma_\alpha)=:\tilde{\gamma}$.
    By the inclusion $\bar{N}_{i,\mu} :=cl(\bar{N}_i\cup A^{i,\mu})\subseteq cl(\bar{N}_i\cup j(A))$, we get the desired result.
\end{proof}

Now for $i$ of small cofinality we have the following lemma:

\begin{lemma}\label{cof=k.star for small cof}
    For any $i=i_\ell\in I$ with $cof(i)\leq\kappa$, and $\mu<\kappa^{+\tilde{\gamma}+1}$ we have

    $$\bigcup_{i'\in I\cap i,\nu<\kappa^{+\tilde{\gamma}+1}}\bar{N}_{i',\nu}\subseteq \bigcup_{\rho\in C^1_\ell} cl(\bar{N}_{i_{\rho+1}}\cup j(\kappa)^{+\tilde{\gamma}})$$
\end{lemma}

\begin{proof}
    Let $x\in\bar{N}_{i',\nu}$ for some $\nu<\kappa^{+\tilde{\gamma}+1}$ and $i'\in I\cap i$. There are $n\in \bar{N}_{i'},a< j(\kappa)^{+\tilde{\gamma}}$ and a term $t$ with two free variables such that $x=t(n,a)$. By Lemma \ref{cof=k.small cof} together with elementarity, we have that $n\in\bar{N}_{i'}\subseteq cl(\bar{N}_{i_{\rho_{i'}+1}}\cup j(\kappa)^{+j(\gamma_{\alpha_{i'}})})$, where $\rho_{i'}\in C^1_\ell$,
    and so

    $$x=t(n,a)\in cl(\bar{N}_{i_{\rho_{i'}+1}}\cup j(\kappa)^{+\tilde{\gamma}})$$

    as required.

\end{proof}

\begin{lemma}\label{cof=k.bar}
    Let $i\in I$ and $\mu<\kappa^{+\tilde{\gamma}+1}$, then there are $i^\alpha\in I\cap i$ for $\alpha<\kappa$ (not necessarily different) such that:

    $$\bar{N}_{i,\mu}\cap \bigcup_{i'\in I\cap i,\nu<\kappa^{+\tilde{\gamma}+1}}\bar{N}_{i',\nu}\subseteq \bigcup_{\alpha<\kappa}cl(\bar{N}_{i^\alpha}\cup j(\kappa)^{+\tilde{\gamma}})$$
\end{lemma}

\begin{proof}
    If $cof(i)\leq \kappa$, then by Lemma \ref{cof=k.star for small cof} along with the fact that $|C^1_\ell|\leq \kappa$ (for $i=i_\ell$), we have the desired result.
    If $cof(i)>\kappa$, by Lemmas \ref{cof=k.jNstar} and \ref{cof=k.jdelta} we have that

    \begin{align*}
        \bar{N}_{i,\mu}\cap \bigcup_{i'\in I\cap i,\nu<\kappa^{+\tilde{\gamma}+1}}\bar{N}_{i',\nu}
        &\subseteq \bar{N}_{i,\mu}\cap cl\left(\bar{N}^*_i\cup j(\kappa)^{+\tilde{\gamma}}\right)
        \subseteq cl(\bar{N}_{\delta_{i,0,\mu}}\cup j(\kappa)^{+\tilde{\gamma}})
    \end{align*}

   And we are finished, as $\delta_{i,\mu}\in I\cap i$.
    If $i=i_{\ell+n+1}$ where $\ell$ is limit and $n<\omega$, then

    \begin{align*}
        &\bar{N}_{i_{\ell+n+1},\mu} \cap \bigcup_{i'\in I\cap i_{\ell+n+1},\nu<\kappa^{+\tilde{\gamma}+1}}\bar{N}_{i',\nu}=\\
        &\left( \bar{N}_{i_{\ell+n+1},\mu}\cap\bigcup_{m\leq n}\bar{N}_{i_{\ell+m},\nu}\right) \cup \left(\bar{N}_{i_{\ell+n+1},\mu}\cap \bigcup_{i'\in I\cap i_{\ell},\nu<\kappa^{+\tilde{\gamma}+1}}\bar{N}_{i',\nu}\right)
        \\
        &\subseteq cl(\bar{N}_{i_{\ell+n}}\cup j(\kappa)^{+\tilde{\gamma}}) \cup \left(\bar{N}_{i_{\ell+n+1},\mu}\cap \bigcup_{i'\in I\cap i_{\ell},\nu<\kappa^{+\tilde{\gamma}+1}}\bar{N}_{i',\nu}\right)
    \end{align*}

   Where we use Lemma \ref{cof=k.monotone}.
   If $cof(\ell)>\kappa$ then the second term is $\subseteq cl(\bar{N}_{\delta_{i,n+1,\mu}}\cup j(\kappa)^{+\tilde{\gamma}})$, by the same calculation as above.
   Finally, if $cof(\ell)\leq\kappa$ then the second term is $\subseteq\bigcup_{\rho\in C^1_\ell} cl(\bar{N}_{i_{\rho+1}}\cup j(\kappa)^{+\tilde{\gamma}})$, as required.
\end{proof}

Now, combine the previous lemmas to prove $(*)_{j(\gamma)+1}$:

\begin{lemma}\label{cof=k.star}
    $(*)_{j(\gamma)+1}$: Let $\bar{N}_{i,\mu}\in S^\gamma$, then there are $(i^\alpha,\mu^\alpha)<_{lex}(i,\mu)$ for $\alpha<\kappa$ such that:

    $$\bar{N}_{i,\mu}\cap\bigcup_{(i',\nu)<_{lex}(i,\mu)}\bar{N}_{i',\nu}\subseteq \bigcup_{\alpha<\kappa}\bar{N}_{i^\alpha,\mu^\alpha}$$
\end{lemma}

\begin{remark}
    Note that as all models are submodels of $j(F)$, all of their ordinals are $<j(\kappa)^{+j(\gamma)+2}$, and so the statement holds even when intersecting with $j(\kappa)^{+j(\gamma)+1}$.
\end{remark}

\begin{proof}
    Recall that the set of lexicographical predecessors of $(i,\mu)$ can be split into two sets: $\{(i,\nu)\mid\nu<\mu\}$ (within the same block) and $\{(i',\nu)\mid i'\in I\cap i, \nu<\kappa^{+\tilde{\gamma}+1}\}$ (previous blocks). By Lemma \ref{cof=k.star in block}, we have the desired result for the former set of predecessors, and by Lemma \ref{cof=k.bar} we have it for the latter. We thus obtain two sets of size $\leq\kappa$ each, that together cover the full intersection. All in all we get in all case that:

    $$\bar{N}_{i,\mu}\cap\bigcup_{(i',\nu)<_{lex}(i,\mu)}\bar{N}_{i',\nu}\subseteq \bigcup_{\alpha<\kappa}cl(\bar{N}_{i^\alpha,\mu^\alpha}\cup j(\kappa)^{+\tilde{\gamma}})$$

    For some $\langle i^\alpha\mid \alpha<\kappa\rangle$.

    Now, as $\bar{N}_{i,\mu},\bar{N}_{i^\alpha}\in M^*$, we can define for each $\alpha<\kappa$ a function $f_\alpha:\bar{N}_{i,\mu}\rightarrow j(\kappa)^{+\tilde{\gamma}}$ in $M^*$, such that for any $x\in \bar{N}_{i,\mu}$,
    if there is some term $t$ and parameters $a_{x,t}< j(\kappa)^{+\tilde{\gamma}},n\in \bar{N}_{i^\alpha}$ such that $(a_{x,t},n)$ is $\vartriangleleft$-minimal satisfying $x=t(a_{x,t},n)$, then $f_\alpha(x)=a_{x,t}$ for some such $t$ (say $t$ with minimal Gödel number).
    Otherwise, set $f_\alpha(x)=0$.
    From the above, we know that for all $x$ in $\bar{N}_{i,\mu}\cap\bigcup_{(i',\nu)<_{lex}(i,\mu)}\bar{N}_{i',\nu}$ there is some $\alpha<\kappa$ for which there are some such $t,a_{x,t},n$ (even though the intersection itself is not necessarily in $M^*$).
    We now define in $M^*$ the set $Y_\alpha:=f_\alpha''\bar{N}_{i,\mu}\subseteq j(\kappa)^{+\tilde{\gamma}}$, and note that $Y_\alpha\in\mathcal{P}^{M^*}_{j(\kappa)^+}(j(\kappa)^{+\tilde{\gamma}})$, so there is some $\mu^\alpha<\kappa^{+\tilde{\gamma}+1}$ such that $A_{\mu^\alpha}\supseteq Y_\alpha$.
    Thus

    $$\bar{N}_{i,\mu}\cap\bigcup_{(i',\nu)<_{lex}(i,\mu)}\bar{N}_{i',\nu}\subseteq \bigcup_{\alpha<\kappa}cl(\bar{N}_{i_{\ell_\alpha}}\cup A_{\mu_\alpha}) \subseteq \bigcup_{\alpha<\kappa}\bar{N}_{i^\alpha,\mu^\alpha}$$

    As required.

\end{proof}

\newpage
\section{Construction for $cof(\gamma)>\kappa$}\label{cof>k}

From here on out, we redefine $\gamma$-suitable to mean $\kappa^{+\gamma}$-suitable (likewise for $\gamma$-range, $(*)_\gamma$, and $\delta^\gamma_X$).

\subsection{Without the Induction Hypothesis}

In this section we will show that a simple union of the $\eta$-range sequences for $\eta<\lambda$ will give us a $\lambda$-range sequence, however not for a given suitable pair.
Thus, we will not be able to continue to the successor $\lambda^+$, by means of Chapter \ref{succ}.
In the following section, we will show how to adapt this construction to one that approaches $\lambda^+$ using suitable pairs, thus satisfying the induction hypothesis required to continue the inductive construction.

Let $\lambda$ be a limit with $cof(\lambda)>\kappa$.
In this section we will construct a $\lambda$-range.
Assume by induction that for each regular $\eta<\lambda$ there is an $\eta$-range sequence denoted $T_\eta:=S^{\eta}(j''\eta,H_{j(\eta)})$, and set $S:=\bigcup_{\eta\in Reg_\lambda}T_\eta$ with the order inherited by the lexicographical order (if $\xi<\eta$ then every element of $T_\xi$ is before all those of $T_\eta$ in the order of $S$).
We now show that $S$ is as required:

\begin{lemma}
    The sequence $S$ is unbounded in $\mathcal{P}^{M^*}_{j(\kappa)^+}(j(\lambda))$, i.e., for all $Y\in \mathcal{P}^{M^*}_{j(\kappa)^+}(j(\lambda))$ there is some $X\in S$ with $Y\subseteq X$.
\end{lemma}

\begin{proof}
    Let $Y\in \mathcal{P}^{M^*}_{j(\kappa)^+}(j(\lambda))$.
    Since $M^*\models cof(j(\lambda))>j(\kappa),|Y|\leq j(\kappa)$, we have that $Y$ is bounded in $j(\lambda)$.
    Thus, we can take some $\eta<\lambda$ for which $Y\subseteq j(\eta)$.
    Now, since $T_\eta$ is unbounded in $\mathcal{P}_{j(\kappa^+)}(j(\eta))$, there is some $X\in T_\eta\subseteq S$ such that $X\subseteq Y$, as required.

    \end{proof}

Denote $T_\eta:=\langle A^\eta_\mu:\mu<\eta\rangle$,
so $S=\left<A^\eta_\mu\mid\eta\in Reg_\lambda,\mu<\eta\right>$ is ordered with the lexicographical order on $Reg_\lambda\times \lambda$.
Note that $T_\eta$ alone satisfies $(*)_\lambda$, since for any $A\in T_\eta$, $A\cap j(\lambda)=A\cap j(\eta)$, and $T_\eta$ satisfies $(*)_{\eta}$.

\begin{lemma}
    The sequence $S=\left<X_\mu\mid \mu<\lambda\right>$ satisfies $(*)_{\lambda}$, i.e., for each $\mu<\lambda$ there are $\mu_\alpha<\mu$ for $\alpha<\kappa$ such that

    $$X_\mu\cap \bigcup_{\nu<\mu}X_\nu\cap j(\lambda)\subseteq \bigcup_{\alpha<\kappa}X_{\mu_\alpha}$$
\end{lemma}

\begin{proof}
Let $X\in S$ as above, and recall that there are some $\eta<\lambda$ and $\mu<\eta$ such that $X=A^\eta_{\mu}\in T_{\eta}$.
The set of predecessors of $X$ can thus be written as $(T_{\eta}\upharpoonright\mu)\cup \bigcup_{\beta<\eta} T_{\beta}$.
Since $T_\eta$ satisfies $(*)_\lambda$, $X\cap \bigcup(T_{\eta}\upharpoonright\mu)$ is covered by at most $\kappa$ many members of $T_{\eta}\upharpoonright\mu$.
We may thus deal only with $X\cap\bigcup\bigcup_{\beta<\eta} T_{\beta}$, and add the models covering $X\cap \bigcup(T_{\eta}\upharpoonright\mu)$ in the end.
Let $X^*\subseteq X\cap \bigcup_{\beta<\eta}\bigcup T_\beta\cap j(\lambda)$ be an initial segment, and proceed by induction on $otp(X^*)$.
Note that in fact $X^*\subseteq j(\eta)$.

If $otp(X^*)$ is a successor or a limit of cofinality $\leq\kappa$, we can take either the last element of $X^*$ or a cofinal sequence in $X^*$ of length $\leq\kappa$, use the induction hypothesis on the elements chosen to get a covering of $X^*$.
Thus we may assume that $cof(otp(X^*))>\kappa$.
Denote $\alpha^*=\sup(X^*)$, so $cof(\alpha^*)>\kappa$.
For each $\nu\in X^*$, let $\beta_\nu<\eta$ be the least such that $\nu\in \bigcup T_{\beta_\nu}$, and observe the sequence $\vec{\beta}:=\left<\beta_\nu\mid\nu\in X^*\right>$.
By moving to a cofinal subsequence, we can assume that this sequence is weakly increasing (note that we will still need to cover the elements we omitted in this stage, but for now we focus on the supremum $\alpha^*$, so a cofinal subsequence is enough).
Either the sequence $\vec{\beta}$ has a cofinal subsequence which is strictly increasing or it stabilizes at some $\beta^*$.

In the latter case, $X^*\subseteq j(\beta^*)$ and $\alpha^*<\beta^*$, whence there is a model $Y\in T_{\beta^*}$ such that $\alpha^*\in Y$.
Assume now that the sequence is strictly increasing, and for each $\nu\in X^*$, choose a model $A_\nu\in T_{\beta_\nu}$ with $\nu\in A_\nu$.
By the construction of the $T_{\beta_\nu}$, we have that $\left<\delta^{\lambda}_{A_\nu}\mid\nu\in X^*\right>$ is increasing (in fact $\delta^\lambda_{A_\nu}=\delta^{\beta_\nu}_{A_\nu}\in\beta_\nu^+\setminus\beta_\nu$ for each $\nu\in X^*$).
Note that $\alpha^*\in \sup_{\beta<\eta}\beta$ and so $\bigcup_{\beta<\eta}T_\beta$ is unbounded in the appropriate subsets, so we are in the conditions of Lemma \ref{not quite lemma}.
Thus there is some $\beta^*<\eta$ and $Y\in T_{\beta^*}$ for which $\alpha^*\in Y$.

Thus in both cases, $\alpha^*\in Y\in T_{\beta^*}$, and in particular $\alpha^*<j(\beta^*)$.
Finally, let $Z\in T_{\beta^*}$ be such that $X\cap j(\beta^*)\subseteq Z$, and now $X^*\subseteq X\cap \alpha^*\subseteq X\cap j(\beta^*)\subseteq Z$, as required.

\end{proof}

\subsection{Adapting to the Induction Hypothesis}

Let $(B,F)$ be a $\lambda$-suitable pair (i.e., $\sup(B\cap On)=F\cap\lambda^+\in \lambda^+$), and let $S$ be the sequence generated in the previous section, satisfying $(*)_\lambda$ and unbounded in $\mathcal{P}^{M^*}_{j(\kappa^+)}(j(\lambda))$.
We would like to add $B$ to all the elements of $S$ in such a way that the resulting sequence will still be a range sequence, and also contained in $\mathcal{F}_{B,F}^{\lambda}$, thus proving that the induction hypothesis holds, and allowing us to construct a range sequence for $\lambda^+$ as in Chapter \ref{succ}.

We could simply take the sequence $\left<cl^F(A \cup B)\mid A\in S\right>$,
%and indeed it would satisfy $(*)_{\lambda}$
but these models would not necessarily be closed under sequences of uncountable cofinality, as required of elements of $\mathcal{F}_{B,F}^{\lambda}$.
Thus, we need to first adjust $S$ to a sequence that is immune to this corruption when adding $B$ to its elements, in the following way:

Recall that $S$ was constructed recursively with blocks of sizes increasing cofinally in $\lambda$.
We can thus write $S=\bigcup_{\eta\in Reg_\lambda}R_\eta$ where $R_\eta:=\left<A^\eta_\alpha\mid\alpha<\eta\right>$ is a range sequence for $\eta$ of length $\eta$.
Assume further that for each $A\in \mathcal{P}^{M^*}_{j(\kappa^+)}(j(\eta))$, there are stationarily many $\alpha<\eta$ for which $A\subseteq A_\alpha$.
This is achieved by the same construction as described in the previous sections, while ensuring that the onto function $p_\eta:\eta\rightarrow \mathcal{P}^{M^*}_{j(\kappa^+)}(j(\eta))$ taken in the construction satisfies that for every $A\in \mathcal{P}^{M^*}_{j(\kappa^+)}(j(\eta))$, the set $p_\eta^{-1}[A]\subseteq \eta$ is stationary.

Now, for the adjustment, if $A^\eta_\alpha\in R_\eta$ for some $\alpha<\eta$, then denote $\alpha_0:=\alpha$ and for each $n<\omega$ let $\alpha_{n+1}>\alpha_n$ be such that $cl^F(A^\eta_{\alpha_n}\cup B)\cap j(\eta)\subseteq A^\eta_{\alpha_{n+1}}$.
It is possible to find such $A^\eta_{\alpha_n}$ at each stage by the assumption above on $p$.
Finally, denote $e(\alpha):=\bigcup_{n<\omega}\alpha_n$ and set $\overline{A}^\eta_\alpha:=\bigcup_{n<\omega}A^\eta_{\alpha_n}$ (this is a new model).
We would like to take the sequence of these new models, however, their order might have changed compared to the order of the original sequence, i.e., there could be some $\alpha<\beta$ such that $e(\alpha)\geq e(\beta)$.
However, this occurs only outside of a club, so we will be able to ignore such places:

\begin{lemma}
    For any $\eta\in Reg_\lambda$ the set $D_\eta:=\{\beta<\eta\mid e''\beta\subseteq\beta\}$
    is a club in $\eta$, and if $\alpha<\beta$ are both in $D_\eta$, then $e(\alpha)<e(\beta)$.
\end{lemma}

\begin{proof}
    $D_\eta$ is actually the diagonal intersection of the final segments 
    $\{\beta<\eta\mid e(\gamma)<\beta\}$,
    so it is a club there.
    For the second part, let $\alpha<\beta$ in $D_\eta$, so $e(\alpha)<\beta<e(\beta)$, as required.
\end{proof}

 Set $\overline{R}_\eta=\left<\overline{A}^\eta_\alpha\mid\alpha\in D_\eta\right>$, and $\overline{S}:=\bigcup_{\eta\in Reg_\lambda}\overline{R}_\eta$ with the usual lexicographical order.

\begin{claim}
    $\overline{S}$ is unbounded in $\mathcal{P}^{M^*}_{j(\kappa^+)}(j(\lambda))$.
\end{claim}

\begin{proof}
    Let $X\in \mathcal{P}^{M^*}_{j(\kappa^+)}(j(\lambda))$, so since $cof(\lambda)>\kappa$ we have that $cof^{M^*}(j(\lambda))>j(\kappa)$ and so $X$ is bounded in $j(\lambda)$.
    We also get from this that $\bigcup j''\lambda=j(\lambda)$, so we can find some $\eta<\lambda$ with $X\subseteq j(\eta)$.
    By our requirement on $p_\eta$ above, $p_\eta^-1[X]$ is stationary in $\eta$, so there is some $\alpha\in D_\eta\cap p^{-1}_\eta[X]$ such that $X\subseteq A^\eta_\alpha\cap j(\eta)\subseteq\overline{A}^\eta_\alpha\in \overline{S}$ as required.
\end{proof}

\begin{claim}\label{claim sinitial star}
    $\overline{R}_\eta$ satisfies $(*)_\eta$, and $\overline{S}$ satisfies $(*)_\lambda$.
\end{claim}

\begin{proof}
    Deal first with $\overline{A}^\eta_\alpha\in \overline{R}_\eta$, and observe that the desired intersection is included in the following way:
    \begin{align*}
    \overline{A}^\eta_\alpha\cap \bigcup_{\beta\in D_\eta\cap\alpha}\overline{A}^\eta_\beta
    &\subseteq \bigcup_{n<\omega}A^\eta_{\alpha_n}\cap\bigcup_{\beta<\alpha}A^\eta_{\beta}
    \\&= \bigcup_{n<\omega}\bigcup_{\beta<\alpha}A^\eta_{\alpha_n}\cap A^\eta_{\beta}
    \subseteq \bigcup_{n<\omega}\left(\bigcup_{\beta<\alpha_n}A^\eta_{\alpha_n}\cap A^\eta_{\beta}\right).
    \end{align*}

    But by $(*)_\eta$ of $R_\eta$, for each $n<\omega$ there are $\{\beta^n_i\mid i<\kappa\}\subseteq\alpha_n$ for which $A^\eta_{\alpha_n}\cap \bigcup_{\beta<\alpha_n}A^\eta_{\beta}\subseteq\bigcup_{i<\kappa}A^\eta_{\beta^n_i}$, so the desired intersection is contained in $\bigcup_{n<\omega,i<\kappa}A^\eta_{\beta^n_i}$.
    Finally, we want to convert these models to elements of $\overline{R}_\eta$, so we take $\overline{A}^\eta_{\beta^n_i}$, which indeed precede $\overline{A}^\eta_\alpha$, as desired.

    For $\overline{S}$, take the same $\overline{A}^\eta_\alpha$ - we have dealt with its predecessors from within the same $\overline{R}_\eta$ (as the model has no ordinals above $j(\eta)$), and now we need to deal with predecessors from previous blocks, i.e.,
    $$\overline{A}^\eta_\alpha\cap \bigcup_{\beta<\eta}\bigcup\overline{R}_\beta\cap j(\lambda)\subseteq \bigcup_{n<\omega}\left(A^\eta_{\alpha_n}\cap \bigcup_{\beta<\eta}\bigcup R_\beta\cap j(\lambda)\right).$$

    So as before, dealing with each $n$ separately, we can find $\leq\kappa$ many models in $\bigcup_{\beta<\eta} R_\beta$ that cover the right-hand-side above, and in total we get $\leq\kappa\cdot\omega=\kappa$ many.
    Again as before, we need to convert these model to elements of $\overline{S}$, but since the predecessors are from previous blocks, each predecessors $X\in R_\beta$ is covered by $\overline{X}\in\overline{R}_\beta\subseteq \overline{S}$ which is still a predecessor of $\overline{A}^\eta_\alpha$ as it is from a previous block.
\end{proof}

\begin{definition}
        Whenever $R$ is a sequence of models, for each $A\in R$ denote $A^*:=cl^F(A\cup B)$, and set $R^*:=\left<A^*\mid A\in R\right>$.
\end{definition}

\begin{lemma}\label{not adding small ordinals}
    for all regular $\eta<\lambda$ and $\alpha<\eta$ it holds that

    $$\left(\overline{A}^\eta_\alpha\right)^*\cap j(\eta)=\overline{A}^\eta_{\alpha}\cap j(\eta).$$
\end{lemma}

\begin{proof}
    What we need to prove is that

    $$cl^F\left(\bigcup_{n<\omega}A_{\alpha_n}\cup B\right)\cap j(\eta)\subseteq\bigcup_{n<\omega}cl^F\left(A_{\alpha_n}\cup B\right)\cap j(\eta),$$

    since by construction, we have for each $n<\omega$ that $cl^F(A_{\alpha_n}\cup B) \cap j(\eta)\subseteq A_{\alpha_{n+1}}$.
    Indeed if we take some $x$ in the left-hand-side, then there are a term $t$, some $a_i\in A_{\alpha_{n_i}}$ for $i\leq k$ and $b\in B$ for which $x=t(a_0,\dots,a_k,b)$.
    But since the $A_{\alpha_n}\cap
    j(\eta)$'s are increasing then WLOG $a_0,\dots,a_k\in A_{\alpha_k}$, and so $x\in cl^F(A_{\alpha_k}\cup B)$, as required.
\end{proof}

\begin{note}
    $\overline{S}^* \subseteq\mathcal{F}^\lambda_{B,F}$, as the models $X^*\in \overline{S}^*$ are closed under sequences of cofinality $>\omega$ as the increasing union of $\omega$ may models, and $B\subseteq X^*\preceq F$
\end{note}

We are now ready to prove the result on $\overline{S}^*$:

\begin{theorem}
    $\overline{S}^*$ satisfies $(*)_\lambda$, thus making it a proper $\lambda$-range sequence for $(B,F)$.
\end{theorem}

\begin{proof}
    Let $X^*\in \overline{S}^*$, so there is some $\eta<\lambda$ such that $X^*\in \overline{R}^*_\eta$.
    Let $Y^*\in \overline{R}^*_\beta$ come before $X^*$, so $\beta\leq\eta$, and take some $\xi\in X^*\cap Y^*\cap j(\lambda)$.
    There are a term $t$, $b\in B$ and $y\in Y$ for which $\xi=t(b,y)$.
    Since $Y\preceq H_\chi$ for some $\chi$ and $Y\in \overline{R}_\beta$ , we can replace $y$ with an ordinal $\nu\in Y\cap On\subseteq j(\beta)$ (adjusting $t$ accordingly).
    Let $\nu_\xi$ be minimal in $j(\beta)$ such that $\xi=t(b,\nu_\xi)$,
    so by definability $\nu_\xi\in Y\cap X^*\cap j(\beta)\subseteq Y\cap X^*\cap j(\eta)=Y\cap X\cap j(\eta)$, applying Lemma \ref{not adding small ordinals} to $X$.

    By Claim \ref{claim sinitial star}, we get a covering of all the $\nu_\xi$'s for all $\xi\in X\cap\bigcup\{Y\in \overline{S}^*\mid Y\text{ is a pred. of }X\}$ by only $\leq\kappa$ many predecessors of $X$.
    Finally, by definability, the $*$ of the covering models will cover the $\xi$'s themselves, thus obtaining a covering of the intersection by predecessors of $X^*$ within $\overline{S}^*$.
\end{proof}

\vfill
\subsection*{Acknowledgments and AI Disclosure.}

No AI was used in any part of the making of this paper.
Both authors were partially supported by ISF grant No 882/22.
The second author would like to deeply thank the organizers and participants of the Tel Aviv Set Theory Seminar for listening in detail to the proof presented in this paper, both formally through the seminar and informally though helpful conversations, and for giving constructive feedback on it.

\newpage
\nocite{*}
\addcontentsline{toc}{section}{References}
\bibliographystyle{unsrt}
\bibliography{references}

% \printbibliography

\end{document}